\documentclass[11pt,a4paper]{article}
\usepackage[T1]{fontenc}
\usepackage[utf8]{inputenc}
\usepackage{lmodern}
\usepackage[a4paper,textwidth=6.5in,top=25mm,bottom=25mm]{geometry}
\usepackage{microtype}
\usepackage{amsmath,amssymb,amsfonts,amsthm}
\usepackage{graphicx}
\graphicspath{{./}{siamart_251216/}}
\usepackage{booktabs}
\usepackage{comment}
\usepackage{algorithm,algorithmic}
\usepackage{placeins}
\usepackage[hidelinks]{hyperref}
\usepackage[capitalize,nameinlink]{cleveref}
\hypersetup{
  pdftitle={Marginal-Compatible Dynamical Low-Rank Closure for Pseudo-Markovian Projection},
  pdfauthor={N. Stauffer, H. Gorji and I. Lunati}
}
\numberwithin{equation}{section}
\newtheorem{theorem}{Theorem}[section]
\newtheorem{lemma}[theorem]{Lemma}
\newtheorem{corollary}[theorem]{Corollary}
\newtheorem{proposition}[theorem]{Proposition}

\theoremstyle{definition}

\theoremstyle{remark}
\newtheorem{remark}[theorem]{Remark}

\crefname{hypothesis}{hypothesis}{hypotheses}
\Crefname{hypothesis}{Hypothesis}{Hypotheses}
\crefname{fact}{fact}{facts}
\Crefname{fact}{Fact}{Facts}

\newenvironment{keywords}{\par\medskip\noindent\small\textbf{Keywords: }\ignorespaces}{\par}
\newenvironment{MSCcodes}{\par\small\noindent\textbf{MSC 2020: }\ignorespaces}{\par\medskip}
\title{Marginal-Compatible Dynamical Low-Rank Closure for Pseudo-Markovian Projection}
\author{\parbox{0.96\textwidth}{\centering
\large Noé Stauffer\textsuperscript{1,2}, Hossein Gorji\textsuperscript{1}, and Ivan Lunati\textsuperscript{1}\\[0.6em]
\small
\textsuperscript{1}Laboratory for Computational Engineering, Swiss Federal Laboratories for Materials Science and Technology (Empa), Dübendorf, Switzerland\\
\textsuperscript{2}CSQI Chair, Swiss Federal Institute of Technology Lausanne (EPFL), Lausanne, Switzerland\\[0.4em]
\footnotesize\texttt{noe.stauffer@empa.ch}, \texttt{mohammadhossein.gorji@empa.ch}, \texttt{ivan.lunati@empa.ch}
}}
\date{}

\begin{document}

\maketitle

% REQUIRED
\begin{abstract}
A central challenge in model reduction of high-dimensional dynamical systems with random initial data is to preserve the marginal probability laws of selected observables while accurately approximating their temporal statistics. Markovian projection provides a memory-free reduced dynamics that preserves the resolved marginal probability flow, but generally loses trajectory-level variability induced by unresolved degrees of freedom. We introduce a marginal-compatible dynamical low-rank (PM-DLR) closure that restores unresolved temporal variability without altering the prescribed probability flow. The main structural ingredient is conditional centering, which projects candidate unresolved fluctuations onto the null space of the conditional-mean operator, thereby eliminating their contribution to the marginal probability flux. Dynamical low-rank approximation provides a rank-controlled representation of the unresolved dynamics, while marginal compatibility is imposed independently of rank. We establish exact marginal preservation for well-defined continuous-time dynamics with exact conditional centering and derive quantitative Wasserstein stability estimates accounting for projected-drift and centering errors. In the linear-Gaussian setting, we establish rank-dependent convergence of trajectories and averaged conditional path laws, while for general nonlinear systems we derive stability estimates in terms of representation and centering errors. An offline-online numerical realization combines probability-flow approximation, dynamical low-rank evolution, and numerical conditional centering. Numerical experiments involving nonlinear dissipative and Hamiltonian systems illustrate the approximation of conditional distributions and path-dependent statistics while maintaining approximate marginal compatibility. Comparisons with conventional DLR illustrate the benefits of the marginal-compatibility constraint, while computational benchmarks for coupled cubic dynamics demonstrate online efficiency for repeated conditional queries at prescribed empirical error tolerances.
\end{abstract}

% REQUIRED

% REQUIRED

\section{Introduction}

\subsection{Background}

High-dimensional dynamical systems with uncertain initial conditions
arise in many applications where only a small number of resolved
variables are of interest. Examples include statistical mechanics
\cite{grabert1982proj,_ttinger_2005,oettingerclosure},
kinetic theory \cite{Levermore01011997}, interacting-particle
systems \cite{Chaintron2022}, and complex networks
\cite{RevModPhys.87.925}.
Starting from microscopic evolution laws, one seeks effective
dynamics for selected observables while accounting for the
influence of unresolved degrees of freedom. A fundamental challenge in observable-based model reduction
is to reproduce both the one-time probability laws of the
resolved variables and their trajectory-level statistics.
These are distinct objectives. The marginal probability flow
describes the evolving distribution of the resolved state,
whereas conditional and multi-time statistics characterize
how individual trajectories evolve and remain correlated
through time. In particular, knowledge of all one-time
marginal distributions does not determine the joint
distributions at different times, nor the law of trajectories
conditioned on their initial resolved configuration.
Constructing computationally tractable reduced dynamics
that capture both types of information remains challenging. 

The Mori--Zwanzig (MZ) formalism
\cite{chorin2000MZ,Givon2005orthogdyn,
gouasmi2017memory,LIN2021109864}
provides a systematic approach to observable-based model
reduction. Through a projection operator, the evolution
of resolved variables is reformulated as a generalized
Langevin equation involving a Markovian contribution,
a memory integral, and an orthogonal dynamics term.
The memory and orthogonal dynamics account for the
influence of unresolved degrees of freedom and encode
temporal correlations absent from a purely Markovian
description. Although the MZ representation is formally exact,
its practical implementation requires approximating
the memory kernel and the unresolved orthogonal dynamics.
These quantities can be difficult to evaluate in
high-dimensional nonlinear systems. Several approaches therefore approximate memory effects through data-driven closures \cite{WANG2020109402}, extended-variable generalized Langevin formulations \cite{GLD,UncertaintyQuantificationGLE}, or coarse-grained dynamics with memory \cite{MemoryMZ}.
Such methods primarily seek to reproduce unresolved
temporal effects and selected trajectory statistics.
By construction alone, they do not enforce compatibility
with a prescribed marginal probability flow of the
resolved observables.

A complementary approach is provided by Markovian
projection and related mimicking results
\cite{gyongy1986mimicking,brunick2013mimicking}.
Rather than explicitly representing memory, Markovian
projection constructs effective coefficients by
conditioning the original dynamics with respect to
the evolving probability law. Under suitable assumptions,
the resulting Markovian process reproduces the one-time
marginal distributions of the selected observables. Markovian projection has been employed in mathematical
finance
\cite{Piterbarg2007MarkovianProjection,
BayerHappolaTempone2019StoppingRules},
molecular coarse-graining
\cite{legoll2010effective,WangLelievreNonlinear,
Legoll_nonreversible,DuongEtAl2018CoarseGraining,
LEGOLL20172841,HartmannNeureitherSharma2020CoarseGraining},
and stochastic reaction networks
\cite{BenHammoudaEtAl2024ImportanceSampling}.
The underlying mimicking theory has also been extended
to more general semimartingale settings
\cite{LarssonLong2024MarkovianProjections,
LarssonLong2026Functionals}. The principal advantage of Markovian projection is its compatibility with the prescribed marginal law. However, this property does not generally imply accurate reproduction of conditional trajectories, multi-time correlations, or path-dependent observables.
MZ reduction and Markovian projection therefore emphasize complementary aspects of the same model-reduction problem. The former, particularly in the context of optimal prediction, seeks to capture conditional statistics given the initial resolved state, whereas the latter constructs a marginally consistent effective dynamics. In practice, both approaches require approximations. However, rather than approximating the memory kernel and orthogonal dynamics, Markovian projection relies on the approximation of the evolving probability flow and the associated conditional expectations.
%Mori--Zwanzig reduction and Markovian projection therefore address complementary aspects of the same model-reduction problem: the former explicitly represents unresolved temporal effects, whereas the latter provides a marginally consistent effective evolution.

\subsection{Pseudo-Markovian projection and unresolved fluctuations}

In our previous work \cite{StaufferGorjiLunati2026}, we introduced a pseudo-Markovian decomposition for deterministic dynamical systems with random initial conditions. Let $X_t\in\mathbb R^N$ denote the full state evolving according to $\dot X_t=b(X_t)$, with $X_0\sim\mu_0$, and let $\hat X_t\in\mathbb R^m$, $m\ll N$, denote a prescribed set of resolved variables.
The resolved velocity admits the exact decomposition
\begin{equation}
    \dot{\hat X}_t=M_t(\hat X_t)+\zeta_t,
\end{equation}
where
\begin{equation}
    M_t(\hat x):=\mathbb E_{\mu_t}[\hat b(X)\mid\hat X=\hat x]
\end{equation}
is the time-dependent projected drift, with $\mu_t=\operatorname{Law}(X_t)$ and $\hat b$ denoting the resolved component of $b$. The orthogonal unresolved fluctuation $\zeta_t$ satisfies $\mathbb E[\zeta_t\mid\hat X_t]=0$.

This decomposition is local in time and involves no explicit memory integral. The projected drift incorporates full-order information through the evolving probability flow, while the orthogonal fluctuation retains the influence of the unresolved dynamics. In suitable settings, this probability flow can be approximated offline using polynomial chaos expansions \cite{Karniadakischaos,gorjichaos,StaufferGorjiLunati2026}. Once an approximation of the full probability flow is available, the projected drifts associated with different choices of resolved observables can be evaluated from the same representation.
Neglecting the orthogonal fluctuation yields the Markovian projection, which, under suitable regularity and uniqueness assumptions, reproduces the one-time marginal probability flow of the exact resolved dynamics. Nevertheless, the resulting surrogate generally loses important temporal variability, and its conditional trajectory law need not approximate that of the full-order resolved dynamics. This motivates the central question of the present work:
\begin{quote}
\sloppy \emph{How can unresolved trajectory variability be recovered within pseudo-Markovian projection without perturbing the prescribed marginal probability flow?}
\end{quote}

\subsection{Marginal-compatible dynamical low-rank closure}
We address this question by separating the
representation of unresolved fluctuations from
the requirement of marginal compatibility. Consider an augmented resolved dynamics of the form
\begin{equation}
    \dot{\hat Y}_t
    =
    M_t(\hat Y_t)+Z_t,
\end{equation}
where $Z_t$ is a stochastic fluctuation
generated by a reduced representation of the
unresolved dynamics. The contribution of $Z_t$ to the marginal
continuity equation is determined by its
conditional mean
\begin{equation}
    \mathbb E[Z_t\mid\hat Y_t].
\end{equation}
In particular, a sufficient condition for
the additional fluctuation to leave the
marginal probability flow unchanged is
\begin{equation}
    \mathbb E[Z_t\mid\hat Y_t]=0.
\end{equation}
This condition implies the general requirement of a divergence-free additional probability flux and is more restrictive in general when $m\geq 2$. It has two important advantages. First, it guarantees marginal compatibility
under the same uniqueness assumptions as
the underlying projected dynamics. Second, it preserves the orthogonality structure
of the exact pseudo-Markovian fluctuation. Indeed, conditional expectation defines an
orthogonal projection in $L^2$, and any
square-integrable candidate fluctuation $V_t$
can be projected onto the conditionally
centered subspace through
\begin{equation}
    Q_{\hat Y_t}V_t
    =
    V_t-\mathbb E[V_t\mid\hat Y_t].
\end{equation}
The resulting fluctuation is the closest
conditionally centered approximation of $V_t$
in the $L^2$ sense. This observation provides the structural
principle underlying our reduction strategy:
unresolved temporal variability can be modeled
using a suitable approximation method, while
marginal compatibility is imposed separately
through conditional centering. To obtain a computationally tractable
representation of unresolved dynamics,
we employ stochastic dynamical low-rank
approximation (DLR)
\cite{dlr,SapsisLermusiaux2009,
FepponLermusiaux2018}. 
\sloppy DLR approximates an evolving random state
on a time-dependent low-dimensional manifold.
Its dynamics is determined through an
optimal tangent-space projection of the
vector field evaluated at the reconstructed
low-rank state. The dynamically orthogonal formulation
provides a representation in terms of an
evolving mean, an orthonormal basis, and
stochastic latent coordinates.
Its mathematical properties have been
investigated in
\cite{ChoiSapsisKarniadakis2014,
MusharbashNobileZhou2015,
KazashiNobile2021,
KazashiNobileZoccolan2025}. In the present framework, DLR is not used
directly as a reduced surrogate for the
resolved variables.
Instead, it generates a rank-controlled
approximation of the unresolved trajectory
variability, from which a compatible
fluctuation is constructed.

More precisely, let
$\widetilde X_t^{(r)}$ denote the
reconstructed state obtained from a
rank-$r$ DLR representation.
The corresponding raw candidate fluctuation is
\begin{equation}
    V_t^{(r)}
    =
    \hat b(\widetilde X_t^{(r)})-M_t(\hat Y_t^{(r)}).
\end{equation}
The subtraction of the projected drift has no effect on the subsequent exact conditional centering, since it is a function of the conditioning variable.
We construct the centered fluctuation
\begin{equation}
    Z_t^{(r)}
    =
    V_t^{(r)}
    -
    \mathbb E
    [V_t^{(r)}\mid\hat Y_t^{(r)}],
\end{equation}
and define the augmented surrogate dynamics
\begin{equation}
    \dot{\hat Y}_t^{(r)}
    =
    M_t(\hat Y_t^{(r)})
    +
    Z_t^{(r)}.
\end{equation}
The two components of the construction
therefore have distinct roles. The DLR approximation controls the
representation of unresolved temporal
variability through its rank, whereas
conditional centering enforces compatibility
with the prescribed marginal flow. In particular, marginal compatibility
does not rely on the accuracy of the
low-rank representation itself.
At the ideal continuous-time level,
any rank is admissible, provided the
centered augmented dynamics exists and
the conditional expectation is evaluated
exactly. In numerical implementations, however, conditional expectations are evaluated approximately, for instance through regression or conditional quadrature, and the dynamics are discretized in time.
These approximations introduce marginal
compatibility errors that must be
distinguished from the low-rank
representation error.

\subsection{Relation to existing reduction methods}

Unlike conventional stochastic DLR \cite{dlr,SapsisLermusiaux2009,MusharbashNobileZhou2015}, which does not generally enforce marginal preservation, the present approach imposes compatibility with the prescribed marginal probability flow independently of the approximation rank.

This separation also distinguishes the present method from structure-preserving DLR formulations for Hamiltonian dynamics \cite{MusharbashNobileVidlickova2020,Pagliantini2021,dlr_symplectic}. Symplectic DLR seeks to preserve the geometric structure of reduced Hamiltonian dynamics, while conservative DLR formulations aim to preserve selected moments and their associated conservation laws \cite{EinkemmerLubich2019,EinkemmerJoseph2021}. The compatibility condition considered here instead concerns the entire marginal probability law of prescribed observables. These requirements are complementary. Indeed, we employ symplectic DLR for the Lennard--Jones Hamiltonian example considered in this work.

In contrast to MZ memory closures, our construction uses the probability-flow representation to determine the projected drift and a low-rank representation to approximate the unresolved fluctuations.

The marginal-preservation mechanism follows from the conditional-expectation structure underlying Markovian projection. The contribution of the present work is to incorporate this structure into a dynamical low-rank closure of unresolved trajectory variability, thereby separating the approximation of temporal statistics from the preservation of the resolved marginal probability flow.

\subsection{Contributions \& Organization}

The main contributions of this work
are summarized as follows.

\begin{enumerate}

\item
\textbf{Marginal-compatible fluctuation principle.}

We characterize additive velocity perturbations that are compatible with a prescribed resolved marginal probability flow.
We identify conditional centering as an explicit $L^2$-orthogonal projection onto a sufficient marginal-compatible subspace.

\item
\textbf{Dynamical low-rank closure of
unresolved trajectory variability.}

We introduce a reduced-order closure
in which stochastic DLR generates
temporally correlated candidate
fluctuations, while conditional centering
enforces marginal compatibility
independently of the DLR rank.

The resulting method provides a hierarchy
of reduced models, with rank zero
recovering noiseless pseudo-Markovian
projection.

\item
\textbf{Quantitative stability and
rank-dependent analysis.}

We establish exact marginal preservation
for the ideal continuous-time centered
dynamics and derive a quantitative
Wasserstein stability estimate that
accounts for projected-drift and
conditional-centering errors.

In the linear-Gaussian setting, we establish rank-dependent convergence of trajectories and averaged conditional path laws.

For general nonlinear dynamics, we derive stability estimates in terms of DLR representation and centering errors.

\item
\textbf{Numerical realization and validation.}

We develop an offline-online implementation
combining probability-flow approximation,
stochastic DLR, and empirical conditional
centering.

Numerical experiments involving
nonlinear dynamics and
Hamiltonian systems investigate
conditional distributions,
path-dependent statistics,
rank-dependent approximation errors,
and compatibility with the resolved
marginal flow.
Direct comparisons with conventional DLR, which does not generally guarantee marginal preservation, illustrate the benefits of conditional centering, including for nonlinear collective observables such as the internal stress tensor of an interacting particle system.

\end{enumerate}

The remainder of the paper is organized
as follows.
Section~\ref{sec:prelim} introduces
the problem formulation and recalls
pseudo-Markovian projection.
Section~\ref{sec:main idea}
presents the marginal-compatible
fluctuation principle and the DLR closure.
Section~\ref{sec:theoretical results}
develops the mathematical analysis.
Section~\ref{sec:numerical scheme}
describes the numerical implementation
and computational complexity.
Section~\ref{sec:numerical exp}
presents the numerical experiments.
Finally, Section~\ref{sec:conclusions}
summarizes the main conclusions and
remaining challenges.

\section{Preliminaries}
\label{sec:prelim}

\subsection{Notation}
Let $(\Omega,\mathcal A,\mathbb P)$ be a probability space,
and let $L^2(\Omega;\mathbb R^N)$ denote the Hilbert space of
square-integrable $\mathbb R^N$-valued random variables,
equipped with the inner product
\begin{align}
    \langle X,Y\rangle_{L^2}
    :=\mathbb E[X^\top Y].
\end{align}
We denote by $\mathcal P_2(\Gamma)$ the space of probability
measures on $\Gamma\subseteq\mathbb R^N$ with finite second
moments.
Consider a high-dimensional dynamical system with deterministic
evolution and random initial conditions
\begin{align}
    \label{eq:highdimsyst}
    \frac{d}{dt}X_t=b(X_t),
    \qquad X_0\sim\mu_0,
\end{align}
where $X_t\in\Gamma$ and $b:\Gamma\to\mathbb R^N$
is the vector field. We denote by
$\mu_t:=\operatorname{Law}(X_t)$ the one-time probability
law and by $\{\mu_t\}_{t\in\mathcal T}$ the associated
probability flow.
The generator of the dynamics is
$L\varphi=b\cdot\nabla\varphi$, and its adjoint
$L^*$ governs the evolution of the probability law
through the Liouville equation
\begin{align}
    \partial_t\mu_t
    =L^*\mu_t
    =-\nabla\cdot(b\mu_t).
\end{align}
For the theoretical development, we consider a prescribed set of resolved variables
\begin{align}
    \hat X:=(X_1,\ldots,X_m)
    \in\hat\Gamma\subseteq\mathbb R^m,
    \qquad m\ll N.
\end{align}
The full state is decomposed as
$X=(\hat X,X^\perp)$, where $X^\perp$ denotes
the unresolved variables. The resolved marginal law
is denoted by
\begin{align}
    \hat\mu_t:=\operatorname{Law}(\hat X_t).
\end{align}
Given $g\in L^2(\Gamma,\mu_t;\mathbb R^k)$, we introduce the time-dependent conditional-expectation projection operator
\begin{align}
    (P_tg)(X_t):=\mathbb E[g(X_t)\mid\hat X_t].
\end{align}
The complementary projection is denoted by $Q_t:=I-P_t$.
The operator $P_t$ is the orthogonal projection
in $L^2(\Gamma,\mu_t;\mathbb R^k)$ onto the closed subspace
of functions measurable with respect to the
resolved variables. In particular,
\begin{align}
    \mathbb E_{\mu_t}
    \left[
        (Q_tg)(X_t)\cdot h(\hat X_t)
    \right]
    =0
\end{align}
for every square-integrable function
$h:\hat\Gamma\to\mathbb R^k$.
The time dependence of $P_t$ arises from the evolving
full-order probability law $\mu_t$.

\subsection{Pseudo-Markovian projection and conditional statistics}

Consider the full-order dynamics \eqref{eq:highdimsyst}
and let
\begin{align}
    \hat b(X):=(b_1(X),\ldots,b_m(X))
\end{align}
denote the resolved component of the vector field. 
Following our previous work
\cite{StaufferGorjiLunati2026},
we define the time-dependent projected drift
\begin{align}
    \label{eq:projected_drift}
    M_t(\hat x)
    :=
    \mathbb E_{\mu_t}
    [\hat b(X)\mid\hat X=\hat x].
\end{align}
Since $\dot{\hat X}_t=\hat b(X_t)$,
the resolved dynamics admits the exact
pseudo-Markovian decomposition
\begin{align}
    \label{eq:pseudo_markovian_decomposition}
    \frac{d}{dt}\hat X_t
    =
    M_t(\hat X_t)+\zeta_t,
\end{align}
where
\begin{align}
    \label{eq:exact_orthogonal_noise}
    \zeta_t
    :=
    \hat b(X_t)-M_t(\hat X_t)
    =(Q_t\hat b)(X_t).
\end{align}
By construction
\begin{align}
    \mathbb E_{\mu_t}[\zeta_t\mid\hat X_t]=0.
\end{align}
Consequently, $\zeta_t$ is orthogonal in $L^2$
to every square-integrable function of the
current resolved state. In particular
\begin{align}
    \mathbb E_{\mu_t}[\zeta_t]&=0,\\
    \mathbb E_{\mu_t}
    [\zeta_t\cdot M_t(\hat X_t)]&=0.
\end{align}
The decomposition
\eqref{eq:pseudo_markovian_decomposition}
is exact and local in time. However, it is not
closed in the resolved variables because the
orthogonal fluctuation $\zeta_t$ still depends
on the unresolved degrees of freedom.
Neglecting this fluctuation yields the noiseless
pseudo-Markovian surrogate
\begin{align}
    \label{eq:mark proj dyn}
    \frac{d}{dt}\hat Y_t
    =
    M_t(\hat Y_t),
    \qquad
    \hat Y_0\sim\hat\mu_0.
\end{align}
The central property of this construction is
the preservation of the one-time resolved
probability flow. Indeed, for every smooth test function $\varphi\in C_c^\infty(\hat\Gamma)$, the exact dynamics gives
\begin{align}
    \frac{d}{dt}
    \mathbb E[\varphi(\hat X_t)]
    &=
    \mathbb E[
        \nabla\varphi(\hat X_t)
        \cdot\hat b(X_t)
    ]\\
    &=
    \mathbb E[
        \nabla\varphi(\hat X_t)
        \cdot M_t(\hat X_t)
    ],
\end{align}
where the second equality follows from the
tower property of conditional expectation.
Therefore, the resolved marginal law satisfies
the continuity equation
\begin{align}
    \label{eq:mark proj measure}
    \partial_t\hat\mu_t
    +
    \nabla_{\hat x}\cdot(M_t\hat\mu_t)
    =0.
\end{align}
The law $\nu_t:=\operatorname{Law}(\hat Y_t)$
of the noiseless surrogate
\eqref{eq:mark proj dyn} satisfies the same
continuity equation, with
$\nu_0=\hat\mu_0$. Under uniqueness of its
measure-valued solution, we obtain
\begin{align}
    \operatorname{Law}(\hat Y_t)
    =
    \hat\mu_t,
    \qquad t\in\mathcal T.
\end{align}
This marginal-preservation property is the basis of the pseudo-Markovian reduction introduced in \cite{StaufferGorjiLunati2026}.
Although the above formulation is presented for coordinate projections, it extends naturally to nonlinear resolved observables $\hat X=h(X)$, where $h:\Gamma\to\mathbb R^m$ is continuously differentiable. In this case, the resolved velocity is given by $\hat b(X):=(Lh)(X)$, where $L$ acts componentwise. The pseudo-Markovian decomposition and the marginal-preservation property remain valid under the corresponding regularity, integrability, and uniqueness assumptions. In the theoretical analysis of Section~\ref{sec:theoretical results}, we restrict our attention to coordinate projections.

\ \\ \
However, equality of the one-time marginal laws does not imply equality of conditional or multi-time statistics. The conditional distribution $\operatorname{Law}(\hat X_t\mid\hat X_0)$, together with the initial marginal $\hat\mu_0$, determines the two-time joint law at times $0$ and $t$. More generally, the conditional path law determines the statistics of path-dependent observables, such as first-passage times. Although the noiseless surrogate \eqref{eq:mark proj dyn} reproduces $\hat\mu_t$, it generally does not reproduce these conditional statistics, since the unresolved fluctuation $\zeta_t$ contributes to their temporal dependence. The approximation of this fluctuation must therefore be compatible with the prescribed resolved marginal probability flow. The corresponding compatibility condition is developed in Section~\ref{sec:main idea}.
\section{Main idea}\label{sec:main idea}

We construct a reduced representation of the unresolved fluctuations in the pseudo-Markovian decomposition while retaining the prescribed marginal probability flow. Two operations are kept separate: dynamical low rank generates a candidate fluctuation with temporal correlations, while conditional centering imposes compatibility with the resolved probability flux.

\subsection{Marginal-compatible fluctuations}

Recall from Section~\ref{sec:prelim} that the resolved marginal law satisfies Eq.~\eqref{eq:mark proj measure}
\begin{align}
 \partial_t\hat\mu_t+\nabla_{\hat x}\cdot(M_t\hat\mu_t)=0,\qquad M_t(\hat x)=\mathbb E_{\mu_t}[\hat b(X)\mid\hat X=\hat x].
\end{align}
Consider the perturbed reduced dynamics
\begin{align}\label{eq:perturbed}
 d\hat Y_t=\bigl(M_t(\hat Y_t)+V_t\bigr)\,dt,\qquad \hat Y_0\sim\hat\mu_0,
\end{align}
where $V_t\in\mathbb R^m$ is a candidate unresolved velocity. Assume that $\hat Y_t$ has almost surely absolutely continuous paths and that $\mathbb E\int_0^T(|M_t(\hat Y_t)|+|V_t|)\,dt<\infty$. Set $\nu_t:=\operatorname{Law}(\hat Y_t)$ and $p_t:=\operatorname{Law}(\hat Y_t,V_t)$. For $\varphi\in C_c^\infty(\hat\Gamma)$, the chain rule and conditional expectation give
\begin{align}
 \frac{d}{dt}\int\varphi(\hat x)\,\nu_t(d\hat x)
 &=\int\nabla\varphi(\hat x)\cdot\bigl(M_t(\hat x)+\bar V_t(\hat x)\bigr)\,\nu_t(d\hat x),\\
 \bar V_t(\hat x)&:=\mathbb E_{p_t}[V_t\mid\hat Y_t=\hat x].
\end{align}
Hence, in the distributional sense
\begin{align}\label{eq:perturbed-CE}
 \partial_t\nu_t+\nabla_{\hat x}\cdot\bigl[(M_t+\bar V_t)\nu_t\bigr]=0.
\end{align}
The general condition for the perturbation to leave the marginal probability flow unchanged is
\begin{align}\label{eq:general_marginal_compatibility}
 \nabla_{\hat x}\cdot(\bar V_t\nu_t)=0.
\end{align}
Then $\nu_t$ solves the same continuity equation as $\hat\mu_t$ and if $\nu_0=\hat\mu_0$ and the equation is unique in the relevant measure class, $\nu_t=\hat\mu_t$. %Condition~\eqref{eq:general_marginal_compatibility} does not require $\bar V_t=0$: in several resolved dimensions nonzero conditional velocities may produce divergence-free probability fluxes. %Conditional centering is a stronger sufficient condition.
%Conditional centering, $\mathbb E_{p_t}[V_t\mid\hat Y_t]=0$, implies $\bar V_t=0$ and is therefore a stronger sufficient condition for marginal compatibility.
Conditional centering, $\mathbb E_{p_t}[V_t\mid\hat Y_t]=0$, implies $\bar V_t=0$ and is therefore a sufficient condition for marginal compatibility. For a scalar resolved variable on $\mathbb R$, this condition is also necessary whenever $\bar V_t\nu_t$ is a finite signed measure. Indeed, the distributional identity $\partial_{\hat x}(\bar V_t\nu_t)=0$ implies that this measure is a constant multiple of Lebesgue measure, which must vanish by finiteness. In higher dimensions, nonzero conditional velocities may instead produce divergence-free probability fluxes satisfying condition~\eqref{eq:general_marginal_compatibility}.

\subsection{Geometrical interpretation and conditional centering}

\begin{figure}[t]
    \centering
    \includegraphics[width=0.6\textwidth]{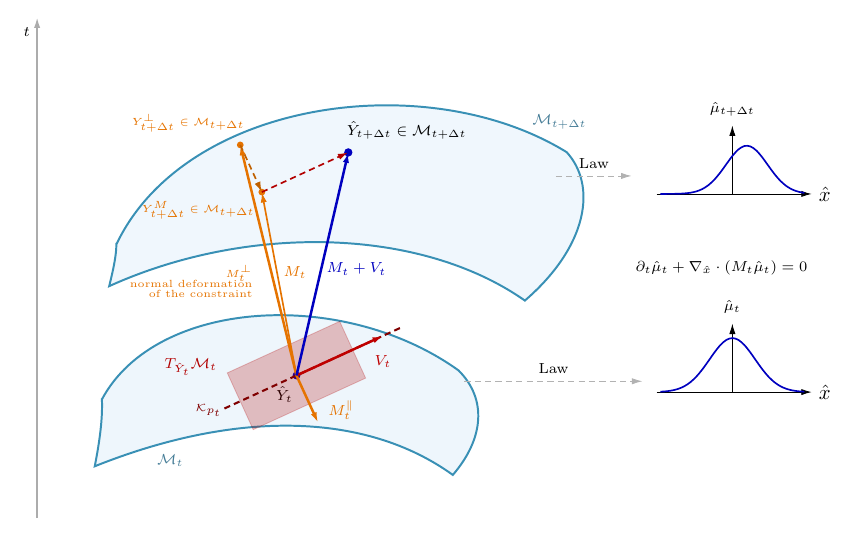}
    \caption{Geometrical illustration of marginal-compatible fluctuations. The set $\mathcal M_{p_t}^{\hat\mu_t}$ represents resolved random variables with prescribed law. The space $\mathcal V_{p_t}^{\hat\mu_t}$ consists of directions satisfying the linearized fixed-law constraint. The conditionally centered subspace $\mathcal K_{p_t}$ provides an explicit class of compatible directions. The normal component of the projected drift governs the instantaneous evolution of the prescribed marginal law.}
    \label{fig:geometrical_inter}
\end{figure}

For fixed $t$, consider the set of resolved random variables with prescribed marginal law
\begin{align}
    \mathcal M_{p_t}^{\hat\mu_t}:=\{Y\in L^2(p_t;\mathbb R^m):\operatorname{Law}_{p_t}(Y)=\hat\mu_t\}.
\end{align}
For a perturbation $Y_\varepsilon=\hat Y_t+\varepsilon V$ and any $\varphi\in C_c^\infty(\hat\Gamma)$,
\begin{align}
    \left.\frac{d}{d\varepsilon}\mathbb E_{p_t}[\varphi(Y_\varepsilon)]\right|_{\varepsilon=0}=\mathbb E_{p_t}[V\cdot\nabla\varphi(\hat Y_t)].
\end{align}
We therefore introduce the linearized marginal-compatible velocity space
\begin{align}
    \mathcal V_{p_t}^{\hat\mu_t}:=\Bigl\{V\in L^2(p_t;\mathbb R^m):\mathbb E_{p_t}[V\cdot\nabla\varphi(\hat Y_t)]=0\quad\forall\varphi\in C_c^\infty(\hat\Gamma)\Bigr\}.
\end{align}
The space $\mathcal V_{p_t}^{\hat\mu_t}$ is a closed linear subspace of $L^2(p_t;\mathbb R^m)$, being the intersection of kernels of continuous linear functionals. When $\nu_t=\hat\mu_t$, it may be interpreted formally as the tangent space $T_{\hat Y_t}\mathcal M_{p_t}^{\hat\mu_t}$, without assuming a smooth Hilbert-manifold structure. For $M_t(\hat Y_t)\in L^2(p_t;\mathbb R^m)$, the orthogonal decomposition \begin{align}     M_t(\hat Y_t)=M_t^\parallel+M_t^\perp,\qquad     M_t^\parallel\in\mathcal V_{p_t}^{\hat\mu_t},\quad     M_t^\perp\in(\mathcal V_{p_t}^{\hat\mu_t})^\perp, \end{align} separates the component tangent to the linearized fixed-law constraint from the normal component governing the instantaneous evolution of the marginal law (see Figure~\ref{fig:geometrical_inter}).

Motivated by the conditional orthogonality of the exact pseudo-Markovian fluctuation, we select the subspace
\begin{align}
    \mathcal K_{p_t}:=\{V\in L^2(p_t;\mathbb R^m):\mathbb E_{p_t}[V\mid\hat Y_t]=0\}=\ker(P_{p_t,\hat Y_t}),
\end{align}
where $P_{p_t,\hat Y_t}V:=\mathbb E_{p_t}[V\mid\hat Y_t]$. By the tower property, $\mathcal K_{p_t}\subseteq\mathcal V_{p_t}^{\hat\mu_t}$. Conditional centering thus preserves not only the marginal law but also the projected conditional velocity, since $\mathbb E_{p_t}[M_t(\hat Y_t)+V\mid\hat Y_t]=M_t(\hat Y_t)$ for every $V\in\mathcal K_{p_t}$.

\begin{proposition}[Conditional-centering projection]\label{prop:conditional-centering}
For $V\in L^2(\Omega;\mathbb R^m)$ and a random variable $Y$, let $\mathcal K_Y:=\{Z\in L^2(\Omega;\mathbb R^m):\mathbb E[Z\mid Y]=0\}$. Then $Q_YV:=V-\mathbb E[V\mid Y]$ is the $L^2$-orthogonal projection onto $\mathcal K_Y$, and
\begin{align}
    Q_YV=\underset{Z\in\mathcal K_Y}{\operatorname{argmin}}\,\mathbb E[|V-Z|^2].
\end{align}
\end{proposition}
\begin{proof}
Conditional expectation is the orthogonal projection onto the closed subspace of $\sigma(Y)$-measurable square-integrable random variables. Its orthogonal complement is $\mathcal K_Y$.
\end{proof}
Given any candidate $V_t$, we define
\begin{align}\label{eq:build noise}
    Z_t=(I-P_{p_t,\hat Y_t})V_t=V_t-\mathbb E_{p_t}[V_t\mid\hat Y_t].
\end{align}
The ideal surrogate becomes
\begin{align}\label{eq:surrogate with noise}
    d\hat Y_t=\bigl(M_t(\hat Y_t)+Z_t\bigr)\,dt,\qquad\hat Y_0\sim\hat\mu_0.
\end{align}
Provided a solution exists with the stated integrability, Corollary~\ref{thm:consistent-noise} establishes $\operatorname{Law}(\hat Y_t)=\hat\mu_t$. Since the centering map depends on the evolving joint law, existence and uniqueness do not follow from the projection identity (Appendix~\ref{app:well-posedness}). The same conditional-centering operator appears in orthogonal coupling dynamics \cite{SadrMohajerinEsfahaniGorji2024}, but here it constrains fluctuations around a prescribed projected drift.

%\subsection{Polynomial chaos approximation of the probability flow}
\subsection{Probability-flow approximation}

The construction of marginal-compatible surrogate trajectories requires knowledge of the projected drift $M_t$, which governs the evolution of the resolved probability law. Evaluating this drift requires computing a conditional expectation with respect to the full-order law $\mu_t$.
In practice, when the probability flow is not available explicitly, we approximate the evolution of the full-order probability law using polynomial chaos expansion (PCE), from which we estimate the projected drift. This approximation is performed independently of the DLR approximation used to construct the orthogonal fluctuations. The numerical procedure is described in Section~\ref{sec:proba_flow}.

\subsection{Marginal-compatible noise from dynamical low rank}
We now select a rank-controlled model for the candidate unresolved velocity. Since the resolved velocity $\hat b(X)$ generally depends on both resolved and unresolved variables, we reconstruct a full state to approximate the unresolved fluctuation. Let $R_t^{(r)}\in\mathbb R^{N_R}$ denote the DLR state, where $r$ is the approximation rank and $N_R$ is the ambient dimension of the state approximated by DLR. We define the reconstructed full state
\begin{align}
    \widetilde X_t^{(r)}:=\mathcal R(\hat Y_t^{(r)},R_t^{(r)}).
\end{align}
Two constructions are possible, depending on whether DLR is applied to the full state or only to its unresolved component.

\paragraph{Full-state DLR}
Here $N_R=N$ and $R_t^{(r)}$ approximates the full state $X_t$, so $\widetilde X_t^{(r)}=R_t^{(r)}$. Unlike conventional DLR, the resolved component $\hat R_t^{(r)}$ is not used directly as a surrogate for the resolved dynamics. Instead, the DLR state is used to generate a candidate fluctuation, which is subsequently centered conditionally on $\hat Y_t^{(r)}$. Consequently, the DLR approximation error affects the representation of the unresolved fluctuation, while the projected conditional velocity and the marginal probability flow are preserved independently of rank, provided that the projected drift and conditional centering are exact and the centered dynamics exists under the stated assumptions. This formulation is used in the linear-Gaussian rank theorem of Section~\ref{sec:theoretical results}.

\paragraph{Bath-only DLR}
Here $N_R=N-m$ and $R_t^{(r)}$ approximates the unresolved component $X_t^\perp$. The reconstructed state is
\begin{align}\label{eq:bath_reconstruction}
    \widetilde X_t^{(r)}=(\hat Y_t^{(r)},R_t^{(r)}).
\end{align}
This formulation keeps the conditioning variable explicit and is used in the distinguished-particle Hamiltonian experiments. The bath dynamics depends on the resolved surrogate through the reconstructed vector field.

\subsubsection{Dynamical low-rank approximation}

The role of DLR in the present framework is to approximate the unresolved trajectory variability rather than the resolved probability flow itself. Consequently, the low-rank representation need not accurately reproduce all statistics of the full state. The full-state formulation has the advantage that the DLR approximation can be constructed independently of the choice of resolved variables and reused for different observables. The bath-only formulation instead exploits a prescribed resolved--unresolved decomposition and uses the resolved surrogate explicitly in the reconstruction. The relative accuracy of the two formulations depends on the dynamics and the selected observables.

We use the affine stochastic DLR representation \cite{dlr,SapsisLermusiaux2009,FepponLermusiaux2018}
\begin{align}\label{eq:DLR}
    R_t^{(r)}=m_t+U_tz_t,\qquad m_t\in\mathbb R^{N_R},\quad U_t\in\mathbb R^{N_R\times r},\quad U_t^\top U_t=I_r,\quad \mathbb E[z_t]=0,
\end{align}
where $m_t=\mathbb E[R_t^{(r)}]$ and $z_t\in L^2(\Omega;\mathbb R^r)$ comprises the stochastic latent coordinates. We fix the ambiguity associated with orthogonal changes of latent coordinates through the dynamically orthogonal gauge $U_t^\top\dot U_t=0$. The initial basis and latent coordinates can be obtained by POD or through problem-adapted constructions, as described in Section~\ref{sec:numerical_DLR}.
The DLR evolution is defined by the Dirac--Frenkel principle, which selects the velocity in the tangent space of the rank-$r$ stochastic manifold $\mathcal M_r$ closest to the vector field evaluated at the reconstructed state. In the full-state setting, $F_t=b(R_t^{(r)})$, whereas in the bath-only setting
\begin{align}
    F_t=b^\perp(\hat Y_t^{(r)},R_t^{(r)}).
\end{align}
An admissible tangent-space velocity takes the form $\delta R=\delta m+\delta U z_t+U_t\delta z$, with $U_t^\top\delta U=0$ and $\mathbb E[\delta z]=0$. The variational condition reads
\begin{align}\label{eq:DLR_Dirac_Frenkel_main}
    \dot R_t^{(r)}=\underset{\delta R\in T_{R_t^{(r)}}\mathcal M_r}{\operatorname{argmin}}\,\mathbb E[|\delta R-F_t|^2].
\end{align}
With $\overline F_t:=\mathbb E[F_t]$ and $C_t:=\mathbb E[z_tz_t^\top]$, the dynamically orthogonal factor equations are
\begin{align}\label{eq:DLR_factor_main}
    \dot m_t&=\overline F_t,\\
    \dot z_t&=U_t^\top(F_t-\overline F_t),\\
    \dot U_t&=(I_{N_R}-U_tU_t^\top)\mathbb E[(F_t-\overline F_t)z_t^\top]C_t^{-1}.
\end{align}
These equations require $C_t$ to remain nonsingular. Their full-state specialization coincides with the stochastic DLR equations reviewed in Appendix~\ref{sec:stochastic_dlr}; see also \cite{MusharbashNobileZhou2015,KazashiNobile2021}.
While the full-state DLR evolution is autonomous, the bath-only evolution depends on the resolved surrogate through $F_t$. In principle, the DLR manifold and the resolved surrogate therefore evolve jointly in the bath-only formulation. In our numerical implementation, however, the DLR manifold is constructed offline, with the resolved variables advanced directly by the resolved component of the reconstructed vector field. The pseudo-Markovian decomposition and conditional-centering correction are introduced subsequently, using the precomputed DLR manifold, as described in Section~\ref{sec:numerical scheme}.
The rank $r$ controls the representation of unresolved trajectory variability, but rank refinement does not generally imply monotone error reduction. In contrast, marginal compatibility is imposed independently of rank through conditional centering, provided that the projected drift and centering are exact and the centered dynamics satisfies the stated assumptions. For Hamiltonian systems, symplectic DLR can additionally preserve geometric structure, as reviewed in Appendix~\ref{sec:symplectic}.

\subsubsection{Centered low-rank fluctuation and coupled surrogate}

The reconstructed state generates the raw candidate fluctuation
\begin{align}\label{eq:lowrank noise}
    V_t^{(r)}:=\hat b(\widetilde X_t^{(r)})-M_t(\hat Y_t^{(r)}).
\end{align}
The low-rank reconstruction generally introduces a nonzero conditional mean of $V_t^{(r)}$ given $\hat Y_t^{(r)}$. Define
\begin{align}
    p_t^{(r)}:=\operatorname{Law}(\hat Y_t^{(r)},V_t^{(r)}),\qquad
    c_t^{(r)}(\hat y):=\mathbb E_{p_t^{(r)}}[V_t^{(r)}\mid\hat Y_t^{(r)}=\hat y].
\end{align}
We project the raw fluctuation onto the conditionally centered subspace by
\begin{align}\label{eq:recentered}
    Z_t^{(r)}:=V_t^{(r)}-c_t^{(r)}(\hat Y_t^{(r)}).
\end{align}
By construction, $\mathbb E_{p_t^{(r)}}[Z_t^{(r)}\mid\hat Y_t^{(r)}]=0$. The ideal PM--DLR surrogate therefore satisfies
\begin{align}\label{eq:PMDLR_coupled}
    d\hat Y_t^{(r)}=\bigl[M_t(\hat Y_t^{(r)})+Z_t^{(r)}\bigr]dt,\qquad \hat Y_0^{(r)}\sim\hat\mu_0.
\end{align}
Since $M_t(\hat Y_t^{(r)})$ is measurable with respect to $\hat Y_t^{(r)}$, it cancels under conditional centering, yielding
\begin{align}\label{eq:PMDLR_central}
    \boxed{\quad\dot{\hat Y}_t^{(r)}=M_t(\hat Y_t^{(r)})+\hat b(\widetilde X_t^{(r)})-\mathbb E[\hat b(\widetilde X_t^{(r)})\mid\hat Y_t^{(r)}].\quad}
\end{align}
Equivalently, using the raw candidate fluctuation $V_t^{(r)}$, we obtain
\begin{align}\label{eq:PMDLR_raw_form}
    \dot{\hat Y}_t^{(r)}=\hat b(\widetilde X_t^{(r)})-c_t^{(r)}(\hat Y_t^{(r)}).
\end{align}
The first form emphasizes the separation between the projected drift and the centered fluctuation, while the second is useful for implementation.

A fundamental property of the PM--DLR construction is that, under the assumptions of Corollary~\ref{thm:consistent-noise}, the prescribed marginal probability flow is preserved exactly at any approximation rank. Unlike conventional DLR, marginal preservation does not rely on the accuracy of the low-rank representation. The latter controls the approximation of unresolved trajectory variability, while the projected drift and conditional centering ensure marginal compatibility. Accuracy of the conditional path law additionally requires control of the DLR representation error and the population-centering correction, as addressed in Section~\ref{sec:theoretical results}.

At the population level, the resulting dynamics are law dependent: the conditional mean is computed under the law generated by the coupled surrogate itself. The existence of such a centered process is therefore required for the marginal-preservation result. The practical offline-online realization of Section~\ref{sec:numerical scheme} separates the construction of the time-dependent DLR manifold from the subsequent centering calibration.

\paragraph{Population versus empirical centering}
In computations, $M_t$ is replaced by $\widetilde M_t$ and the population conditional mean $c_t^{(r)}$ by a fitted map $\widetilde c_t^{(r)}$. The implemented equation has the form
\begin{align}\label{eq:PMDLR_empirical}
    \dot{\hat Y}_t^{(r)}=\widetilde M_t(\hat Y_t^{(r)})+\widetilde V_t^{(r)}-\widetilde c_t^{(r)}(\hat Y_t^{(r)}),\qquad
    \widetilde V_t^{(r)}=\hat b(\widetilde X_t^{(r)})-\widetilde M_t(\hat Y_t^{(r)}).
\end{align}
Here $\widetilde c_t^{(r)}$ approximates the conditional mean of the raw fluctuation $\widetilde V_t^{(r)}$. Equivalently, one may approximate the conditional mean of the candidate resolved velocity and subtract the implemented projected drift pointwise.
The two representations are equivalent at the population level, although their finite-dimensional approximations may differ.
Let $c_t^{\star,r}(\hat y):=\mathbb E[\widetilde V_t^{(r)}\mid\hat Y_t^{(r)}=\hat y]$ denote the population conditional mean of the implemented raw fluctuation. Then
\begin{align}
    \mathbb E[\widetilde V_t^{(r)}-\widetilde c_t^{(r)}(\hat Y_t^{(r)})\mid\hat Y_t^{(r)}=\hat y]
    =c_t^{\star,r}(\hat y)-\widetilde c_t^{(r)}(\hat y).
\end{align}
The conditional mean of the numerically centered fluctuation thus measures the residual error in the centering approximation. %Exact preservation at any rank applies only to the ideal continuous-time, exactly centered construction, not automatically to the empirical discretization. 
In the numerical realization, deviations from exact marginal preservation arise from the approximation of the projected drift, empirical conditional centering, and time discretization, rather than directly from the low-rank truncation. The effects of the projected-drift and centering errors are quantified in Section~\ref{sec:theoretical results}.

After the time-dependent DLR manifold has been trained and frozen, the global centering map is learned offline under the resulting global surrogate law and is then reused for conditional online trajectories. The detailed training and calibration protocol is given in Section~\ref{sec:numerical scheme}.

\begin{remark}[Zero-rank limit]\label{rem:zero_rank}
At rank zero the low-rank representation has no stochastic latent coordinates. In the full-state formulation, $\widetilde X_t^{(0)}=m_t$; in the bath-only formulation, $\widetilde X_t^{(0)}=(\hat Y_t^{(0)},m_t^\perp)$. In either case, $\widetilde X_t^{(0)}$ is measurable with respect to $\hat Y_t^{(0)}$ (with deterministic offline means). Therefore the raw candidate fluctuation $V_t^{(0)}=\hat b(\widetilde X_t^{(0)})-M_t(\hat Y_t^{(0)})$ is itself $\hat Y_t^{(0)}$-measurable, and
\begin{align}
    c_t^{(0)}(\hat Y_t^{(0)})=V_t^{(0)},\qquad Z_t^{(0)}=0.
\end{align}
The ideal rank-zero PM--DLR dynamics thus reduces exactly to the noiseless pseudo-Markovian surrogate, i.e., the Markovian projection $d\hat Y_t^{(0)}=M_t(\hat Y_t^{(0)})\,dt$. Recovery of the exact resolved dynamics at maximal rank additionally requires a consistent reconstruction, coupling of initial data, and a well-defined self-consistent centered evolution.
\end{remark}

\section{Theoretical results}\label{sec:theoretical results}

We distinguish marginal compatibility from trajectory accuracy. Exact conditional centering enforces the former at any fixed rank, provided the law-dependent process exists. Trajectory accuracy additionally depends on the DLR reconstruction and the centering correction. We first quantify approximate marginal preservation, then establish rank convergence in the linear-Gaussian case and derive stability estimates for general nonlinear dynamics.

\subsection{Assumptions and projected probability flow}

Fix $T>0$. We use the following assumptions unless otherwise stated.
\begin{enumerate}
\item[(A1)] The full system \eqref{eq:highdimsyst} has a global solution on $[0,T]$, the autonomous field $b:\mathbb R^N\to\mathbb R^N$ is globally Lipschitz, and $\mu_0\in\mathcal P_2(\mathbb R^N)$. Absolute continuity of $\mu_0$ is not required.
\item[(A2)] The conditional kernels $\mu_t^{\hat x}=\operatorname{Law}(X_t\mid\hat X_t=\hat x)$ admit versions satisfying $\mathcal W_1(\mu_t^{\hat x},\mu_t^{\hat y})\le K_t|\hat x-\hat y|$ with $K\in L^1(0,T)$.
\item[(A3)] The projected drift $M_t(\hat x)=\mathbb E_{\mu_t}[\hat b(X)\mid\hat X=\hat x]$ admits a jointly Borel version satisfying the spatial Lipschitz bound implied by (A2), with integrable-in-time linear growth.
\end{enumerate}
Existence of conditional kernels is standard on Euclidean spaces, the substantive assumption in (A2) is the Lipschitz version. In results concerning only the continuity equation, (A2) may be replaced by direct spatial Lipschitz regularity of $M_t$.

\begin{proposition}[Lipschitzness of conditional expectation]\label{prop:lipschitz mckean-vlasov}
Under (A2), if $f:\mathbb R^N\to\mathbb R^k$ is globally Lipschitz, then
\begin{align}
 |\mathbb E_{\mu_t}[f(X)\mid\hat X=\hat x]-\mathbb E_{\mu_t}[f(X)\mid\hat X=\hat y]|
 \le \operatorname{Lip}(f)K_t|\hat x-\hat y|.
\end{align}
In particular $M_t$ is $L_t$-Lipschitz, with $L_t=\operatorname{Lip}(\hat b)K_t$.
\end{proposition}
\begin{proof}
Apply Kantorovich--Rubinstein duality to each scalar function $u\cdot f$, with $|u|=1$, and take the supremum over $u$.
\end{proof}
We now state the marginal-preservation property discussed in Section~\ref{sec:prelim} under the specific assumptions (A1)--(A3), following \cite{StaufferGorjiLunati2026}.
\begin{proposition}[Marginal preservation by noiseless projection]\label{prop:deterministic}
Under (A1)--(A3), the process $\dot{\bar Y}_t=M_t(\bar Y_t)$ with $\bar Y_0\sim\hat\mu_0$ satisfies $\operatorname{Law}(\bar Y_t)=\hat\mu_t$. Moreover $M_t(\hat X_t)$ is the $L^2(\mu_t;\mathbb R^m)$ projection of the \emph{resolved velocity} $\hat b(X_t)$ onto functions of $\hat X_t$.
\end{proposition}
\begin{proof}
The chain rule and conditional expectation show that $\hat\mu_t$ solves $\partial_t\hat\mu_t+\nabla\cdot(M_t\hat\mu_t)=0$. The law of $\bar Y_t$ solves the same equation with the same initial data. Spatial Lipschitzness gives uniqueness by characteristics. The last assertion is the $L^2$ projection property of conditional expectation.
\end{proof}

\subsection{Quantitative marginal stability and exact preservation}
The following result applies a standard Wasserstein stability argument for the continuity equation to quantify the effects of projected-drift and conditional-centering errors on the resolved marginal probability flow. In particular, it identifies the conditional mean of the unresolved fluctuation, rather than the fluctuation itself, as the relevant quantity for marginal stability.
\begin{theorem}[Marginal stability under drift and centering defects]\label{thm:approx-marginal-stability}
Let $(\hat\mu_t)_{t\in[0,T]}$ be a narrowly continuous solution in $\mathcal P_2(\mathbb R^m)$ of the continuity equation with jointly Borel drift $M_t$, assumed $L_t$-Lipschitz in space, with $L\in L^1(0,T)$ and integrable linear growth. Let an \emph{existing} absolutely continuous process satisfy
\begin{align}\label{eq:approx_centered_dynamics_theory}
 \hat Y_t=\hat Y_0+\int_0^t[\widetilde M_s(\hat Y_s)+Z_s]ds,
\end{align}
Assume that $\widetilde M$ is jointly Borel, that $Z_t$ is jointly measurable and integrable for almost every $t$, and that $\mathbb E\int_0^T|\widetilde M_s(\hat Y_s)+Z_s|ds<\infty$. Define $\nu_t=\operatorname{Law}(\hat Y_t)$ and
\begin{align}\label{eq:drift_centering_defect}
 r_t(\hat x)&=\mathbb E[Z_t\mid\hat Y_t=\hat x],&
 \delta_t(\hat x)&=\widetilde M_t(\hat x)-M_t(\hat x)+r_t(\hat x).
\end{align}
We take a jointly Borel version of $r_t(\hat x)$.
Assume $\nu_0,\hat\mu_0\in\mathcal P_2$ and $\int_0^T\|\delta_s\|_{L^2(\nu_s)}^2ds<\infty$. Then for every $\eta>0$
\begin{align}\label{eq:quantitative_marginal_W2}
 \mathcal W_2^2(\nu_t,\hat\mu_t)
 &\le e^{A_\eta(t)}\mathcal W_2^2(\nu_0,\hat\mu_0)
 +\eta^{-1}\int_0^t e^{A_\eta(t)-A_\eta(s)}\|\delta_s\|_{L^2(\nu_s)}^2ds,\\
 A_\eta(t)&=\int_0^t(2L_s+\eta)ds.\nonumber
\end{align}
\end{theorem}
\begin{proof}
Conditioning the surrogate velocity on $\hat Y_t$ gives $\partial_t\nu_t+\nabla\cdot[(M_t+\delta_t)\nu_t]=0$. Path continuity implies narrow continuity of $\nu_t$, while conditional Jensen's inequality gives \begin{align*}  \int_0^T\int_{\mathbb R^m}|M_t(\hat x)+\delta_t(\hat x)|\,\nu_t(d\hat x)\,dt  \le \mathbb E\int_0^T|\widetilde M_t(\hat Y_t)+Z_t|\,dt<\infty. \end{align*} By the superposition principle \cite[Theorem~7.4]{AmbrosioTrevisan2017}, this continuity equation admits a representation by absolutely continuous paths with velocity $M_t+\delta_t$. Couple their initial positions optimally in $\mathcal W_2$ with the target initial law and transport the latter positions by the characteristic flow of $M_t$. The resulting coupled paths $(Y_t,\bar Y_t)$ satisfy almost everywhere
\begin{align}
 \frac d{dt}|Y_t-\bar Y_t|^2
 &\le(2L_t+\eta)|Y_t-\bar Y_t|^2+\eta^{-1}|\delta_t(Y_t)|^2.
\end{align}
Grönwall, expectation and the coupling upper bound for $\mathcal W_2$ give \eqref{eq:quantitative_marginal_W2}.
\end{proof}

\begin{corollary}[Marginal consistency under conditionally centered noise]\label{thm:consistent-noise}
Under the hypotheses of Theorem~\ref{thm:approx-marginal-stability}, if $\hat Y_0\sim\hat\mu_0$, $\widetilde M=M$, and $\mathbb E[Z_t\mid\hat Y_t]=0$ for almost every $t$, then $\operatorname{Law}(\hat Y_t)=\hat\mu_t$ for all $t\in[0,T]$.
\end{corollary}
\begin{proof}
The initial Wasserstein distance and the defect $\delta_t$ both vanish in \eqref{eq:quantitative_marginal_W2}.
\end{proof}

\begin{remark}[Scope of the statement]\label{rem:theory_population_wellposed}
This is a conditional preservation result: it does not prove existence or uniqueness of the population-level law-dependent centered dynamics. The regularity of $M_t$ does not control the dependence of $p\mapsto\mathbb E_p[V\mid Y=\cdot]$ on the evolving joint law $p$. Thus ``at any rank'' refers only to an existing, exactly centered, continuous-time surrogate; see Appendix~\ref{app:well-posedness}.
\end{remark}

\begin{corollary}[Centering-error control of marginal discrepancy]\label{cor:regression_marginal}
If $Z_t=V_t-\widetilde c_t(\hat Y_t)$ and $c_t^\star(\hat x)=\mathbb E[V_t\mid\hat Y_t=\hat x]$, then $r_t=c_t^\star-\widetilde c_t$. If also $\nu_0=\hat\mu_0$,
\begin{align}\label{eq:regression_W2_bound}
 \mathcal W_2^2(\nu_t,\hat\mu_t)
 \le\frac2\eta\int_0^t e^{A_\eta(t)-A_\eta(s)}
 \left[\|\widetilde M_s-M_s\|_{L^2(\nu_s)}^2+
 \|\widetilde c_s-c_s^\star\|_{L^2(\nu_s)}^2\right]ds.
\end{align}
\end{corollary}
\begin{proof}
Use $\delta=(\widetilde M-M)+(c^\star-\widetilde c)$ and $|a+b|^2\le2|a|^2+2|b|^2$.
\end{proof}
The orthogonal-projection property gives the regression identity
\begin{align}\label{eq:regression_excess_risk}
 \mathbb E|V-\widetilde c(Y)|^2
 =\mathbb E|V-c^\star(Y)|^2+\|\widetilde c-c^\star\|_{L^2(\operatorname{Law}(Y))}^2,
 \quad c^\star(y)=\mathbb E[V\mid Y=y].
\end{align}
Hence the raw regression residual contains the irreducible conditional variance and does not directly measure the marginal-centering defect. The latter is quantified by
$\|\widetilde c-c^\star\|_{L^2(\operatorname{Law}(Y))}^2$, which is the quantity entering the marginal-stability estimate.

\subsection{Linear-Gaussian closure and rank convergence}

We next analyze the \emph{full-state} DLR formulation for $\dot X_t=AX_t$ with Gaussian initial data. Since joint Gaussianity of $(R_t^{(r)},\hat Y_t^{(r)})$ is not automatic for the law-dependent centered dynamics, we first construct a deterministic covariance closure and verify its self-consistency.

Let $H\in\mathbb R^{m\times N}$ select the resolved coordinates, and write $\hat A=HA$, $\hat X_t=HX_t$. Define
\begin{align}
 m_t&=\mathbb E[X_t],&\hat m_t&=Hm_t,&
 S_t&=\operatorname{Cov}(\hat X_t),&
 \Xi_t&=\operatorname{Cov}(X_t,\hat X_t).
\end{align}
Thus $\dot m_t=Am_t$, $\dot S_t=\hat A\Xi_t+\Xi_t^\top\hat A^\top$. For the full-state rank-$r$ DLR process $R_t^{(r)}$, let $G_t^{(r)}=\operatorname{Cov}(R_t^{(r)})$ and $C_t^{(r)}=\operatorname{Cov}(R_t^{(r)},\hat Y_t^{(r)})$. 

\begin{lemma}[Self-consistent Gaussian closure]\label{lem:Gaussian_closure}
Let $X_0\sim\mathcal N(m_0,\Sigma_0)$, let $A\in\mathbb R^{N\times N}$,
and let $H\in\mathbb R^{m\times N}$ select the resolved coordinates.
Set $\hat A=HA$, $X_t=e^{At}X_0$, $\hat X_t=HX_t$, and
\begin{align*}
 m_t&=\mathbb E[X_t], & \hat m_t&=Hm_t, &
 S_t&=\operatorname{Cov}(\hat X_t), &
 \Xi_t&=\operatorname{Cov}(X_t,\hat X_t).
\end{align*}
Assume that for some $T>0$ and $\kappa_T>0$,
$S_t\succeq\kappa_T I_m$ for every $t\in[0,T]$.
Let $\Pi_r$ be an orthogonal rank-$r$ POD projector for $\Sigma_0$, and set
\begin{align*}
 R_0^{(r)}&=m_0+\Pi_r(X_0-m_0), &
 R_t^{(r)}&=e^{At}R_0^{(r)}, &
 G_t^{(r)}&=\operatorname{Cov}(R_t^{(r)}).
\end{align*}
Define the matrix-valued initial-value problem
\begin{align}
 \dot C_t^{(r)}
 &=A C_t^{(r)}+G_t^{(r)}\hat A^\top
   +C_t^{(r)}(B_t^{(r)})^\top,\label{eq:Gaussian_crosscov_ODE}\\
 B_t^{(r)}
 &:=\hat A\bigl(\Xi_t-C_t^{(r)}\bigr)S_t^{-1},\nonumber\\
 C_0^{(r)}
 &:=\operatorname{Cov}(R_0^{(r)},\hat X_0).\nonumber
\end{align}
Then this matrix equation has a unique solution on $[0,T]$.
Moreover, the linear nonautonomous system
\begin{align}
 \frac{d}{dt}(\hat Y_t^{(r)}-\hat m_t)
 &=\hat A(R_t^{(r)}-m_t)
   +B_t^{(r)}(\hat Y_t^{(r)}-\hat m_t),
 \qquad \hat Y_0^{(r)}=\hat X_0,
 \label{eq:Gaussian_closed_Y}
\end{align}
defines a jointly Gaussian pair $(R_t^{(r)},\hat Y_t^{(r)})$ satisfying
\begin{align}
 \mathbb E[\hat Y_t^{(r)}]&=\hat m_t,
 &\operatorname{Cov}(\hat Y_t^{(r)})&=S_t.
 \label{eq:Gaussian_marginal_cov}
\end{align}
It is a self-consistent solution of the population-centered PM--DLR equation
\begin{align}
 \dot{\hat Y}_t^{(r)}
 &=\hat A R_t^{(r)}-c_t^{(r)}(\hat Y_t^{(r)}),
 \label{eq:Gaussian_centered_PM_DLR}\\
 c_t^{(r)}(y)
 &:=\mathbb E\!\left[
 \hat A R_t^{(r)}-M_t(\hat Y_t^{(r)})
 \mid\hat Y_t^{(r)}=y\right],\nonumber
\end{align}
where $M_t(y)=\mathbb E[\hat A X_t\mid\hat X_t=y]$.
\end{lemma}

\begin{proof}
\emph{Step 1: Prescribed Gaussian quantities and local existence.}
Since $X_t=e^{At}X_0$
\begin{align*}
 m_t&=e^{At}m_0,
 &\Sigma_t&=e^{At}\Sigma_0e^{A^\top t},
 &S_t&=H\Sigma_t H^\top,
 &\Xi_t&=\Sigma_t H^\top.
\end{align*}
In particular, $\dot{\hat m}_t=\hat A m_t$ and
\begin{align}\label{eq:Gaussian_target_cov_evolution}
 \dot S_t=\hat A \Xi_t+\Xi_t^\top\hat A^\top.
\end{align}
The matrices $G_t^{(r)}$, $\Xi_t$, $S_t$, and $S_t^{-1}$ are continuous
and bounded on $[0,T]$. The right-hand side of
\eqref{eq:Gaussian_crosscov_ODE} is continuous in $t$ and locally
Lipschitz in $C$, so there is a unique maximal solution
$C_t^{(r)}$ on an interval $[0,\tau_*)$, with $0<\tau_*\leq T$
(unless it already extends through $T$). On each compact subinterval
of $[0,\tau_*)$, the coefficient $B_t^{(r)}$ is continuous and bounded.

\emph{Step 2: Construct the Gaussian process on the maximal interval.}
For $t<\tau_*$, solve \eqref{eq:Gaussian_closed_Y} with
$\hat Y_0^{(r)}=HX_0$. The joint initial vector
$(R_0^{(r)},\hat Y_0^{(r)})$ is an affine image of the Gaussian
vector $X_0$. Since both $R_t^{(r)}$ and $\hat Y_t^{(r)}$ solve
linear equations with deterministic coefficients, their joint law
is Gaussian for every $t<\tau_*$. Taking expectations in
\eqref{eq:Gaussian_closed_Y} and using
$\mathbb E[R_t^{(r)}]=m_t$ gives
$\mathbb E[\hat Y_t^{(r)}]=\hat m_t$.
Write
\begin{align*}
 \bar C_t&:=\operatorname{Cov}(R_t^{(r)},\hat Y_t^{(r)}),
 &S_t^Y&:=\operatorname{Cov}(\hat Y_t^{(r)}).
\end{align*}
Direct differentiation of these covariances yields
\begin{align}
 \dot{\bar C}_t
 &=A\bar C_t+G_t^{(r)}\hat A^\top
   +\bar C_t(B_t^{(r)})^\top,\label{eq:Gaussian_actual_crosscov}\\
 \dot S_t^Y
 &=\hat A\bar C_t+\bar C_t^\top\hat A^\top
   +B_t^{(r)}S_t^Y+S_t^Y(B_t^{(r)})^\top.
 \label{eq:Gaussian_actual_resolved_cov}
\end{align}
The initial values are $\bar C_0=C_0^{(r)}$ and $S_0^Y=S_0$.
Because $B_t^{(r)}$ is already a prescribed continuous function
on $[0,\tau_*)$, \eqref{eq:Gaussian_actual_crosscov} is a
\emph{linear} matrix ODE in $\bar C_t$. Uniqueness and
\eqref{eq:Gaussian_crosscov_ODE} imply
\begin{align}\label{eq:Gaussian_crosscov_identification}
 \bar C_t=C_t^{(r)},\qquad 0\leq t<\tau_*.
\end{align}

\emph{Step 3: Covariance invariance.}
Set $E_t:=S_t^Y-S_t$. Subtracting
\eqref{eq:Gaussian_target_cov_evolution} from
\eqref{eq:Gaussian_actual_resolved_cov}, using
\eqref{eq:Gaussian_crosscov_identification}, and substituting
$S_t^Y=S_t+E_t$ gives
\begin{align*}
\dot E_t
&=\hat A C_t^{(r)}+(C_t^{(r)})^\top\hat A^\top
  +B_t^{(r)}S_t+S_t(B_t^{(r)})^\top \\
&\quad
  -\hat A \Xi_t-\Xi_t^\top\hat A^\top
  +B_t^{(r)}E_t+E_t(B_t^{(r)})^\top.
\end{align*}
By definition of $B_t^{(r)}$
\begin{align*}
 B_t^{(r)}S_t&=\hat A(\Xi_t-C_t^{(r)}),\\
 S_t(B_t^{(r)})^\top&=(\Xi_t-C_t^{(r)})^\top\hat A^\top.
\end{align*}
All terms independent of $E_t$ therefore cancel exactly, leaving
\begin{align}\label{eq:Gaussian_covariance_error_ODE}
 \dot E_t=B_t^{(r)}E_t+E_t(B_t^{(r)})^\top,
 \qquad E_0=0.
\end{align}
Uniqueness of this homogeneous linear matrix equation gives
$E_t=0$ throughout $[0,\tau_*)$. Thus
\begin{align}\label{eq:Gaussian_covariance_invariance}
 \operatorname{Cov}(\hat Y_t^{(r)})=S_t,
 \qquad 0\leq t<\tau_*.
\end{align}

\emph{Step 4: Global continuation of the covariance closure.}
On $[0,\tau_*)$, \eqref{eq:Gaussian_crosscov_identification}
identifies $C_t^{(r)}$ with the cross-covariance of the
constructed random variables. Hence Cauchy--Schwarz gives
\begin{align}\label{eq:Gaussian_crosscov_apriori}
 \|C_t^{(r)}\|_F^2
 &\leq \operatorname{tr}(G_t^{(r)})
          \operatorname{tr}(S_t^Y)
  =\operatorname{tr}(G_t^{(r)})\operatorname{tr}(S_t).
\end{align}
Both traces on the right are bounded on $[0,T]$ independently of
$\tau_*$. Consequently $C_t^{(r)}$ remains bounded as
$t\uparrow\tau_*$. The continuation criterion for a
finite-dimensional ODE with locally Lipschitz vector field
excludes finite-time blow-up. Therefore, the maximal solution
extends through $T$. The construction and identities in Steps 2--3
also hold on $[0,T]$.

\emph{Step 5: Verify population-centering self-consistency.}
Since $(X_t,\hat X_t)$ is jointly Gaussian and $S_t$ is invertible
\begin{align}\label{eq:Gaussian_exact_drift}
 M_t(y)=\hat A\left[m_t+\Xi_tS_t^{-1}(y-\hat m_t)\right].
\end{align}
Likewise, Steps 2--4 show that $(R_t^{(r)},\hat Y_t^{(r)})$
is jointly Gaussian with mean $(m_t,\hat m_t)$, cross-covariance
$C_t^{(r)}$, and resolved covariance $S_t$. Gaussian conditioning
gives
\begin{align*}
 \mathbb E[R_t^{(r)}\mid\hat Y_t^{(r)}=y]
 =m_t+C_t^{(r)}S_t^{-1}(y-\hat m_t).
\end{align*}
It follows that the exact population correction is
\begin{align*}
 c_t^{(r)}(y)
 &=\hat A\left(C_t^{(r)}-\Xi_t\right)
   S_t^{-1}(y-\hat m_t)
 =-B_t^{(r)}(y-\hat m_t).
\end{align*}
Finally, using $\dot{\hat m}_t=\hat A m_t$, the closed equation
\eqref{eq:Gaussian_closed_Y} becomes
\begin{align*}
 \dot{\hat Y}_t^{(r)}
 &=\hat A R_t^{(r)}
   +B_t^{(r)}(\hat Y_t^{(r)}-\hat m_t)
 =\hat A R_t^{(r)}-c_t^{(r)}(\hat Y_t^{(r)}),
\end{align*}
which is exactly \eqref{eq:Gaussian_centered_PM_DLR}.
\end{proof}

\begin{theorem}[Convergence rate in the linear-Gaussian setting]\label{thm:linear_Gaussian_rank}
Consider $\dot X_t=AX_t$, $X_0\sim\mathcal N(m_0,\Sigma_0)$, and let $\lambda_1\ge\cdots\ge\lambda_N\ge0$ be the eigenvalues of $\Sigma_0$. Let $\Pi_r$ project orthogonally onto the leading $r$ covariance eigenmodes, and initialize the full-state DLR approximation by $R_0^{(r)}=m_0+\Pi_r(X_0-m_0)$. Let $\hat Y_t^{(r)}$ be the self-consistent centered process constructed in Lemma~\ref{lem:Gaussian_closure}, coupled by $\hat Y_0^{(r)}=\hat X_0$ almost surely. Suppose $S_t=\operatorname{Cov}(\hat X_t)\succeq\kappa_T I_m$ on $[0,T]$. Then there is $C_T>0$, independent of $r$, such that
\begin{align}\label{eq:Gaussian_rank_tail}
 \mathbb E\left[\sup_{0\le t\le T}|\hat Y_t^{(r)}-\hat X_t|^2\right]
 &\le C_T\sum_{j>r}\lambda_j,\\
 \mathbb E\int_0^T|c_t^{(r)}(\hat Y_t^{(r)})|^2dt
 &\le C_T\sum_{j>r}\lambda_j.\label{eq:Gaussian_centering_tail}
\end{align}
Let $\mathcal C_T=C([0,T];\mathbb R^m)$ carry the uniform metric and let $\mathcal W_{2,\infty}$ be its $2$-Wasserstein distance. For $\hat\mu_0$-almost every $\hat x$, define
\begin{align}
 K^{(r)}(\hat x)&=\operatorname{Law}(\hat Y^{(r)}\mid\hat Y_0^{(r)}=\hat x),&
 K(\hat x)&=\operatorname{Law}(\hat X\mid\hat X_0=\hat x).
\end{align}
Then
\begin{align}\label{eq:Gaussian_conditional_law_tail}
 \int\mathcal W_{2,\infty}^2(K^{(r)}(\hat x),K(\hat x))\,\hat\mu_0(d\hat x)
 \le C_T\sum_{j>r}\lambda_j.
\end{align}
\end{theorem}
\begin{proof}
Let $k=\min\{r,\operatorname{rank}(\Sigma_0)\}$ denote the effective rank of the initialized DLR approximation. For $k>0$, the affine rank-$k$ manifold is invariant under the linear flow: $AR^{(r)}=Am+AUz$ belongs to its tangent space, where the factors are taken at effective rank $k$. The Dirac--Frenkel projection is therefore exact. For $k=0$, the representation reduces to the deterministic mean, which also evolves exactly under the linear flow. Consequently
\begin{align}
 R_t^{(r)}=e^{At}R_0^{(r)},\qquad X_t=e^{At}X_0.
\end{align}
Writing $D_t^{(r)}=R_t^{(r)}-X_t$, we obtain
\begin{align}\label{eq:Gaussian_DLR_tail}
 \mathbb E\int_0^T|D_t^{(r)}|^2dt
 \le\left(\int_0^T\|e^{At}\|^2dt\right)\sum_{j>r}\lambda_j.
\end{align}
By Lemma~\ref{lem:Gaussian_closure}, the Gaussian conditioning formula is justified and
\begin{align}
 c_t^{(r)}(y)=\hat A(C_t^{(r)}-\Xi_t)S_t^{-1}(y-\hat m_t).
\end{align}
Since $\operatorname{Cov}(\hat Y_t^{(r)})=S_t$ and $S_t^{-1}$ is uniformly bounded
\begin{align}\label{eq:Gaussian_centering_cov_bound}
 \mathbb E|c_t^{(r)}(\hat Y_t^{(r)})|^2
 \le C_T\|C_t^{(r)}-\Xi_t\|_F^2.
\end{align}
Set $e_t^{(r)}=\hat Y_t^{(r)}-\hat X_t$. Under the common coupling
\begin{align}
 C_t^{(r)}-\Xi_t
 &=\operatorname{Cov}(R_t^{(r)},\hat Y_t^{(r)})-\operatorname{Cov}(X_t,\hat X_t)\\
 &=\operatorname{Cov}(D_t^{(r)},\hat Y_t^{(r)})+\operatorname{Cov}(X_t,e_t^{(r)}).
\end{align}
Uniform second-moment bounds, Cauchy--Schwarz, and \eqref{eq:Gaussian_centering_cov_bound} imply
\begin{align}\label{eq:Gaussian_centering_error_bound}
 \mathbb E|c_t^{(r)}(\hat Y_t^{(r)})|^2
 \le C_T\left[\mathbb E|D_t^{(r)}|^2+\mathbb E|e_t^{(r)}|^2\right].
\end{align}
Here $\mathbb E[R_t^{(r)}]=m_t$ exactly, so no mean-truncation term is needed. Subtracting the exact resolved equation from the centered surrogate gives
\begin{align}
 e_t^{(r)}=\int_0^t\left[\hat A D_s^{(r)}-c_s^{(r)}(\hat Y_s^{(r)})\right]ds.
\end{align}
With $F_r(t)=\mathbb E[\sup_{0\le s\le t}|e_s^{(r)}|^2]$, Cauchy--Schwarz and \eqref{eq:Gaussian_centering_error_bound} give
\begin{align}
 F_r(t)\le C_T\int_0^t\mathbb E|D_s^{(r)}|^2ds+C_T\int_0^tF_r(s)ds.
\end{align}
Gronwall and \eqref{eq:Gaussian_DLR_tail} yield \eqref{eq:Gaussian_rank_tail}. Integrating \eqref{eq:Gaussian_centering_error_bound} gives \eqref{eq:Gaussian_centering_tail}.
Because $\hat Y_0^{(r)}=\hat X_0$ almost surely, the conditional joint law of $(\hat Y^{(r)},\hat X)$ given $\hat X_0=\hat x$ is a coupling of $K^{(r)}(\hat x)$ and $K(\hat x)$. Therefore
\begin{align}
 \mathcal W_{2,\infty}^2(K^{(r)}(\hat x),K(\hat x))
 \le\mathbb E\left[\sup_{t\le T}|e_t^{(r)}|^2\mid\hat X_0=\hat x\right].
\end{align}
Integrating over $\hat\mu_0$ and using \eqref{eq:Gaussian_rank_tail} proves \eqref{eq:Gaussian_conditional_law_tail}. The bound is averaged over the initial resolved law and gives no pointwise estimate at a prescribed initial state.
\end{proof}
\begin{remark}[Comparison with conventional DLR]
For the same POD initialization, conventional full-state DLR also satisfies a trajectory error bound proportional to the discarded initial covariance trace. Its resolved covariance is, however
\begin{align*}
    S_t^{\mathrm{DLR},r}
    =He^{At}\Pi_r\Sigma_0\Pi_r e^{A^\top t}H^\top.
\end{align*}
Since $\Pi_r$ is a spectral projector of $\Sigma_0$, the covariance defect satisfies
\begin{align*}
    S_t-S_t^{\mathrm{DLR},r}
    =He^{At}(I-\Pi_r)\Sigma_0(I-\Pi_r)e^{A^\top t}H^\top
    \succeq 0.
\end{align*}
By contrast, Lemma~\ref{lem:Gaussian_closure} establishes exact preservation of the resolved covariance by PM--DLR at every rank. Thus both methods admit trajectory error estimates governed by the initial covariance tail, while only PM--DLR enforces marginal preservation independently of rank.
\end{remark}

\subsection{Nonlinear trajectory and conditional-law stability}
\label{sec:nonlinear_aposteriori}

While the preceding theorem bounds the error in terms of the initial covariance tail, we now consider nonlinear dynamics and derive stability estimates in terms of the reconstruction and centering defects, allowing for empirical conditional regression.
For the \emph{full-state} reconstruction set $\widetilde X_t^{(r)}=R_t^{(r)}\in\mathbb R^N$. For the \emph{bath-only} reconstruction set $\widetilde X_t^{(r)}=(\hat Y_t^{(r)},R_t^{(r)})$ with $R_t^{(r)}\in\mathbb R^{N-m}$. In both cases let
\begin{align}\label{eq:nonlinear_raw_defect}
    \widetilde V_t^{(r)}=\hat b(\widetilde X_t^{(r)})-\widetilde M_t(\hat Y_t^{(r)}),
    \qquad
    c_t^{\star,r}(y)=\mathbb E[\widetilde V_t^{(r)}\mid\hat Y_t^{(r)}=y].
\end{align}
The implemented centering map is $\widetilde c_t^{(r)}$, with fitting defect
\begin{align}\label{eq:fit_defect_nonlinear}
 e_t^{\mathrm{fit},r}(y)=\widetilde c_t^{(r)}(y)-c_t^{\star,r}(y).
\end{align}
Here the population target is defined under the law of the implemented surrogate, consistently with Section~\ref{sec:main idea}. The corresponding conditional mean defined using the exact projected drift is $c_t^{\star,r}(y)+\widetilde M_t(y)-M_t(y)$.
In the bath-only numerical realization, $R_t^{(r)}$ may in particular be generated by evolving latent coordinates on a time-dependent affine manifold trained and archived offline. The estimates below concern the resulting reconstruction and do not require the archived DLR factors to satisfy the DLR factor equations under the online conditional law.

\begin{theorem}[Nonlinear PM--DLR trajectory stability]\label{thm:nonlinear_aposteriori}
Assume (A1), and suppose that the exact and implemented processes exist on a common probability space with $\hat Y_0^{(r)}=\hat X_0$ almost surely. Suppose the implemented surrogate has the equivalent velocity representation
\begin{align}\label{eq:implemented_raw_velocity}
 \dot{\hat Y}_t^{(r)}=\hat b(\widetilde X_t^{(r)})-\widetilde c_t^{(r)}(\hat Y_t^{(r)}).
\end{align}
Assume all terms below are square integrable. Define the representation defect by
\begin{align}
 D_t^{(r)}=
 \begin{cases}
 R_t^{(r)}-X_t,&\text{full-state formulation},\\
 R_t^{(r)}-X_t^\perp,&\text{bath-only formulation}.
 \end{cases}
\end{align}
Then there exists $C_T>0$, independent of $r$ and the fitted map, such that
\begin{align}\label{eq:nonlinear_trajectory_bound}
 &\mathbb E\left[\sup_{0\le t\le T}|\hat Y_t^{(r)}-\hat X_t|^2\right]\\
 &\qquad\le C_T\left[
 \mathbb E\int_0^T|D_t^{(r)}|^2dt
 +\mathbb E\int_0^T|c_t^{\star,r}(\hat Y_t^{(r)})|^2dt
 +\mathbb E\int_0^T|e_t^{\mathrm{fit},r}(\hat Y_t^{(r)})|^2dt
 \right].\nonumber
\end{align}
For exact population centering of the implemented raw fluctuation, the last term vanishes. In the full-state case the constant may be taken proportional to $T\max\{\operatorname{Lip}(\hat b)^2,1\}$. In the bath-only case it additionally depends on the Gronwall factor $e^{C\operatorname{Lip}(\hat b)T}$.
\end{theorem}
\begin{proof}
Write $e_t^{(r)}=\hat Y_t^{(r)}-\hat X_t$. In the full-state formulation, subtraction of $\dot{\hat X}_t=\hat b(X_t)$ from \eqref{eq:implemented_raw_velocity} gives
\begin{align}
 e_t^{(r)}=\int_0^t\left[\hat b(R_s^{(r)})-\hat b(X_s)
 -c_s^{\star,r}(\hat Y_s^{(r)})-e_s^{\mathrm{fit},r}(\hat Y_s^{(r)})\right]ds.
\end{align}
Cauchy--Schwarz, $|a+b+c|^2\le3(|a|^2+|b|^2+|c|^2)$, and Lipschitz continuity of $\hat b$ yield \eqref{eq:nonlinear_trajectory_bound} directly.
In the bath-only case, the reconstructed state contains the surrogate resolved coordinate, so
\begin{align}
 |\hat b(\hat Y_s^{(r)},R_s^{(r)})-\hat b(\hat X_s,X_s^\perp)|
 \le L_b\left(|e_s^{(r)}|+|D_s^{(r)}|\right),\quad L_b=\operatorname{Lip}(\hat b).
\end{align}
It follows that
\begin{align}
 |e_t^{(r)}|\le L_b\int_0^t|e_s^{(r)}|ds
 +\int_0^t\left[L_b|D_s^{(r)}|+|c_s^{\star,r}(\hat Y_s^{(r)})|+|e_s^{\mathrm{fit},r}(\hat Y_s^{(r)})|\right]ds.
\end{align}
Apply the integral Gronwall inequality, then Cauchy--Schwarz in time and expectation, to obtain \eqref{eq:nonlinear_trajectory_bound}.
\end{proof}

The estimate requires control of both the microscopic reconstruction error and the population conditional-centering defects.

\begin{corollary}[Initial-law-averaged conditional path-law stability]\label{cor:nonlinear_conditional_path}
Under Theorem~\ref{thm:nonlinear_aposteriori}, let $K^{(r)}(\hat x)=\operatorname{Law}(\hat Y^{(r)}\mid\hat Y_0^{(r)}=\hat x)$ and $K(\hat x)=\operatorname{Law}(\hat X\mid\hat X_0=\hat x)$ be regular conditional laws on $\mathcal C_T$. Then
\begin{align}\label{eq:nonlinear_conditional_path_bound}
 \int\mathcal W_{2,\infty}^2(K^{(r)}(\hat x),K(\hat x))\,\hat\mu_0(d\hat x)
 \le\mathbb E\left[\sup_{0\le t\le T}|\hat Y_t^{(r)}-\hat X_t|^2\right].
\end{align}
In particular, if the three defects on the right of \eqref{eq:nonlinear_trajectory_bound} tend to zero along a rank sequence, then $\hat Y^{(r)}\to\hat X$ in $L^2(\Omega;\mathcal C_T)$ and the averaged conditional path-law discrepancy tends to zero. The same statement holds for fixed-time conditional laws, since path evaluation is $1$-Lipschitz for the uniform metric.
\end{corollary}
\begin{proof}
The conditional joint law of $(\hat Y^{(r)},\hat X)$ given $\hat X_0=\hat x$ is a coupling of $K^{(r)}(\hat x)$ and $K(\hat x)$ because the initial resolved states agree almost surely. Apply the definition of $\mathcal W_{2,\infty}$ and integrate over $\hat\mu_0$. The convergence assertion follows from Theorem~\ref{thm:nonlinear_aposteriori}.
\end{proof}

\begin{corollary}[Centered-fluctuation stability]\label{cor:nonlinear_noise_stability}
Under (A1)--(A3) and Theorem~\ref{thm:nonlinear_aposteriori}, define the exact residual $\zeta_t=\hat b(X_t)-M_t(\hat X_t)$ and the implemented centered residual
\begin{align}
    \widetilde Z_t^{(r)}=\hat b(\widetilde X_t^{(r)})-\widetilde M_t(\hat Y_t^{(r)})-\widetilde c_t^{(r)}(\hat Y_t^{(r)}).
\end{align}
Assume furthermore that $\operatorname{Lip}(M)\in L^2(0,T)$.
Then for some $C_T$ independent of $r$
\begin{align}\label{eq:nonlinear_noise_bound}
    \mathbb E\int_0^T|\widetilde Z_t^{(r)}-\zeta_t|^2\,dt
    &\le C_T\Bigg[
    \mathbb E\int_0^T|D_t^{(r)}|^2\,dt
    +\mathbb E\sup_{t\le T}|\hat Y_t^{(r)}-\hat X_t|^2\\
    &\qquad+\mathbb E\int_0^T|c_t^{\star,r}(\hat Y_t^{(r)})|^2\,dt
    +\mathbb E\int_0^T|e_t^{\mathrm{fit},r}(\hat Y_t^{(r)})|^2\,dt\\
    &\qquad+\mathbb E\int_0^T|\widetilde M_t(\hat Y_t^{(r)})-M_t(\hat Y_t^{(r)})|^2\,dt
    \Bigg].
\end{align}
\end{corollary}
\begin{proof}
Subtract the two residuals, add and subtract $M_t(\hat Y_t^{(r)})$, and use the decomposition $\widetilde c_t^{(r)}=c_t^{\star,r}+e_t^{\mathrm{fit},r}$. Apply the Lipschitz continuity of $\hat b$ and $M_t$, together with the full-state or bath-only reconstruction bound. Integrate in time and take expectations.
\end{proof}

\section{Numerical scheme}\label{sec:numerical scheme}
The implementation combines an offline approximation of the full probability flow, a stochastic dynamical low-rank (DLR) representation, and empirical conditional centering. We distinguish the exact projected drift $M_t$ from its numerical approximation $\widetilde M_t$, and the population centering $c_t^{\star,r}$ from its fitted approximation $\widetilde c_t^{(r)}$. We consider both the full-state and bath-only formulations of Section~\ref{sec:main idea}, using the latter in the tagged-particle Hamiltonian experiments. The collective stress experiment uses full-state DLR, as described in Section~\ref{sec:lj-stress}.

\subsection{Probability flow and projected drift}\label{sec:proba_flow}

Following~\cite{StaufferGorjiLunati2026}, when the full-order probability flow is not available explicitly, it can be approximated offline by polynomial chaos expansion (PCE)~\cite{Karniadakischaos,gorjichaos}. To distinguish the random-state expansion from the projected drift, write
\begin{align}\label{eq:numerical_PCE}
    \mathcal X_t^{(p)}(\xi)
    =\sum_{\alpha\in\mathcal I_p^q}c_{\alpha,t}H_\alpha(\xi),
    \qquad \xi\sim\mathcal N(0,I_q),
\end{align}
where $\mathcal I_p^q$ is the retained multi-index set and $H_\alpha$ are multivariate Hermite polynomials. The stochastic-germ dimension $q$ need not equal the physical dimension $N$. Galerkin projection of $\dot X=b(X)$ gives
\begin{align}\label{eq:numerical_PCE_coefficients}
    \dot c_{\alpha,t}
    =\frac{\mathbb E[b(\mathcal X_t^{(p)}(\xi))H_\alpha(\xi)]}
    {\mathbb E[H_\alpha(\xi)^2]}.
\end{align}
For an orthonormal basis the denominator is one. For Gaussian-mixture initial laws, separate PC expansions can be constructed on each Gaussian component and combined with their respective mixture weights. Each initial Gaussian component is represented exactly when the retained basis contains the constant and required linear Hermite modes, as in the nonlinear experiment of Section~\ref{sec:gradient_flow}.

Given resolved test functions $\{\psi_\beta\}_{\beta\in\mathcal J}$, one may approximate the projected drift by regression
\begin{align}\label{eq:numerical_projected_drift}
    \widetilde M_t(\hat x)
    =\sum_{\beta\in\mathcal J}a_{\beta,t}\psi_\beta(\hat x).
\end{align}
The coefficients solve the finite-dimensional normal equations
\begin{align}\label{eq:numerical_drift_normal_equations}
    \sum_{\gamma\in\mathcal J}G_{\beta\gamma}(t)a_{\gamma,t}
    &=h_\beta(t),\\
    G_{\beta\gamma}(t)
    &=\mathbb E[\psi_\beta(P\mathcal X_t^{(p)})
    \psi_\gamma(P\mathcal X_t^{(p)})],\nonumber\\
    h_\beta(t)
    &=\mathbb E[\hat b(\mathcal X_t^{(p)})
    \psi_\beta(P\mathcal X_t^{(p)})].\nonumber
\end{align}
The expectations are evaluated with respect to the Gaussian inputs and, when applicable, the mixture component. Regularization or a stable least-squares solver may be required if the Gram matrix is ill-conditioned.

Alternatively, when an explicit parametrization of the probability law is available, conditional expectations can be evaluated directly by numerical integration. For scalar resolved variables, preintegration combined with quasi-Monte Carlo quadrature~\cite{gilbert2023preintegration} provides an alternative to regression, without prescribing a finite-dimensional regression space. In the coupled cubic experiment of Section~\ref{sec:gradient_flow}, preintegration is used to evaluate the resolved marginal densities of the Gaussian mixture components, while the corresponding conditional interaction forces are approximated by weak polynomial fits. Implementation details are given in Appendix~\ref{app:cubic_efficiency}.

The probability-flow approximation and $\widetilde M_t$ are computed offline and reused for multiple conditional trajectory queries. Their errors remain distinct from the DLR and centering errors. When the underlying probability law is known explicitly, as in the equilibrium Hamiltonian experiments, the projected drift can instead be evaluated directly from this law.

\subsection{DLR approximation and initialization}\label{sec:numerical_DLR}
We use the stochastic DLR representation~\eqref{eq:DLR}, with $d_{\mathrm{DLR}}=N_R=N$ for full-state DLR and $d_{\mathrm{DLR}}=N_R=N-m$ for bath-only DLR. The reconstruction is $\widetilde X_t^{(r)}=R_t^{(r)}$ in the former and $\widetilde X_t^{(r)}=(\hat Y_t^{(r)},R_t^{(r)})$ in the latter. The latter keeps the conditioning variable explicit in the vector-field evaluation.
\paragraph{POD initialization}
Draw $K_D$ independent samples $B_{0,k}$ of the state to be compressed, either the full state or its unresolved component. Form the sample mean $m_0^{K_D}$ and centered matrix
\begin{align}
 m_0^{K_D}=\frac1{K_D}\sum_{k=1}^{K_D}B_{0,k},\qquad
 \mathsf B_0=[B_{0,1}-m_0^{K_D},\ldots,B_{0,K_D}-m_0^{K_D}].
\end{align}
The first $r$ left singular vectors of $\mathsf B_0$ form $U_0$ and the projected latent coordinates are
\begin{align}\label{eq:numerical_initial_latent}
 z_{0,k}^{\mathrm{POD}}=U_0^\top(B_{0,k}-m_0^{K_D}).
\end{align}
For full-state DLR, the initial subspace may alternatively be chosen to contain the resolved coordinate directions. In the scalar resolved case considered in Section~\ref{sec:gradient_flow}, we construct
\begin{align}
    U_0=\begin{bmatrix}
        e_1 & U_0^\perp
    \end{bmatrix},
\end{align}
where the columns of $U_0^\perp$ correspond to the $r-1$ leading POD directions of the unresolved coordinates, embedded in the full state space. This ensures that the initial reconstruction preserves the resolved coordinate exactly. The basis subsequently evolves according to the usual DLR equations, without imposing this constraint at later times.
For a conditional query $\hat Y_0=\hat y$, bath latent coordinates can be initialized by projecting the \emph{conditional} bath law
\begin{align}\label{eq:numerical_conditional_latent}
 z_0\sim\bigl(U_0^\top(\,\cdot\,-m_0^{K_D})\bigr)_\#\mu_0^{\perp\mid\hat X_0=\hat y}.
\end{align}
For full-state DLR, the corresponding conditional latent law can be obtained by projecting the full microscopic conditional initial law
\begin{align}
    z_0\sim
    \bigl(U_0^\top(\,\cdot\,-m_0^{K_D})\bigr)_\#
    \mu_0^{\hat X_0=\hat y}.
\end{align}
Unconditional latent sampling would generally lose initial resolved-unresolved dependence.

\paragraph{Gibbs initialization on a reduced manifold}
For Hamiltonian systems with strongly repulsive interactions, POD reconstruction may create unphysical short particle separations and large forces. Instead of projecting the initial microscopic samples onto the reduced manifold, we sample the Gibbs distribution restricted to this manifold. We use paired POD for the Lennard--Jones system and a problem-adapted initial basis for the Kac--Zwanzig system. In the bath-only formulation, given the resolved initial state $\hat y$, the reduced conditional Gibbs distribution is
\begin{align}\label{eq:numerical_reduced_Gibbs}
    \pi_r(z\mid\hat y)\propto\exp\left[-\beta H(\hat y,m_0^\perp+U_0z)\right].
\end{align}
This distribution does not generally coincide with the push-forward of the original conditional Gibbs measure under projection onto the reduced coordinates. For the full-state formulation used in the Lennard--Jones stress experiment, we also sample the Gibbs distribution restricted to the reduced manifold, with a separate initialization procedure for conditional queries. The corresponding sampling procedures are described in Appendices~\ref{app:kz-implementation} and~\ref{app:lj-compact}.

\paragraph{DLR evolution}
We integrate the DLR factor equations~\eqref{eq:DLR_factor_main} by evaluating the vector field at the reconstructed state, assuming nonsingularity of the latent covariance matrix (Appendix~\ref{sec:stochastic_dlr}).
In the full-state formulation, DLR can be trained independently of the surrogate. In the bath-only formulation, the bath vector field depends on $\hat{Y}_t^{(r)}$, so the exact population DLR evolution is coupled to the surrogate law. The practical offline--online procedure instead learns and stores a global time-dependent mean and basis, defining the moving low-rank manifold $\mathcal{M}_r(t)=m_t+\operatorname{Ran}(U_t)$.
These stored factors are then prescribed during the subsequent centering-calibration and conditional online stages. In the Euclidean formulation, the latent evolution on the prescribed moving manifold is governed by \begin{align}     \dot z_t=U_t^\top(F_t-\dot m_t-\dot U_t z_t)     =U_t^\top(F_t-\dot m_t), \end{align} where the second equality follows from the dynamically orthogonal gauge $U_t^\top\dot U_t=0$. The corresponding time-discrete realizations are described in the appendices.
For the Lennard-Jones Hamiltonian example, a symplectic DLR variant is used as reviewed in Appendix~\ref{sec:symplectic} and~\cite{MusharbashNobileVidlickova2020,Pagliantini2021,dlr_symplectic}.

\subsection{Conditional-centering correction}\label{sec:numerical_centering}
We implement~\eqref{eq:PMDLR_empirical} by approximating the conditional mean of the raw defect $\widetilde V_t^{(r)}=\hat b(\widetilde X_t^{(r)})-\widetilde M_t(\hat Y_t^{(r)})$ under the evolving global surrogate law. The calibration and online equations use the same centering map. Numerical approximations of the conditional mean do not generally enforce exact conditional centering under the population law.
\paragraph{Independent global calibration}
A second global ensemble of $K_C$ surrogate trajectories, initialized separately from the DLR training ensemble and propagated on the archived DLR manifold, provides at each calibration time $t_n$ the pairs
\begin{align}\label{eq:numerical_centering_pairs}
    \{(\hat Y_{n,k}^{(r)},\widetilde V_{n,k}^{(r)})\}_{k=1}^{K_C}.
\end{align}
The initial calibration configurations may be obtained by random sampling, importance sampling, or a structured quadrature of the initial probability law. These data determine $\widetilde c_{t_n}^{(r)}$. The calibration trajectories depend on the trained DLR manifold, which is shared with the subsequent online computations. The centering map is estimated under the global surrogate law and reused for all conditional online queries, independently of the prescribed initial resolved state.

\paragraph{Conditional-centering representations}

For the coupled cubic experiment of Section~\ref{sec:gradient_flow}, we compare two approximations of the conditional-centering correction. The first relies on importance-weighted conditional averaging within bins, followed by piecewise cubic Hermite interpolation (PCHIP). The second exploits the explicit parametrization of the initial Gaussian-mixture law and evaluates pointwise conditional averages by quadrature over the preimages of the current resolved coordinate, using inverse-Jacobian weights along piecewise-linear fibers. Both procedures are described in Appendix~\ref{app:bimodal-parameters}. For the rotating-bath experiment, we also consider a finite-volume variant based on integrating probability mass and weighted moments over the preimages of resolved intervals, as described in Appendix~\ref{app:rotating-parameters}.

For the Kac--Zwanzig experiment of Section~\ref{sec:invariant_measures}, the projected drift is known exactly and the position component of the raw fluctuation vanishes. We therefore only approximate the conditional mean of the bath force given the resolved state $(q,p)$. To exploit the simultaneous inversion symmetry $(q,p,y,v)\mapsto(-q,-p,-y,-v)$, we employ a polynomial regression with odd features of the position and momentum transformed by hyperbolic tangent functions. Additional unregularized momentum features are included to reduce the contribution of the centering error to the evolution of the second and fourth momentum moments. Details of the regression and regularization procedure are given in Appendix~\ref{app:kz-implementation}.

For the LJ tagged particle, the resolved state is $\hat Y=(q_1,p_1)\in\mathbb R^4$. Since the position component is represented exactly, the correction is applied only to the force. The equilibrium law and the microscopic Hamiltonian are invariant under simultaneous rotations and reflections. To exploit this symmetry, we use fixed random orthogonal frames for the reconstructed bath trajectories and an equivariant regression for the conditional mean of the microscopic force. With $\rho=\|q_1\|$, $e_\parallel=q_1/\rho$, $e_\perp=(-e_{\parallel,2},e_{\parallel,1})$, and $(u,v)=(p_1\cdot e_\parallel,p_1\cdot e_\perp)$, we approximate the conditional mean $\mathbb E[F_1(\widetilde X_t^{(r)})\mid\hat Y_t^{(r)}=(q_1,p_1)]$ in the form
\begin{align}\label{eq:numerical_force_ansatz}
    g_t^{(r)}(q_1,p_1)
    =A_t^{(r)}(\rho,u,v^2)e_\parallel
    +v B_t^{(r)}(\rho,u,v^2)e_\perp.
\end{align}
The radial component is even in $v$, and the tangential component is odd in $v$. Thus the two scalar regressions can use independent coefficients and depend on three invariant coordinates rather than four Cartesian coordinates. We use the expression $q_1/\max(\rho,10^{-14})$ to evaluate the frame numerically. The correction to the raw fluctuation in~\eqref{eq:PMDLR_empirical} is $\widetilde c_{F,t}^{(r)}=g_t^{(r)}-\widetilde M_F$. The equivariant regression depends only on the current resolved state and is calibrated under the global surrogate law. The resolved trajectories are transformed back to physical coordinates for evaluation. The feature space and the fixed regularization-selection procedure are given in Appendix~\ref{app:lj-compact}.

For the collective internal stress experiment, we instead regress the microscopic stress derivative on the current surrogate stress, using a cubic feature space. This is the full-state DLR illustration described in Section~\ref{sec:lj-stress}.

\paragraph{Conditional-centering defect}
For a fitted centering map, the marginal-centering defect is
\begin{align}\label{eq:numerical_centering_defect}
    r_t^{(r)}(\hat y)
    =c_t^{\star,r}(\hat y)-\widetilde c_t^{(r)}(\hat y).
\end{align}
The ordinary regression residual also contains the irreducible conditional variance and therefore does not directly measure $r_t^{(r)}$. The marginal-stability bound~\eqref{eq:regression_W2_bound}, by contrast, depends on this conditional-mean error.

\subsection{Offline-online procedure}\label{sec:numerical_offline_online}
The offline stage stores the projected drift, the time-dependent DLR manifold and the global centering maps. All conditional queries use these same quantities.
\begin{enumerate}
 \item \textbf{Probability-flow archive.} Construct an approximation of the probability flow when required, and evaluate $\widetilde M_{t_n}$ by conditional regression or quadrature on the required time grid. When the probability law is available explicitly, use the corresponding projected drift directly.
 \item \textbf{DLR training.} Draw the global DLR ensemble, initialize the DLR representation as described in Section~\ref{sec:numerical_DLR}, integrate the DLR factor equations, and store the resulting mean $m_{t_n}$ and basis $U_{t_n}$ at each time step.
 \item \textbf{Global centering calibration.} Initialize a global surrogate ensemble independently of the DLR training ensemble. Using the stored DLR factors and the projected drift $\widetilde M_t$, evolve the surrogate and latent coordinates while approximating the conditional-centering correction $\widetilde c_t^{(r)}$ by regression or quadrature. At each integration stage, the correction is estimated from the current surrogate ensemble and used to advance the resolved dynamics. The resulting centering maps are stored for the subsequent conditional online simulations.
 \item \textbf{Conditional queries.} Fix $\hat Y_0=\hat y_0$, sample unresolved initial data from the corresponding conditional law (or the chosen reduced Gibbs law), initialize the latent variables, and integrate~\eqref{eq:PMDLR_empirical} using the \emph{same archived global centering maps}.
 \item \textbf{Independent validation.} Compare conditional statistics with full-order conditional Monte Carlo references. Separately assess marginal compatibility using globally initialized samples. 
\end{enumerate}

\subsection{Time integration and preservation of reduced structure}\label{sec:numerical_time_integration}

The time discretization depends on the stage and on the geometry of the reduced representation. The time integration schemes used for surrogate propagation are specified for each numerical experiment in the corresponding appendix, while the offline DLR basis evolution uses the structure-preserving updates described below. 
Conditional centering is a continuous-time property, so exact population centering does not in general imply exact marginal preservation after a finite time step. Consequently, numerical marginal discrepancies may arise from the projected-drift approximation, empirical conditional centering, and time discretization, while finite-sample estimation additionally affects their assessment.

During offline DLR training, the time-dependent low-rank manifold is evolved by numerically integrating the corresponding DLR factor equations. In the Euclidean DLR implementation, orthonormality of the basis is maintained by a QR retraction, with the latent coordinates transformed consistently. For the symplectic DLR used in the Lennard-Jones experiment, the rank $r$ denotes the number of latent coordinates and is therefore even, corresponding to $r/2$ canonical pairs. The basis satisfies
\begin{align}
    U_n^\top U_n &= I_r,\\
    U_n^\top J_{d_{\mathrm{DLR}}}U_n &= J_r,
\end{align}
Here $J_{d_{\mathrm{DLR}}}$ denotes the canonical symplectic matrix on the compressed phase space, with $d_{\mathrm{DLR}}=N-m$ for bath-only DLR and $d_{\mathrm{DLR}}=N$ for full-state DLR.
Its evolution is performed with a Cayley retraction within the symplectic DLR time integrator, which preserves both the orthogonality and symplectic constraints up to numerical precision. The corresponding constraint residuals are monitored during the offline DLR evolution.

After the manifold has been learned, the archived factors $m_n$ and $U_n$ are prescribed during global centering calibration and conditional online propagation, so the DLR basis equations are not solved again. The centering maps are archived on the numerical time grid and are reused directly during the online integration. Thus no additional temporal interpolation of the centering correction is introduced in the implementations considered here.

\subsection{Computational complexity}\label{sec:numerical_complexity}
Let $N$ denote the full-state dimension, $m$ the resolved dimension, $d_{\mathrm{DLR}}$ the dimension of the DLR state, $r$ its rank, $K_D$ the DLR training ensemble size, $K_C$ the global calibration ensemble size, and $N_t$ the number of stored time levels. Denote by $C_b(N)$ the cost of one full-order vector-field evaluation, and by $C_M$ and $C_c(K_C)$ the costs of evaluating the approximated projected drift and the fitted centering map for a single state, respectively. The latter may depend on the size and representation of the calibration archive. Let $C_{\mathrm{fit}}(K_C)$ denote the cost of constructing or updating that centering representation at one time level. The separate offline cost of constructing the PCE probability-flow archive is not included in the following DLR and calibration estimates.
For quadrature-based centering, the construction cost also depends on the resolution of the quadrature and the discretization of the resolved space. Once tabulated, the resulting centering map can be evaluated by interpolation, as in the regression-based implementation.
The compressed DLR factors consist of the mean, a $d_{\mathrm{DLR}}\times r$ basis, and $K_D$ latent vectors, requiring $O(d_{\mathrm{DLR}}r+K_Dr+r^2+d_{\mathrm{DLR}})$ storage, where the $r^2$ term accounts for reduced covariance matrices. Bath-only training additionally stores $K_D$ resolved states, contributing $O(K_Dm)$. These are representation-storage costs, not peak memory bounds for vectorized implementations, which may temporarily materialize $O(K_DN)$ reconstructed states and vector-field evaluations.

For standard Euclidean DLR, a representative training cost per time step, with a fixed number of integrator stages, is
\begin{align}
\label{eq:dlr_training_cost_revised}
O\!\left(K_DC_b(N)+d_{\mathrm{DLR}}K_Dr+(d_{\mathrm{DLR}}+K_D)r^2+r^3\right).
\end{align}
The terms correspond to evaluating the reconstructed vector field, forming projections and correlations, evolving and retracting the basis, and solving reduced linear systems. For the Lennard--Jones implementation, the orthosymplectic basis update uses a dense $d_{\mathrm{DLR}}\times d_{\mathrm{DLR}}$ Cayley solve, adding a worst-case $O(d_{\mathrm{DLR}}^3+d_{\mathrm{DLR}}^2r)$ arithmetic cost and $O(d_{\mathrm{DLR}}^2)$ temporary storage per basis update. This describes the implemented dense solve; a specialized low-rank Cayley implementation could reduce its cost.

Once the global DLR manifold has been trained and archived, calibration propagates $K_C$ resolved--latent trajectories on that prescribed manifold and fits the centering correction. Its representative per-step cost is
\begin{align}
\label{eq:calibration_cost_revised}
O\!\left(K_C\bigl[C_b(N)+d_{\mathrm{DLR}}r+C_M+C_c(K_C)\bigr]+C_{\mathrm{fit}}(K_C)\right).
\end{align}
All terms inside the brackets are per-sample operations. Depending on the estimator, constructing a regression index, fitting a binned representation, and evaluating the correction may have different dependence on $K_C$. Where the projected drift cancels algebraically in the implemented resolved update, the corresponding evaluation can be omitted; the displayed expression is a representative upper bound.

Storing the time-dependent DLR means and bases requires $O(N_td_{\mathrm{DLR}}r)$ memory, in addition to the projected-drift and centering archives. In particular, retaining all calibration resolved states and raw defects for time-dependent local regression requires $O(N_tK_Cm)$ storage; alternative fitted representations may have substantially smaller storage requirements. The per-trajectory online state requires $O(m+r)$ numbers, excluding the shared archives and any temporary reconstructed full-state vector. For a fixed number of integrator stages, the representative online arithmetic cost per step is
\begin{align}
\label{eq:online_cost_revised}
O\!\left(C_b(N)+d_{\mathrm{DLR}}r+C_M+C_c(K_C)\right).
\end{align}
Although the dynamical representation is low-dimensional, the online cost may still be dominated by microscopic vector-field evaluations. Further computational savings can be obtained by exploiting sparsity or locality, or by introducing hyper-reduction. The offline probability-flow, DLR-training, and calibration costs are shared across conditional queries; for $Q$ queries their contribution to the average cost per query decreases as $Q^{-1}$, whereas the online cost per query is unchanged.

\section{Numerical experiments}\label{sec:numerical exp}

In this section, we present the results of different numerical experiments to illustrate the relevance of our marginal-preserving reduction method across settings of different complexity and dynamical nature. We start with a nonlinear dissipative flow with a non-Gaussian initial law, testing the ability of the method to deal with a non-trivial probability flow. We then consider two Hamiltonian systems with invariant Gibbs measures, demonstrating the relevance of the technique for systems with complex inter-particle potentials and its ability to recover path-dependent statistics, such as first-passage times. We further extend the numerical study to nonlinear collective observables by considering the internal stress tensor of an interacting particle system.

Our numerical experiments assess the accuracy of statistical quantities conditioned on initial resolved data, their dependence on the DLR rank, and the preservation of the resolved marginal probability flow. Comparisons with conventional DLR illustrate the role of conditional centering in ensuring marginal compatibility. The numerical parameters, initialization procedures, and implementation details are summarized in Appendix~\ref{app:numerical_parameters} and in the corresponding numerical subsections.

\subsection{Nonlinear dissipative dynamics}
\label{sec:nonlinear_dynamics}

We consider two complementary nonstationary benchmarks with Gaussian-mixture initial laws. The first involves a coupled cubic system with a low-density conditioning region, while the second illustrates the effect of discarded bath modes on the resolved probability flow. The cubic system is studied primarily at dimension $N=200$, with computational scaling investigated up to $N=1000$, while the second has dimension $N=50$. Both systems have a single resolved variable and are integrated up to $T=5$.

\subsubsection{Coupled cubic dynamics}\label{sec:gradient_flow}
We revisit the dissipative system of~\cite{StaufferGorjiLunati2026},
\begin{align}\label{eq:gradient_flow_cubic}
 \dot X_{i,t}=-0.1X_{i,t}-0.1X_{i,t}^3+\frac{0.09}{N}\sum_{j\ne i}A_{ij}^{(N)}X_{j,t}^3,
\end{align}
where $A_{ii}^{(N)}=0$ and $A_{ij}^{(N)}=0.48+0.42\sin(2\pi ij/(N+7)+0.13(i-j))$ for $i\ne j$. We resolve $\hat X_t=X_{1,t}$, with initial law
\begin{align*}
 \mu_0=0.2\,\mathcal N(m_L,\Sigma_N)+0.8\,\mathcal N(m_R,\Sigma_N),
\end{align*}
where $m_L=(-2,-2,1,\ldots,1)^\top$, $m_R=(2,2,1,\ldots,1)^\top$, and $\Sigma_N$ is specified in Appendix~\ref{app:bimodal-parameters}. We consider two covariance regimes: the original covariance for conditional accuracy and computational scaling, and a broader, weakly correlated bath for testing marginal compatibility. Young's inequality yields
\begin{align*}
 X\cdot b(X)\le -0.1\|X\|_2^2-(0.019+0.081/N)\|X\|_4^4,
\end{align*}
ensuring global existence and decay to the origin, although (A1) is not satisfied.

\paragraph{Numerical realization}
We use branchwise Galerkin PCE with the hyperbolic-cross index set $\Lambda_K=\{\alpha\in\mathbb N_0^N:\prod_{j=1}^N(\alpha_j+1)\le K\}$, taking $K=3$, and weak polynomial approximations of degree $p=3$ for the conditional interaction force. Writing $b_1(X)=g(X_1)+H(X)$, with $g(y)=-0.1y-0.1y^3$, we approximate the conditional interaction force on each mixture component by $P_t^k\in\mathbb P_3$:
\begin{align}\label{eq:cubic_weak_branch}
 \mathbb E_k[(P_t^k(Y_t^k)-H(X_t^{\rm PC,k}))v(Y_t^k)]=0,
 \qquad v\in\mathbb P_3,
\end{align}
where $Y_t^k=X_{1,t}^{\rm PC,k}$. The drift is assembled using the original posterior mixture weights and the exact self-drift $g$. Near zero, a localized weighted weak fit improves the approximation in the low-density region. Weak moments are computed analytically and branch densities by preintegration (Appendix~\ref{app:cubic_efficiency}).

The initial full-state DLR basis contains $e_1$ and $r-1$ unresolved POD directions, so $\hat R_0=\hat Y_0=\hat X_0$ and rank two is the smallest rank with conditional latent variability. Full-state DLR and PM--DLR share the same unconditionally trained representation. For the rank-two PM--DLR model, the centering correction is computed by quadrature. We integrate to $T=5$ and report
\begin{align}\label{eq:cubic_conditional_error}
 e(y_0)=\frac1{51}\sum_{j=0}^{50}W_1\bigl(\operatorname{Law}(\hat Y_{t_j}\mid\hat Y_0=y_0),
 \operatorname{Law}(\hat X_{t_j}\mid\hat X_0=y_0)\bigr),\quad t_j=0.1j,
\end{align}
using empirical laws. For conventional DLR, $\hat Y$ is the reconstructed resolved coordinate (or the explicitly evolved coordinate for bath-only DLR). Marginal errors are defined analogously using unconditional laws.

\begin{figure}[htbp]
 \centering
 \includegraphics[width=\linewidth]{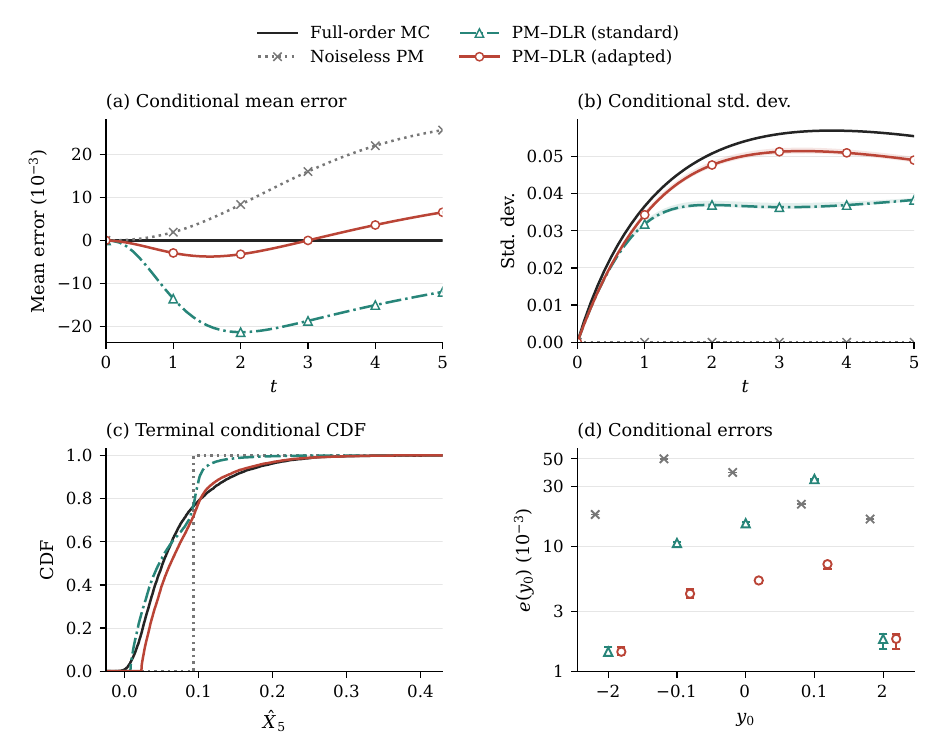}
 \caption{Coupled cubic dynamics ($N=200$, $K=3$, $r=2$). (a)--(c) Mean error, standard deviation and terminal CDF conditioned on $\hat X_0=0$; (d) time-averaged conditional errors at five discrete initial states (markers slightly displaced for legibility). Medians over six independent 2048-path surrogate ensembles against independent 8192-path RK4 references; the standard-deviation bands and conditional-error bars show interquartile ranges. CDFs pool the six ensembles. Noiseless PM uses the adapted drift.}
 \label{fig:cubic_conditional}
\end{figure}

\paragraph{Conditional dynamics}
For the original covariance at $N=200$, the standard weak drift suffices at $y_0=\pm2$, whereas localized weighting reduces errors by $61$--$79\%$ at $y_0\in\{-0.1,0,0.1\}$ (Figure~\ref{fig:cubic_conditional}). Relative to noiseless PM with the same adapted drift, rank-two PM--DLR reduces conditional errors by factors of $3.0$--$12.5$. The typical-query, rank and two-time diagnostics are given in Appendix~\ref{app:cubic_efficiency}.

\paragraph{Marginal compatibility under weak compressibility}
We double the conditional standard deviations of $X_{3:N}$ and reduce their common conditional correlation from $0.3$ to $0.05$, leaving the vector field, resolved initial law and conditional means unchanged (Appendix~\ref{app:cubic_stress}). The initial rank-two subspace retains only $5.8\%$ of the within-component covariance trace. Initially, within each conditional Gaussian component, a bath coordinate with mean $m_j$ and variance $\sigma_j^2$ has third moment $m_j^3+3m_j\sigma_j^2$. Truncation of the unresolved covariance can therefore bias the conditional mean force. PM--DLR approximates the projected drift independently of this reconstruction.

\begin{figure}[htbp]
 \centering
 \includegraphics[width=\linewidth]{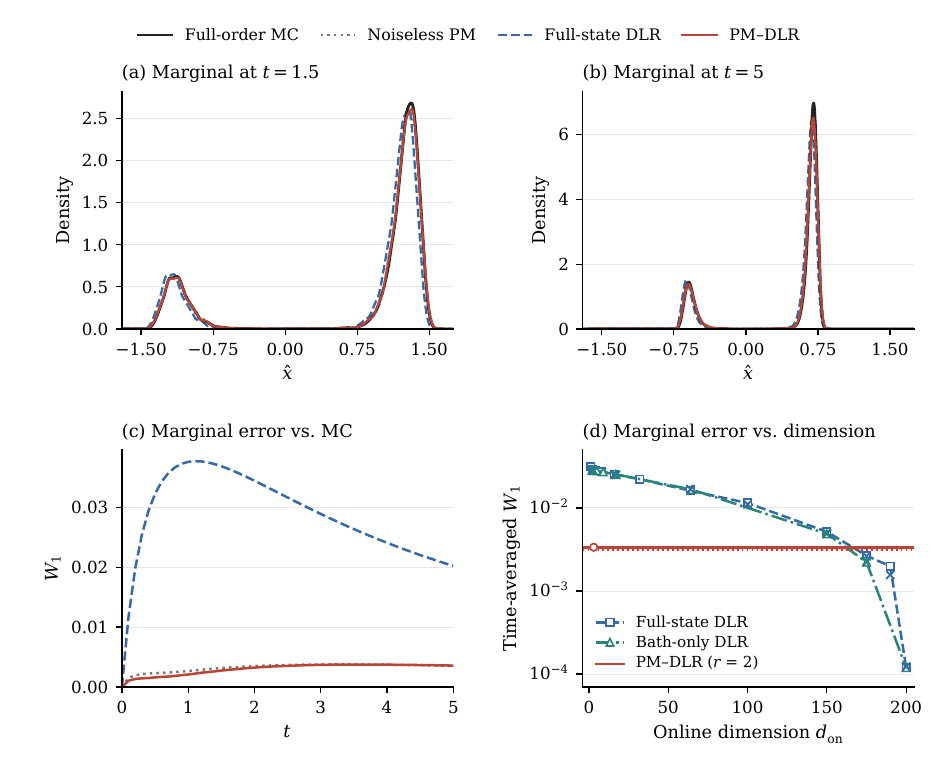}
 \caption{Marginal accuracy for a broader, weakly correlated conditional bath, $N=200$. (a,b) Marginal densities at $t=1.5$ and $5$, estimated using Gaussian kernels with bandwidth $0.025$; (c) marginal $W_1$ error over time. Panels (a)--(c) use rank-two full-state models and 4096 paired held-out paths. (d) Time-averaged marginal errors versus online dimension $d_{\mathrm{on}}$ for full-state and bath-only DLR. Connected markers and crosses correspond to two independent rank sweeps with 1024 and 2048 paired paths, respectively. Horizontal lines indicate rank-two PM--DLR ($d_{\mathrm{on}}=3$). The endpoint $d_{\mathrm{on}}=200$ compares full-order midpoint integration with RK4.}
 \label{fig:cubic_stress_marginals}
\end{figure}

At $N=200$, the median marginal error decreases from $2.86\times10^{-2}$ for rank-two DLR to $3.36\times10^{-3}$ for PM--DLR. In both independent sweeps, conventional DLR first outperforms PM--DLR at tested rank 175 (Figure~\ref{fig:cubic_stress_marginals}). Let $d_{\mathrm{on}}$ denote the number of online dynamical coordinates per trajectory, excluding the shared DLR basis and mean. Thus, $d_{\mathrm{on}}=r$ for full-state DLR, $d_{\mathrm{on}}=m+r$ for bath-only DLR and PM--DLR, and $d_{\mathrm{on}}=N$ for the full-order dynamics. Bath-only DLR, which evolves the resolved coordinate explicitly, exhibits a marginal error of $2.84\times10^{-2}$ at $d_{\mathrm{on}}=3$, the same online dimension as rank-two PM--DLR. Thus retaining the resolved coordinate alone does not remove the covariance-induced bias. Both untruncated DLR formulations recover full-order midpoint integration.

At $t=5$, the PM--DLR discrepancy from noiseless PM is $1.00\times10^{-3}$, compared with $3.57\times10^{-3}$ from MC (Figure~\ref{fig:cubic_density_t5_zoom}). The approximate probability flow already differs from MC ($3.52\times10^{-3}$); conditional fluctuations perturb it comparatively little. These discrepancies reflect numerical approximation and finite sampling, rather than a violation of the exact-centering result.

\begin{figure}[htbp]
 \centering
 \includegraphics[width=\linewidth]{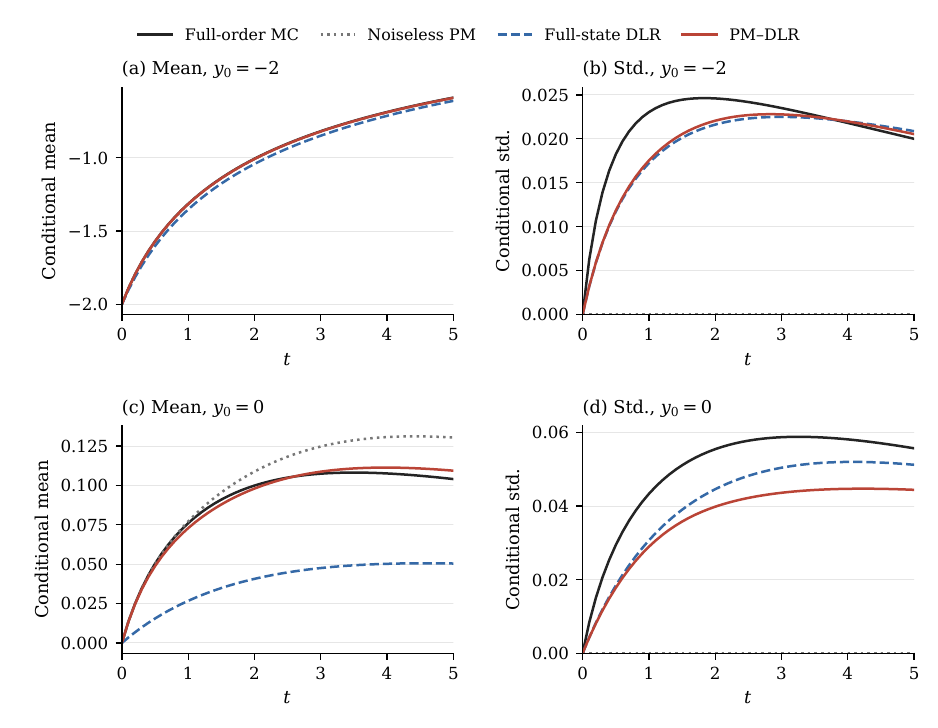}
 \caption{Covariance stress test ($N=200$). Conditional means and standard deviations given $\hat X_0=-2$ (top) and $\hat X_0=0$ (bottom), using rank-two full-state DLR and PM--DLR and the same 4096 paired held-out realizations.}
 \label{fig:cubic_stress_conditional}
\end{figure}

\paragraph{Conditional accuracy under weak compressibility}
PM--DLR reduces conditional errors relative to both DLR and noiseless PM at $y_0=-2,0,2$; at zero the respective errors are $0.01209$, $0.05165$ and $0.04210$. Figure~\ref{fig:cubic_stress_conditional} shows improved conditional means but an underestimated rare-state standard deviation.

From rank 64 to 150, the rare-state DLR error increases from $0.01667$ to $0.02726$ despite a $38\%$ decrease in full-state RMSE. A conditional velocity decomposition attributes this to the loss of cancellation between force-reconstruction and tangent-projection biases. Bath-only DLR avoids the direct resolved tangent projection and performs better for this query at high ranks. Appendix~\ref{app:cubic_stress} provides the decomposition, independent confirmation and refinement checks.

\begin{figure}[htbp]
 \centering
 \includegraphics[width=\linewidth]{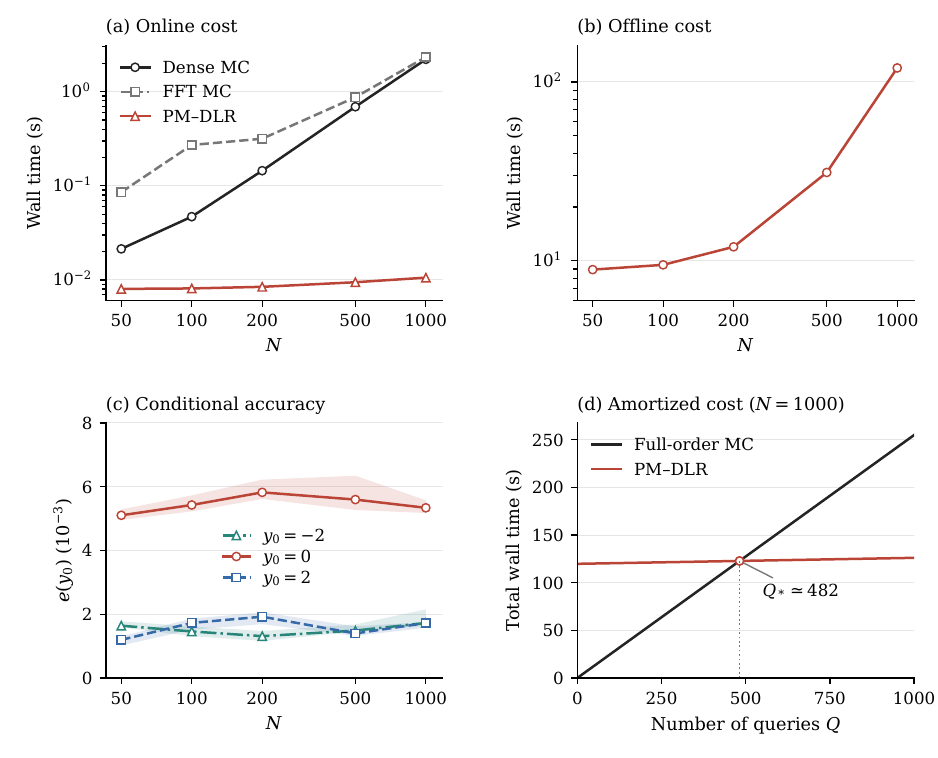}
 \caption{Computational scaling at fixed $K=3$, $p=3$ and $r=2$. (a) Median online wall times for 512 trajectories with midpoint step $0.05$; (b) complete offline cost; (c) median conditional errors and interquartile ranges over six independent reduced ensembles (2048/4096 reduced/reference paths for $N\le200$, 1024/1024 for $N\ge500$); (d) cumulative cost estimated from the matched-tolerance timings for repeated conditional queries at $N=1000$, $y_0=0$ and $\varepsilon=0.008$, including the complete offline cost. The full-order solver in (d) uses midpoint step $0.1$.}
 \label{fig:cubic_scaling}
\end{figure}

\paragraph{Computational reduction}
For the original covariance, exact polynomial contraction (Appendix~\ref{app:cubic_efficiency}) and direct conditional latent sampling eliminate microscopic reconstruction online. At fixed $K=3$, $p=3$, $r=2$, conditional errors remain comparable over $N=50$--$1000$, while the reduced online time is nearly constant (Figure~\ref{fig:cubic_scaling}). The comparison includes an FFT-based full-order solver exploiting the coupling structure.

At $N=200$, PM--DLR is $4.6$--$8.7$ times faster online at prescribed empirical accuracy, even with twice the reduced time step for full-order MC (Table~\ref{tab:cubic_weak_cost}). Including the $20.45$ s offline cost gives break-even counts of 366--848 comparable queries. Direct evaluation of the $K=3$ PC trajectories does not meet the tested tolerances (Appendix~\ref{app:cubic_efficiency}). The computational advantage concerns repeated queries in the original covariance regime.

\begin{table}[htbp]
 \centering
 \caption{Matched-tolerance benchmark ($N=200$). Errors and tolerances in units of $10^{-3}$; $q_{.75}$ denotes the empirical 75th percentile of $e(y_0)$. Median online times include conditional initialization. MC uses step $0.1$ and PM--DLR step $0.05$. $Q_*$ includes the complete offline cost.}
 \label{tab:cubic_weak_cost}
 \small
 \setlength{\tabcolsep}{4pt}
 \renewcommand{\arraystretch}{1.15}
 \begin{tabular}{@{}rrrrrrrr@{}}
 \toprule
 & & \multicolumn{2}{c}{Error ($q_{.75}$)}
   & \multicolumn{2}{c}{Time (ms)} & & \\
 \cmidrule(lr){3-4}
 \cmidrule(lr){5-6}
 $y_0$ & Tolerance & MC & PM--DLR & MC & PM--DLR
 & Speedup & $Q_*$ \\
 \midrule
 $-2$ & 3 & 2.044 & 2.395 & 61.3 & 7.16 & 8.56 & 378\\
 $0$  & 8 & 5.234 & 7.104 & 30.7 & 6.62 & 4.64 & 848\\
 $2$  & 3 & 1.748 & 2.479 & 63.3 & 7.30 & 8.66 & 366\\
 \bottomrule
 \end{tabular}
\end{table}

\subsubsection{Reciprocal energy transfer with a rotating bath}
\label{sec:rotating_bath}

We now consider a nonlinear system in which the cumulative contribution of discarded bath modes to the resolved velocity is substantial. Let $X=(y,z)\in\mathbb R\times\mathbb R^{49}$, with resolved variable $\hat X=y$, and consider
\begin{align}\label{eq:rotating_bath}
    \dot y&=-ay+g\|z\|^2,\nonumber\\
    \dot z&=(S-\Omega)z-gyz,
\end{align}
where $a=0.45$, $g=1.2/49$, $S^\top=-S$ and $\Omega$ is symmetric positive definite. The bath operator $B=S-\Omega$ contains two-dimensional rotational blocks with heterogeneous damping rates, specified in Appendix~\ref{app:rotating-parameters}. The nonlinear terms exchange energy between the resolved and bath variables, while
\begin{align}\label{eq:rotating_energy}
    \frac{d}{dt}\frac{y^2+\|z\|^2}{2}
    =-ay^2-z^\top\Omega z\leq0,
\end{align}
ensuring global existence despite the absence of global Lipschitz continuity. The independent initial resolved and bath variables satisfy
\begin{align}
    y_0&\sim0.2\,\mathcal N(-1.5,0.6^2)
    +0.8\,\mathcal N(1.5,0.6^2),\nonumber\\
    z_0&\sim\mathcal N(0,\Sigma),
\end{align}
where $\Sigma$ is diagonal with entries equal to four at coordinates $1,3,5$ and one elsewhere.

\paragraph{Low-rank representation}
The bath dynamics admits the representation
\begin{align}\label{eq:rotating_common_factor}
    z_t=e^{-g\int_0^t y_s\,ds}e^{Bt}z_0.
\end{align}
For a rank-$r$ full-state initialization containing the resolved direction and the leading $r-1$ bath covariance directions, the bath subspace evolves as $e^{Bt}\mathcal U_0^{(r-1)}$. The microscopic dynamics initialized on this subspace remains on the corresponding moving manifold. We exploit this property to evaluate the DLR dynamics without numerical basis training, using the same autonomous reconstruction for conventional DLR and PM--DLR.

Let $v_j$ denote the bath covariance eigenvalues in decreasing order. Conventional DLR omits the initial mean bath forcing
\begin{align}\label{eq:rotating_missing_mean}
    g\sum_{j=r}^{49}v_j,
\end{align}
whereas exact conditional centering retains the following fraction of the initial orthogonal fluctuation variance
\begin{align}\label{eq:rotating_retained_variance}
    \frac{\operatorname{Var}(Z_0^{(r)})}
    {\operatorname{Var}(\zeta_0)}
    =\frac{\sum_{j=1}^{r-1}v_j^2}
    {\sum_{j=1}^{49}v_j^2}.
\end{align}
At rank four, the retained modes account for only $21\%$ of the initial mean bath forcing, but $51\%$ of its fluctuation variance. PM--DLR separates these contributions by accounting for the mean forcing through the projected drift.

\paragraph{Numerical results}
We use branchwise Hermite Galerkin expansions with $K=4$, evaluate the projected drift by Fourier inversion, and approximate the conditional-centering correction by importance-weighted regression. We compare noiseless PM, conventional DLR and PM--DLR for $r\in\{4,8,16,32,50\}$. We additionally consider a problem-specific energy-completion baseline, replacing the omitted initial bath contributions to the quadratic forcing by their expectations using~\eqref{eq:rotating_common_factor}. Details are given in Appendix~\ref{app:rotating-parameters}.

Figure~\ref{fig:rotating_dynamics} illustrates the marginal and conditional dynamics at rank four. Conventional DLR substantially underestimates the energy transferred to the resolved variable, displacing its marginal law. PM--DLR follows the reference marginal while recovering conditional fluctuations absent from noiseless PM. Energy completion substantially reduces the DLR bias, but remains less accurate in reproducing the marginal probability flow.

\begin{figure}[htbp]
    \centering
    \includegraphics[width=\linewidth]{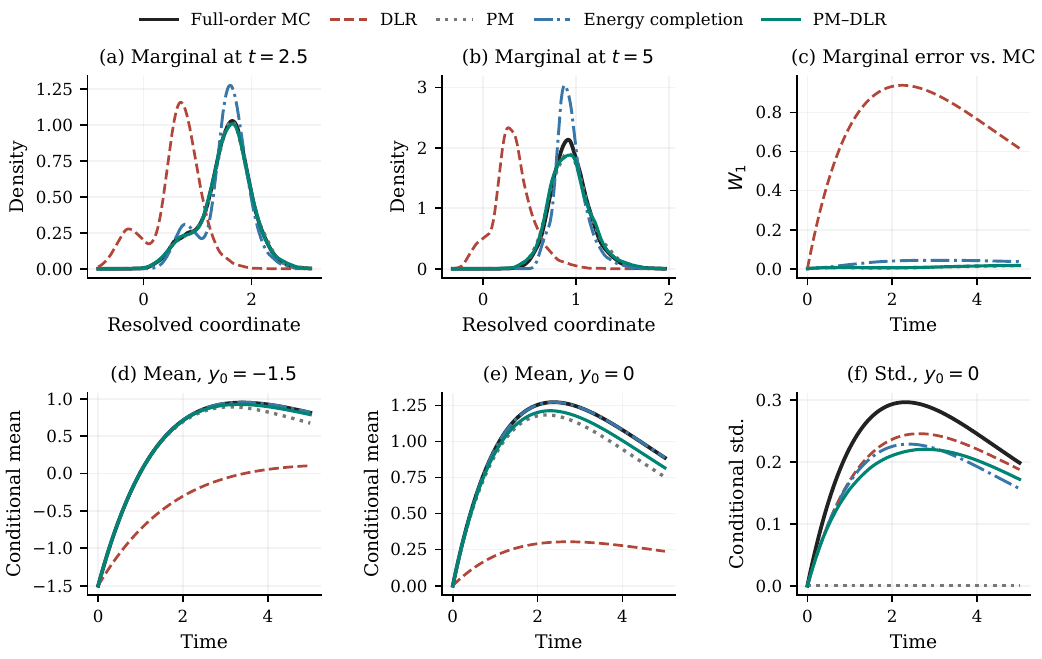}
    \caption{Rotating-bath dynamics at $K=4$ and $r=4$: (a,b) marginal densities at $t=2.5$ and $5$, (c) marginal $W_1$ error, (d,e) conditional means given $y_0=-1.5$ and $0$, and (f) conditional standard deviation given $y_0=0$. Density estimates use a common bandwidth at each time. All methods are evaluated on paired initial realizations.}
    \label{fig:rotating_dynamics}
\end{figure}

\begin{figure}[htbp]
    \centering
    \includegraphics[width=\linewidth]{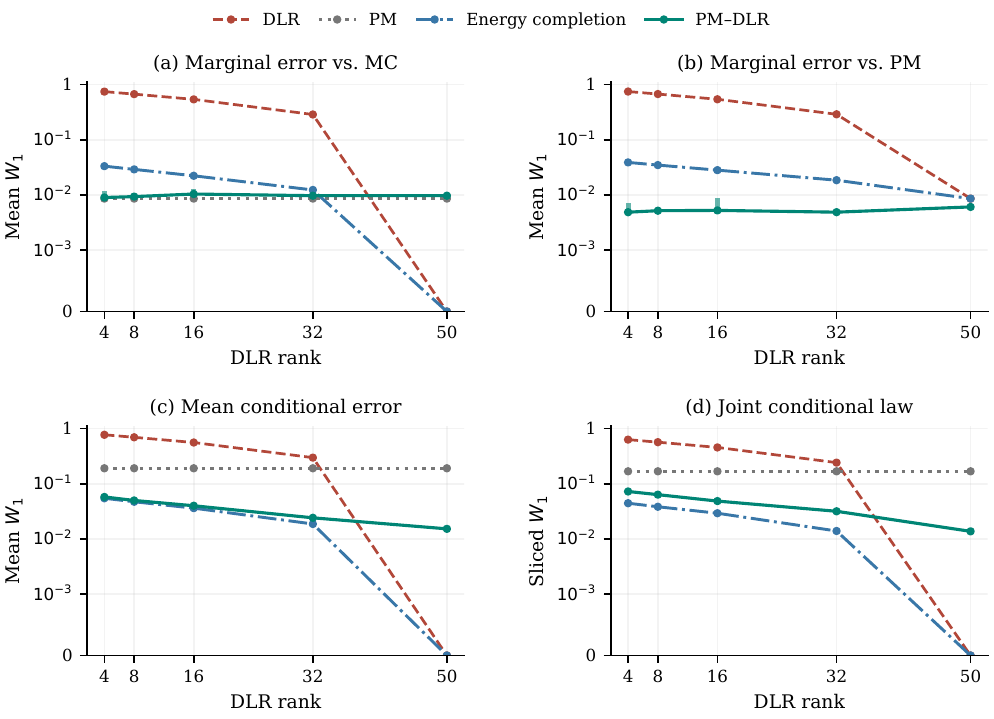}
    \caption{Rank dependence of the rotating-bath approximation errors: (a) time-averaged marginal $W_1$ error relative to full-order MC, (b) marginal discrepancy relative to noiseless PM, (c) conditional $W_1$ error averaged over $y_0\in\{-1.5,0,1.5\}$, and (d) sliced $W_1$ discrepancy of the joint conditional law at times $1$ and $5$ given $y_0=0$. Curves correspond to calibration seed $103$, with vertical ranges spanning three calibration realizations at ranks four and sixteen. The vertical scale is logarithmic above $10^{-3}$ and linear near zero.}
    \label{fig:rotating_rank}
\end{figure}

Figure~\ref{fig:rotating_rank} illustrates the distinct rank dependence of marginal and conditional accuracy. At rank four, the time-averaged marginal $W_1$ error, averaged over three calibration realizations, is $1.04\times10^{-2}$ for PM--DLR, compared with $7.42\times10^{-1}$ for conventional DLR and $3.32\times10^{-2}$ for energy completion. The PM--DLR marginal error remains approximately rank-independent, while its conditional and joint two-time errors decrease over the reported rank sweep.

Energy completion gives a smaller conditional error than PM--DLR for $y_0=0$ at low rank, but larger errors for the other two initial configurations at rank four. These differences reflect the dependence of conditional accuracy on the approximation of unresolved fluctuations.

At full rank, refining the probability-flow approximation reduces the marginal discrepancy relative to full-order MC, while refining the conditional-centering quadrature reduces the discrepancy relative to noiseless PM in the reported sensitivity test. Details are given in Appendix~\ref{app:rotating-parameters}. Together, the two dissipative benchmarks illustrate the separation between marginal compatibility and fluctuation accuracy, including a regime in which conventional DLR exhibits a substantial marginal bias. The particular bath structure also admits an efficient full-order solver, the comparison here therefore focuses on accuracy.
\subsection{Invariant measures}\label{sec:invariant_measures}
We consider Hamiltonian dynamics in the canonical ensemble, with initial condition sampled from the Gibbs invariant measure. 
This setting is particularly interesting for the proposed reduction framework. Indeed, although the probability flow is stationary, $\mu_t=\mu_{eq},\ t\geq0$, the dynamics of individual trajectories and of statistics conditioned on initial resolved data is nontrivial. They may exhibit oscillations, relaxation, and long-time correlations, although the one-time statistics remain invariant. In this setting, the pseudo-Markovian projected drift does not depend explicitly on time, $M(\hat{X})=\mathbb{E}_{\mu_{eq}}[\hat b(X)\mid \hat X]$.
This invariant measure setting therefore separates clearly two objectives: preservation of the stationary resolved marginal measure, and approximation of the resolved conditional two-time statistics.
It is thus a natural scenario to focus on the evolution of unresolved fluctuations in a time-independent ensemble. 
%Sampling from the Gibbs measure is not trivial, especially in high-dimension. 
The numerical procedure used to sample the equilibrium and conditional Gibbs ensembles is described in Appendix~\ref{app:Gibbs}.

\ \\ \
\noindent A generic Hamiltonian system consists of $n>0$ interacting particles with positions $q_i\in\mathcal V\subseteq\mathbb R^d$ and momenta $p_i\in\mathbb R ^d$. The phase-space state of the system is thus $(q,p):=(q_i,p_i)_{i=1}^n\in\Gamma=(\mathcal V\times \mathbb R^d)^n$.
The probability measure is the Gibbs invariant measure $\mu_{eq}(dq,dp)=\mathcal{Z}^{-1} \exp(-\beta H(q,p))dqdp$, where $\beta=(k_BT)^{-1}$, with the temperature $T$ and the Boltzmann constant $k_B$, $\mathcal{Z}$ the partition function. $H:\Gamma\to\mathbb R$ is the Hamiltonian function of the system, which generates the dynamics
\begin{align}
    \dot q_i = \partial_{p_i} H, \quad
    \dot p_i = -\partial_{q_i} H. 
\end{align}
Since the Hamiltonian flow conserves both the Hamiltonian and the phase-space volume, $\mu_{eq}$ is invariant under the dynamics.

\ \\ \
\noindent For the distinguished-particle experiments in both systems, the DLR approximation is applied only to the unresolved degrees of freedom, which act as an effective bath. For the collective stress observable, we instead use full-state DLR. 
Keeping the resolved variable explicit while applying the low-rank representation only to the unresolved bath provides a better control of the conditioning involved in both the noise centering for the augmented resolved dynamics, and the initial resolved data. This is important since the complex and potentially chaotic nature of trajectories of these Hamiltonian systems does not ensure that initially close trajectories will remain close at later times.

\subsubsection{Kac-Zwanzig heat bath model with nonlinear interactions}
We consider the Kac-Zwanzig heat bath model \cite{zwanzig2001nonequilibrium}, to which we add nonlinear interactions between the bath components. This model describes a distinguished particle evolving in a double-well potential and interacting with a bath of $n_b=n-1$ coupled oscillators. We set $d=1$, and the position and momentum of the distinguished particle are denoted by $(q,p)\in\mathbb R^2$, while positions and momenta of the bath oscillators are denoted by $(x_j,v_j)\in\mathbb R^2$, $j=1,\ldots,n_b$. The phase-space state is thus $(q,p,(x_j,v_j)_{j=1}^{n_b})$. We work in reduced units with unit masses and $k_B=1$. The distinguished particle evolves in the double-well potential $V(q)=E_{\mathrm b}[\left(\frac{q}{a}\right)^2-1]^2$ and the Hamiltonian is
\begin{align}
H(q,p,x,v)=&\frac{p^2}{2}+V(q)+\frac12\sum_{j=1}^{n_b}v_j^2+\frac12\sum_{j=1}^{n_b}\omega_j^2(x_j-\frac{c_j}{\omega_j^2}q)^2\\
&+\varepsilon\sum_{i,j=1,i<j}%{\substack{i,j=1\\i<j}}
^{n_b}A_{ij}W\big[(x_i-\frac{c_i}{\omega_i^2}q)-(x_j-\frac{c_j}{\omega_j^2}q)\big].
\end{align}
Introducing $g_j:=c_j/\omega_j^2$ and the shifted coordinates $y_j=x_j-g_jq$, $j=1,\ldots,n_b$, we write $y=(y_1,\dots,y_{n_b})$, $v=(v_1,\dots,v_{n_b})$, and $g=(g_1,\dots,g_{n_b})$. The Hamiltonian in the shifted coordinates becomes
$\widetilde H(q,p,y,v)={p^2}/{2}+V(q)+\frac12\sum_{j=1}^{n_b}v_j^2+\Phi(y),$
where
$\Phi(y)=\frac12\sum_{j=1}^{n_b}\omega_j^2y_j^2+\varepsilon\sum_{\substack{i,j=1\\i<j}}^{n_b}A_{ij}W(y_i-y_j),\ W(s)=\frac{\kappa_2}{2}s^2+\frac{\kappa_4}{4}s^4.$
This non-canonical transformation has unit Jacobian and yields a product measure in the shifted coordinates, $\mu_{eq}(dq,dp,dy,dv)=\mu_{res}\otimes\mu_{bath}$, with
$\mu_{res}(dq,dp)=\mathcal{Z}_{res}^{-1}\exp\big[-\beta\big(\frac{p^2}{2}+V(q)\big)\big]dqdp$, $
\mu_{bath}(dy,dv)=\mathcal{Z}_{bath}^{-1}\exp\big[-\beta\big(\frac{|v|^2}{2}+\Phi(y)\big)\big]dydv.$
The corresponding equations of motion are Hamiltonian with respect to the transformed non-canonical symplectic structure
\begin{align}
\dot q&=p,\qquad \dot p=-\frac{4E_{\mathrm b}}{a^2}q\big[\left(\frac{q}{a}\right)^2-1\big]+\sum_{j=1}^{n_b}g_j\frac{\partial\Phi}{\partial y_j}(y),\\
\dot y_j&=v_j-g_jp,\qquad \dot v_j=-\omega_j^2y_j-\varepsilon\sum_{k=1,k\neq j}%{\substack{k=1\\k\neq j}}
^{n_b}A_{jk}\left[\kappa_2(y_j-y_k)+\kappa_4(y_j-y_k)^3\right].
\end{align}
We consider this system with $n=100$, so the total dimension is $N=200$. We fix $m=2$ and define the resolved variables as the state of the distinguished particle, $\hat X:=(q,p)$. 
Since the Gibbs measure factorizes in the shifted coordinates and $\Phi$ is even, the conditional expectation of $\nabla\Phi(y)$ given $(q,p)$ vanishes. The equilibrium conditional drift of the resolved variables is therefore
\begin{align}
\mathbb E_{\mu_{eq}}\left[(\dot q,\dot p)\mid q,p\right]=(p,-\partial_qV(q)).
\end{align}
We use the parameters $\beta=1$, $E_{\mathrm b}=2$, $a=1$, $\varepsilon=0.10$, $\kappa_2=0.50$, $\kappa_4=0.03$, $\eta_{\mathrm f}=0.80$, $\omega_{\mathrm c}=2$, $\omega_{\max}=4\omega_{\mathrm c}=8$, and $\Delta t=4\times10^{-3}$. The bath-interaction graph is a nearest-neighbor chain, with $A_{j,j+1}=A_{j+1,j}=1$ for $j=1,\ldots,n_b-1$, and all other entries equal to zero. The oscillator frequencies are chosen by uniformly discretizing the interval $[0,\omega_{\max}]$, with $\Delta\omega=\omega_{\max}/n_b$ and $\omega_j=(j-\frac12)\Delta\omega$ for $j=1,\ldots,n_b$, while the particle-bath coupling coefficients are determined from the Ohmic spectral density $J(\omega)=\eta_{\mathrm f}\omega e^{-\omega/\omega_{\mathrm c}}$, according to $c_j=\left(\frac{2}{\pi}\omega_jJ(\omega_j)\Delta\omega\right)^{1/2}$ and $g_j=c_j/\omega_j^2$. Note that $\eta_{\mathrm f}$ controls the overall strength of the coupling to the bath, while $\omega_{\mathrm c}$ is the cutoff frequency.

\paragraph{Numerical approximation}
We apply bath-only DLR in the shifted coordinates $(y,v)$, with ranks $r\in\{4,8,16,32,64,128,160,192,198\}$. The initial basis is constructed from the quadratic bath stiffness and the particle-bath coupling coefficients, and the latent coordinates are sampled from the Gibbs distribution restricted to the initial reduced manifold. We compare PM--DLR with conventional DLR, using the same initial basis and reduced microscopic initial states at each rank. For conventional DLR, the DLR factors evolve separately for each ensemble, whereas PM--DLR uses the globally trained manifold and conditional-centering correction for all queries. Here, the projected drift is known exactly, $\widetilde M=M=(p,-\partial_q V(q))$. The numerical parameters and implementation details are given in Appendix~\ref{app:kz-implementation}.

\begin{figure}[htbp]
    \centering
    \includegraphics[width=\linewidth]{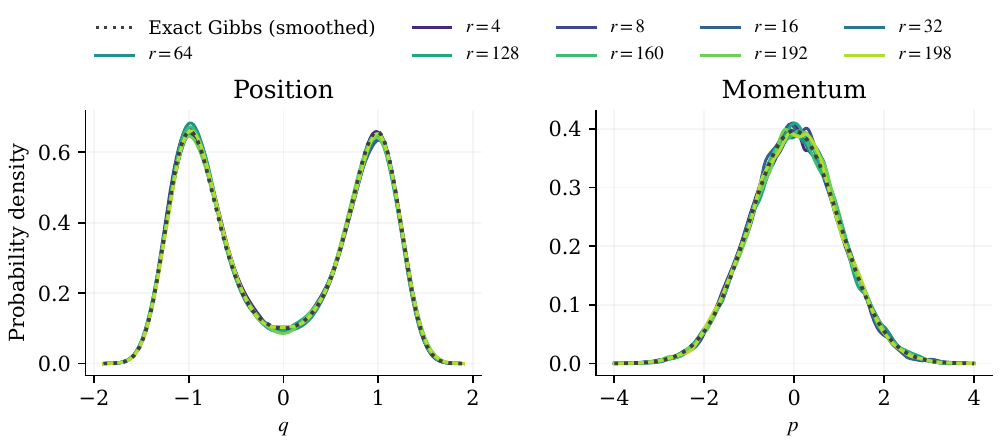}
    \caption{Kac--Zwanzig system. Marginal densities of position and momentum at $t=6$ for PM--DLR at different bath ranks, compared with their equilibrium densities. At each rank, $12\,000$ calibration trajectories and $12\,000$ independent evaluation trajectories are used. The numerical and reference densities are smoothed using the same Gaussian bandwidth.}
    \label{fig:kz_marginal_preservation}
\end{figure}

\begin{figure}[htbp]
    \centering
    \includegraphics[width=\linewidth]{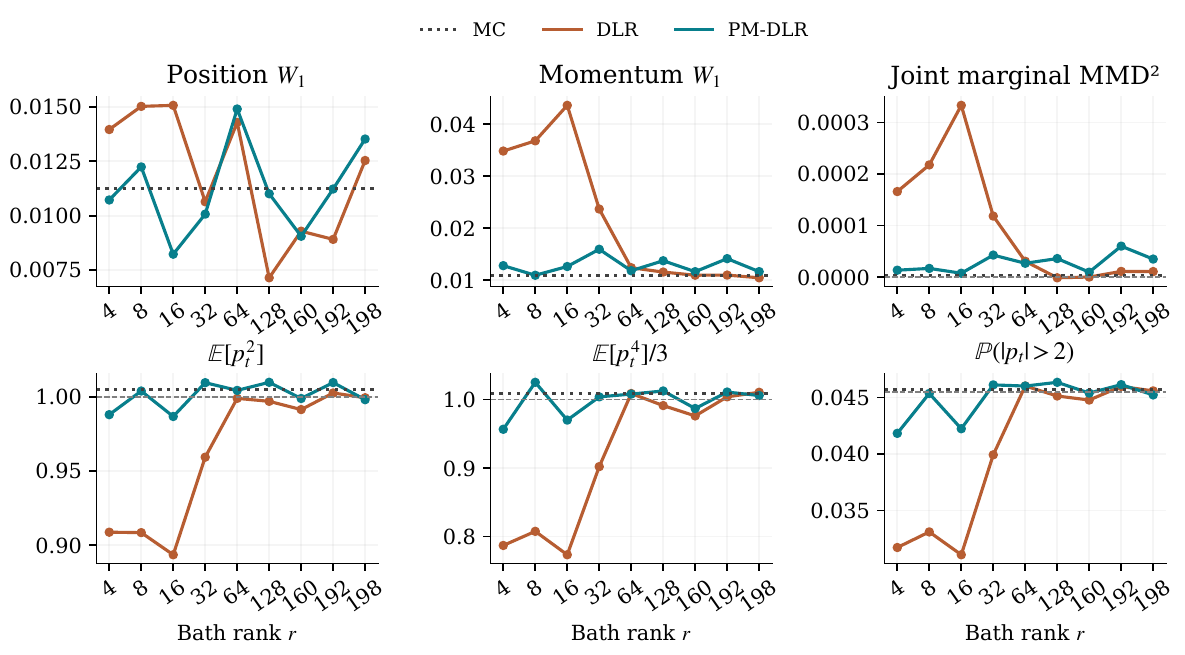}
    \caption{Kac--Zwanzig system. Marginal discrepancies and momentum statistics averaged over $[0,6]$ as functions of the bath rank. Top: marginal $W_1$ discrepancies of position and momentum, and joint marginal squared MMD. Bottom: second and normalized fourth momentum moments, and probability of $|p|>2$. Each method uses $12\,000$ equilibrium evaluation trajectories per rank, with a separate ensemble of $12\,000$ trajectories for PM--DLR calibration.}
    \label{fig:kz_marginal_rank}
\end{figure}

\paragraph{Marginal and conditional accuracy}
Figure~\ref{fig:kz_marginal_preservation} compares the marginal densities obtained with PM--DLR at different ranks with the equilibrium densities. Although both methods are initialized from the same resolved equilibrium distribution, conventional DLR exhibits significant marginal discrepancies at low ranks (Figure~\ref{fig:kz_marginal_rank}). For instance, at rank $8$, the time-averaged second momentum moments obtained with conventional DLR and PM--DLR are $0.9085$ and $1.0039$, respectively, compared with the equilibrium value $1$. The corresponding momentum $W_1$ discrepancies are $0.0368$ and $0.0110$, while the reference MC discrepancy is $0.0109$. Similar improvements are observed for the joint marginal squared MMD and higher momentum statistics. At higher ranks, both methods yield comparable marginal discrepancies. Additional experiments with larger ensembles, refined time steps and longer time horizons are reported in Appendix~\ref{app:kz-implementation}.

Figure~\ref{fig:kz_conditional_results} illustrates the convergence of the conditional expectations $\mathbb E[\hat Y_t\mid\hat Y_0]$ and conditional laws $\operatorname{Law}(\hat Y_t\mid\hat Y_0)$ for two resolved initial states, $(q_0,p_0)=(-0.4,0)$ and $(-0.9,1.8)$. For both methods, the conditional errors generally decrease as the DLR rank increases. PM--DLR generally reduces the conditional-law discrepancies at low ranks, although the conditional means are not uniformly more accurate than those obtained with conventional DLR. Additional conditional and multi-time statistics are reported in Figures~\ref{fig:kz_conditional_q}--\ref{fig:kz_joint_rank}. At full bath rank, the remaining discrepancies arise from numerical approximations and finite-sample estimation rather than DLR truncation.

\begin{figure}[htbp]
    \centering
    \includegraphics[width=\linewidth]{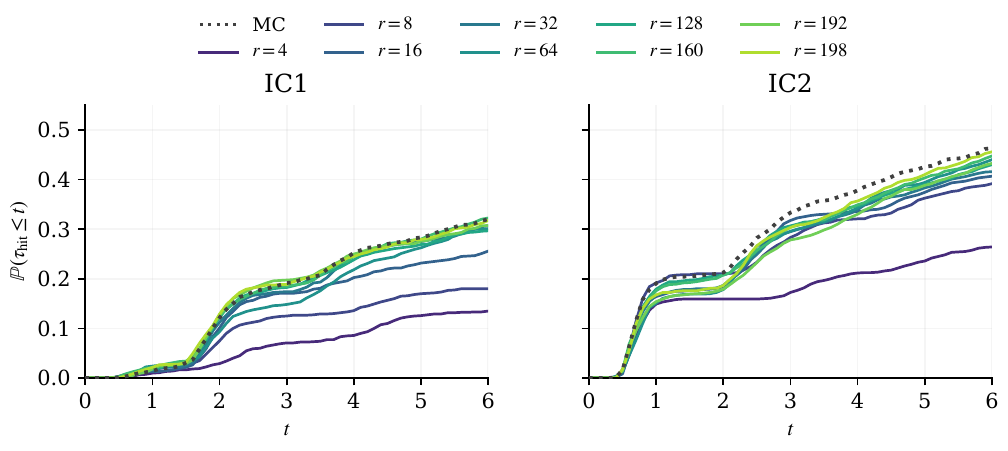}
    \caption{Kac--Zwanzig system. Cumulative distribution functions $\mathbb P(\tau_{\mathrm{hit}}\leq t)$ of the first-crossing time of the potential barrier $q=0$, for the initial resolved states $(q_0,p_0)=(-0.4,0)$ (IC1) and $(-0.9,1.8)$ (IC2). Reference MC distributions are compared with those obtained using PM--DLR at different bath ranks. Each ensemble contains $1200$ trajectories.}
    \label{fig:kz_hitting_statistics}
\end{figure}

Figure~\ref{fig:kz_hitting_statistics} illustrates the distribution of the first-crossing time of the potential barrier, $\tau_{\mathrm{hit}}=\inf\{t\geq0:q_t\geq0\}$, conditioned on the initial resolved state. The agreement with the reference MC first-crossing distributions generally improves with increasing rank. A quantitative comparison with conventional DLR is provided in Table~\ref{tab:kz_hitting}.

\begin{figure}[htbp]
    \centering
    \includegraphics[width=\linewidth]{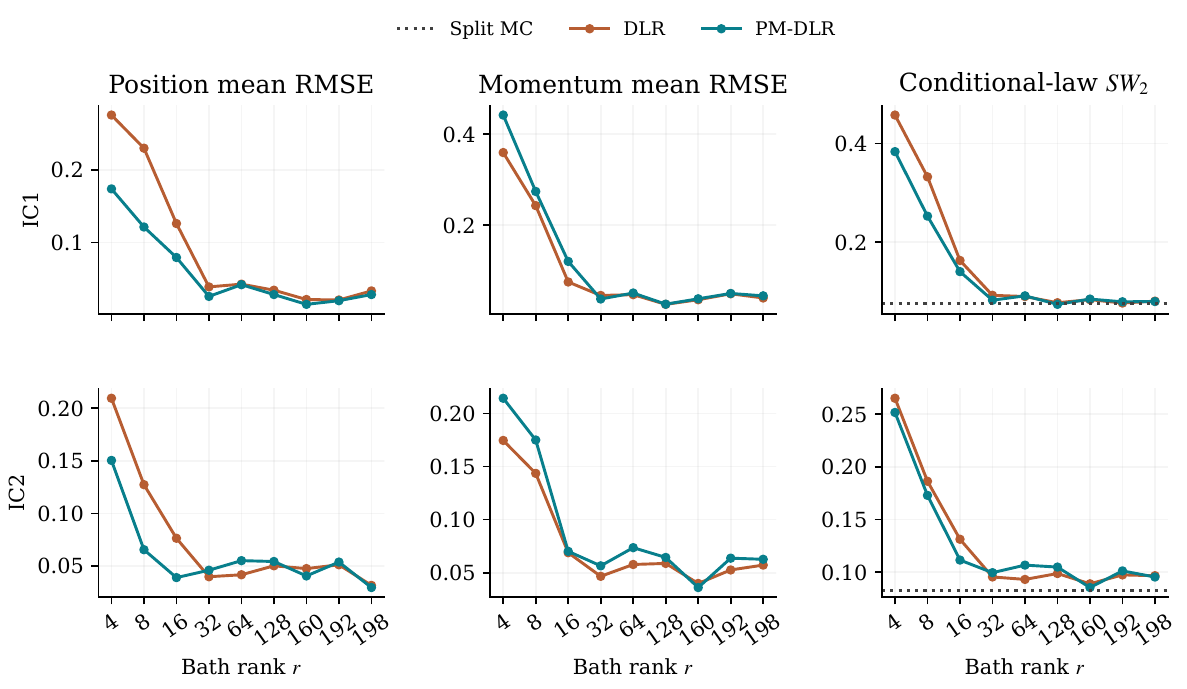}
    \caption{Kac--Zwanzig system. Conditional errors as functions of the bath rank for the initial resolved states $(q_0,p_0)=(-0.4,0)$ (IC1) and $(-0.9,1.8)$ (IC2). From left to right: root-mean-square errors of the conditional mean position and momentum, and time-averaged $SW_2$ discrepancies between the conditional laws. The dotted curves indicate the split-reference discrepancies. Each conditional ensemble contains $1200$ trajectories.}
    \label{fig:kz_conditional_results}
\end{figure}

\subsubsection{Regularized Lennard-Jones potential}\label{sec:lj}
We consider $n$ particles with positions $q_i\in\mathbb R^2$ and momenta $p_i\in\mathbb R^2$. The phase-space state is denoted by $(q,p):=(q_i,p_i)_{i=1}^n$. The particles interact through the regularized pairwise Lennard-Jones (LJ) potential $\phi_{reg}(q_i,q_j)$, with a force-shifted truncation at $r_c$ \cite{shiftedpotential} so that both the potential and force vanish at the cutoff, and a quadratic continuation below $r_0$. A quadratic confining potential ensures normalizability of the Gibbs measure. The Hamiltonian is
\begin{align}
    H(q,p)=\sum_{i=1}^n\frac{\|p_i\|^2}{2m_i}+\sum_{1\leq i<j\leq n}\phi_{reg}(q_i,q_j)+\frac{\kappa}{2}\sum_{i=1}^n\|q_i\|^2.
\end{align}
We use LJ-reduced units, $\varepsilon=m_i=\sigma=k_B=1$, with $\kappa=0.5$, $r_0=1.08\sigma$, and $r_c=2.5\sigma$. 
Writing $s=\|q_i-q_j\|$ and $\phi(s)=4(s^{-12}-s^{-6})$, we define the force-shifted potential $\phi_{\mathrm{sf}}(s)=\phi(s)-\phi(r_c)-\phi'(r_c)(s-r_c)$. The regularized pair potential is $\phi_{\mathrm{reg}}(q_i,q_j)=\varphi_{\mathrm{reg}}(s)$, where
\begin{align*}
\varphi_{\mathrm{reg}}(s)=
\begin{cases}
\phi_{\mathrm{sf}}(r_0)+\phi_{\mathrm{sf}}'(r_0)(s-r_0)
+\frac12\phi''(r_0)(s-r_0)^2, & s<r_0,\\
\phi_{\mathrm{sf}}(s), & r_0\leq s<r_c,\\
0, & s\geq r_c.
\end{cases}
\end{align*}
The radial potential is twice continuously differentiable across $r_0$ and continuously differentiable across $r_c$, but its second derivative generally jumps at $r_c$. Since $\varphi_{\mathrm{reg}}'(0^+)\ne0$, the Cartesian pair potential is not differentiable at particle coincidence. In the numerical implementation, we evaluate the pair-force expression using the distance $\max(s,10^{-12})$, retaining the actual displacement vector and setting the pair contribution to zero at and beyond the cutoff. The Lennard--Jones experiments are therefore numerical illustrations outside the global Lipschitz assumption (A1).
The invariant Gibbs measure is $\mu_{eq}(dq,dp)=\mathcal Z^{-1}\exp(-\beta H(q,p))\,dq\,dp$, with $\beta=1$. We use $n=10$ particles, so that $N=40$, and a symplectic DLR approximation (Appendix~\ref{sec:symplectic}).

\paragraph{Tagged particle}
We resolve the position and momentum of the first particle, $\hat X=(q_1,p_1)\in\mathbb R^4$, and apply bath-only symplectic DLR to the remaining $36$ phase-space coordinates, with ranks $r\in\{4,8,12,16,24,32,36\}$. The equilibrium projected drift is $M(q_1,p_1)=(p_1,M_F(q_1))$, where $M_F(q_1)=\mathbb E_{\mu_{eq}}[F_1\mid q_1]$ and $F_1=-\nabla_{q_1}H$. We approximate $M_F$ by integrating out the Gaussian center of mass analytically and estimating the distribution of the relative coordinates empirically. Both PM--DLR and conventional symplectic DLR are initialized from the same reduced conditional Gibbs samples at each rank. The numerical parameters, initialization and conditional-centering procedure are described in Appendix~\ref{app:lj-compact}.

\begin{figure}[htbp]
    \centering
    \includegraphics[width=\linewidth]{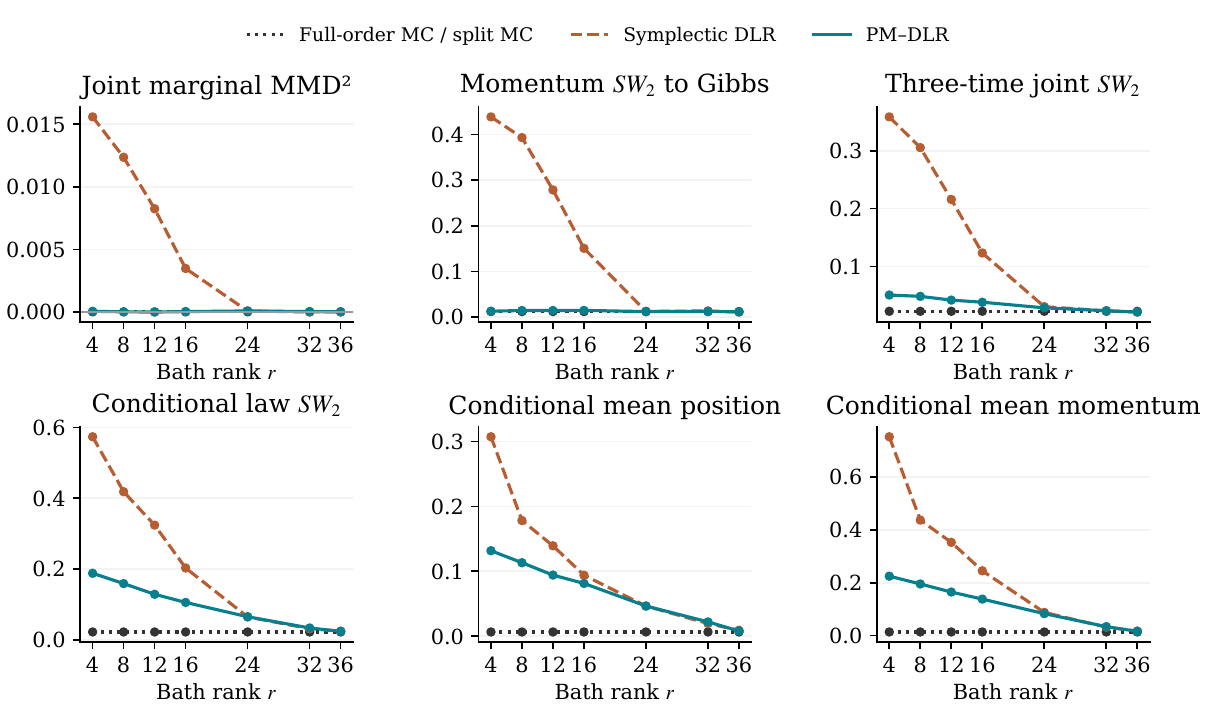}
    \caption{LJ tagged particle. Rank dependence of marginal, temporal and conditional discrepancies over $[0,2]$. The three-time law concatenates states at $t=0,1,2$. Conditional-law errors are averaged over three initial states, and conditional-mean errors are standardized RMSEs. The PM--DLR calibration ensemble contains $64\,000$ trajectories. The equilibrium evaluation ensembles contain $24\,000$ trajectories per rank, and the reduced conditional ensembles contain $6000$ trajectories per query. The MC curves indicate reference sampling variability, using split references for joint and conditional statistics.}
    \label{fig:lj-marginal-preservation}
\end{figure}

Figure~\ref{fig:lj-tagged-density} compares the radial-position and momentum densities obtained with both methods at $t=2$. Despite its symplectic structure, conventional DLR exhibits significant marginal discrepancies at low ranks, whereas PM--DLR yields densities close to the equilibrium reference across the considered rank range. This observation is corroborated by the distributional discrepancies in Figure~\ref{fig:lj-marginal-preservation}. For instance, at rank $8$, the time-averaged momentum $SW_2$ discrepancy decreases from $0.3929$ to $0.0144$, comparable to the reference MC discrepancy of $0.0121$. Similarly, the radial-position $W_1$ discrepancy decreases from $0.2531$ to $0.0131$, compared with $0.0094$ for MC. Near full rank, both methods yield comparable marginal discrepancies.

\begin{figure}[htbp]
    \centering
    \includegraphics[width=\linewidth]{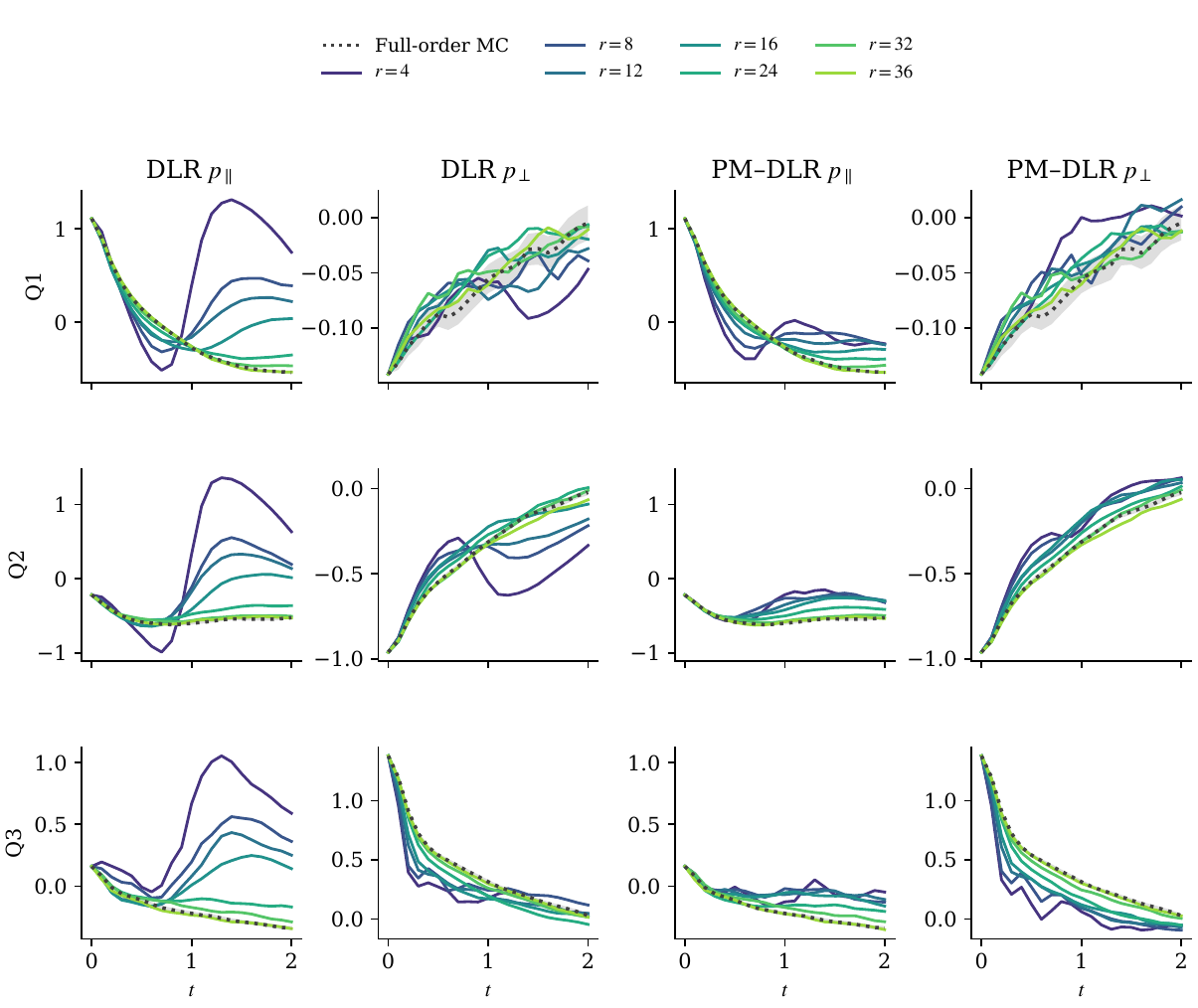}
    \caption{LJ tagged particle. Conditional mean momentum for the three prescribed initial states (rows), in the radial--tangential frame fixed by the initial tagged position. Left two columns: symplectic DLR; right two columns: PM--DLR. All seven ranks are shown. The dotted reference and shaded nominal pointwise $95\%$ Monte Carlo standard-error bands use $12\,000$ microscopic trajectories per query; each reduced curve uses $6\,000$.}
    \label{fig:lj-conditional-means}
\end{figure}

Figures~\ref{fig:lj-conditional-means} and~\ref{fig:lj-conditional-position} illustrate the approximation of the conditional mean trajectories for three prescribed initial resolved states (Table~\ref{tab:lj-queries}). Over $[0,2]$, PM--DLR improves the approximation of the conditional means and conditional laws at ranks $4$--$16$. For instance, at rank $8$, the conditional momentum RMSE decreases from $0.4366$ to $0.1953$, and the three-time joint $SW_2$ discrepancy decreases from $0.3053$ to $0.0482$, compared with $0.0224$ for split MC. The largest improvements in conditional and temporal statistics occur at low and intermediate ranks.

\begin{figure}[htbp]
    \centering
    \includegraphics[width=\linewidth]{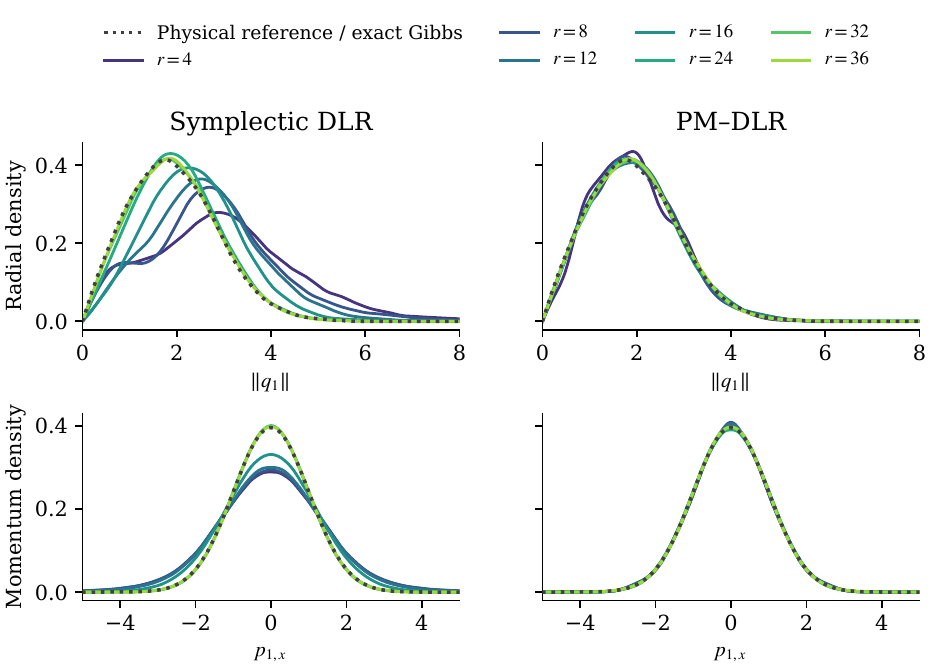}
    \caption{LJ tagged particle. Radial position (top) and one-component momentum (bottom) densities at $t=2$, for all seven bath ranks. Left: coupled symplectic DLR; right: PM--DLR. Each curve uses $24\,000$ evaluation trajectories. Dotted curves denote the full-order radial reference and the exact Gaussian momentum density, evaluated with the same smoothing as the numerical densities. See Appendix~\ref{app:lj-compact} for the estimators.}
    \label{fig:lj-tagged-density}
\end{figure}

\paragraph{Internal stress}\label{sec:lj-stress}
As a nonlinear collective observable, we consider the three independent components of the integrated internal stress tensor
\begin{align*}
    \Pi(q,p)=\sum_{i=1}^n\frac{p_i\otimes p_i}{m_i}+\sum_{i<j}(q_i-q_j)\otimes F_{ij},
\end{align*}
where $F_{ij}$ is the pair force exerted by particle $j$ on particle $i$. We consider the isotropic stress $(\Pi_{xx}+\Pi_{yy})/2$, normal difference $(\Pi_{xx}-\Pi_{yy})/2$ and shear $\Pi_{xy}$. Since $\Pi$ is even under momentum reversal and its microscopic time derivative is odd, the equilibrium projected drift vanishes. We construct surrogate trajectories by conditionally centering the microscopic stress derivative $D\Pi(\widetilde X_t^{(r)})b(\widetilde X_t^{(r)})$ evaluated along full-state symplectic DLR trajectories. We compare PM--DLR with the direct stress readout of conventional symplectic DLR, for ranks $r\in\{8,16,24,32,40\}$. Both methods share the same reduced microscopic initial states. In PM--DLR, the independent representation of the resolved observable allows the stress to be initialized at its prescribed physical value, whereas conventional DLR evaluates it from the reconstructed microscopic state. The resulting differences therefore reflect both the initial representation of the observable and its subsequent evolution. The initialization and conditional-centering procedure are described in Appendix~\ref{app:lj-compact}.

\begin{figure}[htbp]
    \centering
    \includegraphics[width=\linewidth]{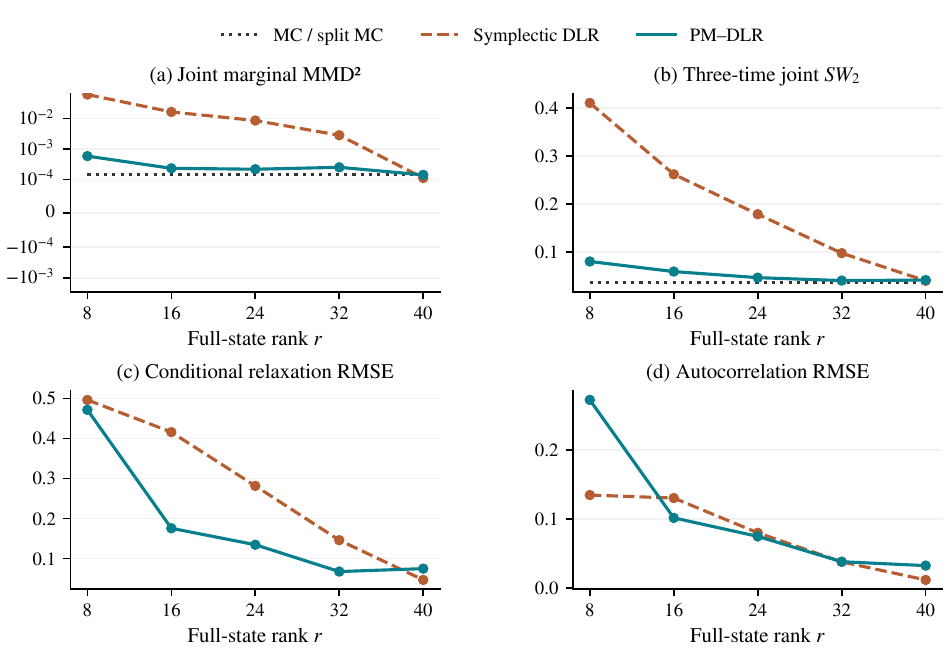}
    \caption{LJ internal stress. Rank dependence of the time-averaged joint marginal squared MMD estimate over $[0,1]$, three-time joint $SW_2$ discrepancy at times $0,0.5,1$, conditional relaxation RMSE and autocorrelation RMSE. The calibration and evaluation ensembles contain $16\,000$ and $12\,000$ trajectories, respectively. Dotted curves in the top panels denote full-order MC or split-MC discrepancies. The MMD estimates are displayed on a symmetric logarithmic scale with a linear region around zero.}
    \label{fig:stress-joint}
\end{figure}

Figures~\ref{fig:stress-density} and~\ref{fig:stress-joint} illustrate the marginal and temporal accuracy of the two methods. At rank $8$, the time-averaged joint marginal squared MMD decreases from $6.10\times10^{-2}$ to $5.83\times10^{-4}$, while the three-time joint $SW_2$ discrepancy decreases from $0.4109$ to $0.0808$, compared with $0.0362$ for split MC. The improvements persist through rank $32$, while both methods become competitive at full rank. PM--DLR also improves the conditional relaxation statistics at ranks $8$--$32$, although the autocorrelation errors are not uniformly reduced (Figures~\ref{fig:lj-stress-relaxation-extension} and~\ref{fig:lj-stress-autocorrelation}).

\begin{figure}[htbp]
    \centering
    \includegraphics[width=\linewidth]{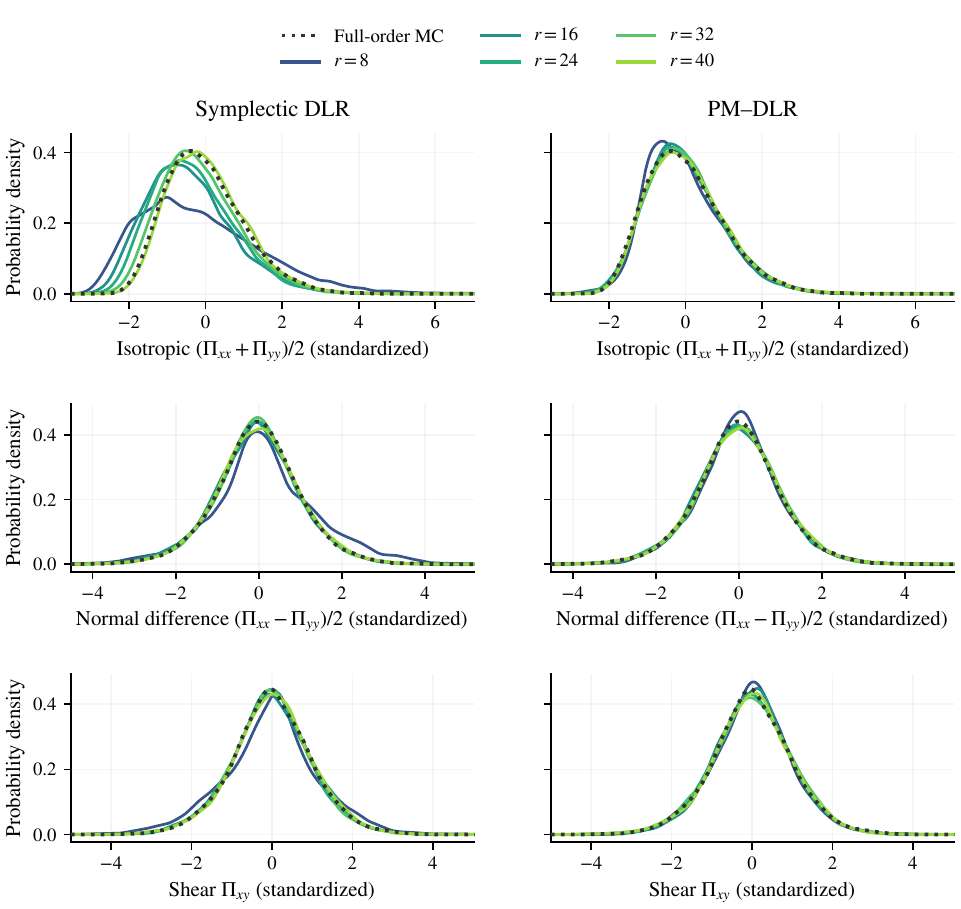}
    \caption{LJ internal stress. Densities of the three standardized stress components at $t=1$ for all five full-state ranks. Left: symplectic DLR; right: PM--DLR. Dotted curves: full-order MC. All estimates use $12\,000$ trajectories and the same Gaussian bandwidth $0.16$ in standardized coordinates.}
    \label{fig:stress-density}
\end{figure}

\FloatBarrier
\subsection{Discussion}

The numerical results illustrate the separation between marginal compatibility and the approximation of unresolved trajectory variability. At the population level, for well-defined continuous-time dynamics, exact conditional centering preserves the prescribed resolved marginal independently of the DLR rank. In the numerical implementation, discrepancies arise from the approximation of the projected drift and centering correction, finite-sample estimation, and time discretization.
In the nonstationary experiments, we compare the PM--DLR marginals with both the full-order Monte Carlo marginals and the corresponding noiseless PM marginals. The latter comparison provides a measure of the additional marginal discrepancy associated with the numerical introduction of low-rank fluctuations, independently of the choice of full-order reference. The PM--DLR marginals remain close to the corresponding PM marginals over the tested ranks.
Moreover, the numerical experiments demonstrate that introducing low-rank fluctuations can substantially improve the approximation of the conditional law $\operatorname{Law}(\hat{Y}_t\mid\hat{Y}_0)$ relative to noiseless PM. The conditional dynamical accuracy depends on the quality of the low-rank representation, the projected-drift approximation, and the numerical conditional centering. The conditional errors generally decrease with increasing rank, although their dependence on rank can be nonmonotone. Marginal compatibility, in contrast, is imposed independently of rank by exact conditional centering.
For the Kac--Zwanzig system, where the projected drift is known exactly, the comparison with conventional DLR illustrates the role of conditional centering in preserving the resolved marginal distribution. The observed marginal discrepancies of conventional DLR persist under time-step refinement, while PM--DLR yields marginal discrepancies close to those of the reference MC ensemble over the considered range of ranks.
For the Lennard--Jones system, the comparison with coupled symplectic DLR further separates preservation of Hamiltonian structure from preservation of a specified resolved marginal law. The large reduction in low-rank marginal errors, together with comparable conditional accuracy near full rank, illustrates the distinct role of conditional centering. The stress example also shows that improving a joint marginal and a three-time discrepancy need not improve every autocorrelation or conditional relaxation statistic.
The Hamiltonian experiments compare the complete numerical realizations of conventional DLR and PM--DLR, including their respective strategies for evolving the low-rank representation. In contrast, the coupled cubic experiment uses a shared low-rank representation, allowing the effect of conditional centering to be assessed more directly.
The effectiveness of DLR depends on the linear approximability of the unresolved solution ensemble, a concept traditionally associated with the Kolmogorov $n$-width. In the present stochastic setting, the decay of the POD covariance eigenvalues provides a more directly relevant measure of mean-square linear approximability. Slow decay of these eigenvalues may limit the efficiency of fixed-rank representations, motivating rank-adaptive \cite{dlr_symplectic} or nonlinear reduced representations.

\section{Conclusions}
\label{sec:conclusions}

We have developed a marginal-compatible model reduction framework for approximating the conditional trajectory statistics of selected observables in high-dimensional dynamical systems with uncertain initial conditions. The central contribution is the separation between the representation of unresolved dynamics and the preservation of the resolved marginal probability flow. By combining pseudo-Markovian projection with conditionally centered low-rank fluctuations, the proposed PM--DLR framework allows unresolved trajectory variability to be approximated without introducing a marginal bias due to low-rank truncation in the ideal continuous-time formulation.

The numerical experiments illustrate the benefits of this separation in both nonstationary and equilibrium settings. In particular, PM--DLR can achieve substantially smaller marginal discrepancies than conventional DLR at low ranks, while improving the approximation of conditional and path-dependent statistics relative to noiseless Markovian projection. The internal stress example further demonstrates the applicability of the framework to nonlinear collective observables. The computational benchmarks illustrate the potential of the offline-online formulation for repeated conditional queries, provided that the offline cost can be amortized.

Several challenges remain. The general well-posedness of the law-dependent conditionally centered dynamics requires additional regularity assumptions, and convergence with respect to the approximation rank remains to be established for general nonlinear dynamics. In practice, the accuracy of the projected drift and conditional centering also needs to be controlled. As in conventional nonlinear DLR, computational savings depend on the efficient evaluation of the reduced vector field. While the polynomial structure of the cubic system allows this evaluation to be performed without full-state reconstruction, more general nonlinear systems may require hyper-reduction. The combination of the proposed framework with hyper-reduction, adaptive rank selection, and more expressive nonlinear representations of unresolved dynamics constitutes a natural direction for future work.

More broadly, the proposed construction demonstrates that marginal probability-flow compatibility can be treated as an independent structural constraint in trajectory-based model reduction. This allows the representation of unresolved dynamics to be selected according to its ability to reproduce the temporal statistics of interest, without requiring it to simultaneously reproduce the marginal probability flow. This perspective extends beyond dynamical low-rank approximation and provides a general principle for enriching Markovian-projected dynamics with reduced models of unresolved temporal variability.

\FloatBarrier
\section*{Acknowledgments}
The authors would like to acknowledge Prof. Fabio Nobile for his insightful comments on the dynamical low-rank approximation technique.  
This project is supported by the Swiss National Science Foundation grant 212876.

\section*{Code availability}
The numerical implementations, experimental configurations, and scripts used to generate the figures and tables are available in the accompanying Zenodo repository at \url{https://doi.org/10.5281/zenodo.24974346}.

\bibliographystyle{unsrt}
%\bibliography{references}
\bibliography{ref_siam}

\clearpage
\appendix
\section{Background on dynamical low-rank approximation}\label{sec:background_dlr}
Dynamical low-rank (DLR) approximation evolves a reduced representation by projecting the vector field onto the tangent space of a fixed-rank manifold \cite{dlr,FepponLermusiaux2018}. We recall the matrix and stochastic formulations and the geometric constraints required for Hamiltonian dynamics.

\subsection{Matrix DLR approximation}\label{sec:matrix_dlr}
Consider the matrix differential equation
\begin{align}\dot A_t=\mathcal F(A_t),\qquad A_t\in\mathbb R^{N\times K}.\label{eq:matrix_evolution}\end{align}
For $0<r<\min(N,K)$, let $\mathcal M_r=\{A\in\mathbb R^{N\times K}:\operatorname{rank}(A)=r\}$. The Dirac--Frenkel approximation is
\begin{align}\dot A_t^{(r)}=\underset{\delta A\in T_{A_t^{(r)}}\mathcal M_r}{\operatorname{argmin}}\|\delta A-\mathcal F(A_t^{(r)})\|_F^2.\label{eq:matrix_dirac_frenkel}\end{align}
Write $A^{(r)}=USV^\top$ with $U^\top U=V^\top V=I_r$ and nonsingular $S\in\mathbb R^{r\times r}$. Under the gauge
\begin{align}U^\top\dot U=0,\qquad V^\top\dot V=0,\label{eq:matrix_gauge}\end{align}
the tangent vectors are
\begin{align}T_{A^{(r)}}\mathcal M_r=\{\delta U S V^\top+U\delta S V^\top+US\delta V^\top:U^\top\delta U=0,\ V^\top\delta V=0\}.\label{eq:matrix_tangent_space}\end{align}
The Frobenius-orthogonal tangent projector is
\begin{align}P_{T_{A^{(r)}}\mathcal M_r}G=UU^\top G+GVV^\top-UU^\top GVV^\top.\label{eq:matrix_tangent_projector}\end{align}
The normal equations yield
\begin{subequations}\label{eq:matrix_dlr_factor_equations}
\begin{align}
\dot S&=U^\top\mathcal F(A^{(r)})V,\label{eq:matrix_dlr_core}\\
\dot U&=(I_N-UU^\top)\mathcal F(A^{(r)})VS^{-1},\label{eq:matrix_dlr_left_basis}\\
\dot V&=(I_K-VV^\top)\mathcal F(A^{(r)})^\top US^{-\top}.\label{eq:matrix_dlr_right_basis}
\end{align}\end{subequations}
These equations require $S$ to remain nonsingular. Small singular values motivate robust and rank-adaptive schemes \cite{LubichOseledets2014,KieriLubichWalach2016,CerutiLubich2022,CerutiKuschLubich2022,KuschEinkemmerCeruti2023,CerutiKuschLubich2024}. Storage decreases from $O(NK)$ to $O(r(N+K)+r^2)$, but force evaluations may still retain full-order cost; exploiting structure or hyper-reduction is needed for a generic arithmetic speedup \cite{NaderiBabaee2023,ChaturantabutSorensen2010,PagliantiniVismara2025}.

\subsection{Stochastic DLR approximation}\label{sec:stochastic_dlr}
Let $X_t\in L^2(\Omega;\mathbb R^N)$. The dynamically orthogonal ansatz \cite{SapsisLermusiaux2009} is
\begin{align}X_t^{(r)}=m_t+U_tz_t,\quad U_t^\top U_t=I_r,\quad\mathbb E[z_t]=0.\label{eq:stochastic_dlr_ansatz}\end{align}
Here $m_t=\mathbb E[X_t^{(r)}]$. The representation is invariant under $(U,z)\mapsto(UQ,Q^\top z)$ for orthogonal $Q$; we use the gauge $U_t^\top\dot U_t=0$. Define
\begin{align}\mathcal Z_r&=\{z\in L^2(\Omega;\mathbb R^r):\mathbb E[z]=0,\ \mathbb E[zz^\top]\succ0\},\nonumber\\
\mathcal M_r&=\{m+Uz:m\in\mathbb R^N,\ U^\top U=I_r,\ z\in\mathcal Z_r\}.\label{eq:affine}\end{align}
Its gauge-fixed tangent space consists of $\delta m+\delta Uz+U\delta z$ with $U^\top\delta U=0$ and $\mathbb E[\delta z]=0$. For the random evolution
\begin{align}\dot X_t=b(X_t),\quad X_0\in L^2(\Omega;\mathbb R^N),\label{eq:random_evolution_equation}\end{align}
the stochastic Dirac--Frenkel principle is
\begin{align}\dot X_t^{(r)}=\underset{\delta X\in T_{X_t^{(r)}}\mathcal M_r}{\operatorname{argmin}}\mathbb E\|\delta X-b(X_t^{(r)})\|^2.\label{eq:stochastic_dirac_frenkel}\end{align}
Writing $\overline b_t=\mathbb E[b(X_t^{(r)})]$ and $C_t=\mathbb E[z_tz_t^\top]$, the factor equations are
\begin{align}
\dot m_t&=\overline b_t,\nonumber\\
\dot z_t&=U_t^\top(b(X_t^{(r)})-\overline b_t),\nonumber\\
\dot U_t&=(I_N-U_tU_t^\top)\mathbb E[(b(X_t^{(r)})-\overline b_t)z_t^\top]C_t^{-1}.\label{eq:evolution_dlr}
\end{align}
These equations preserve latent centering and basis orthogonality as long as the evolution is well defined and $C_t$ remains invertible. For approximation error estimates and maximal-interval results, we refer to \cite{MusharbashNobileZhou2015,FepponLermusiaux2018,KazashiNobile2021,KazashiNobileZoccolan2025}.

\subsubsection{Equivalence to matrix DLR}\label{app:equivalence dlr}
For samples $\omega_1,\ldots,\omega_K$, set
\begin{align}A_t&=[X_t^{(r)}(\omega_1)-m_t,\ldots,X_t^{(r)}(\omega_K)-m_t],\nonumber\\
Z_t&=[z_t(\omega_1)^\top;\ldots;z_t(\omega_K)^\top].\end{align}
Then
\begin{align}A_t=U_tZ_t^\top.\label{eq:stochastic_matrix_factorization}\end{align}
Assuming that $Z_t$ has full column rank, its thin QR factorization $Z_t=V_tR_t$, with $S_t=R_t^\top$, yields
\begin{align}A_t=U_tS_tV_t^\top.\label{eq:stochastic_to_matrix_dlr}\end{align}
The empirical covariance is $C_{K,t}=K^{-1}Z_t^\top Z_t=K^{-1}R_t^\top R_t$. When $m_t$ is the empirical mean, the latent samples satisfy $\sum_{k=1}^K z_t(\omega_k)=0$, and the empirical stochastic DLR equations correspond to matrix DLR applied to the centered sample matrix, with the empirical mean of the vector field subtracted from each column.

\subsection{Symplectic DLR for Hamiltonian dynamics}\label{sec:symplectic}

In the Lennard--Jones experiments, symplectic DLR \cite{MusharbashNobileVidlickova2020,dlr_symplectic,Pagliantini2021} is used to evolve a time-dependent low-rank representation of either the unresolved bath or the full microscopic state. Denote by $D=d_{\mathrm{DLR}}$ the dimension of the canonical phase space being compressed and by $J_D$ its canonical symplectic matrix. The reduced representation is
\begin{align}
    R_t^{(r)} &= m_t+U_tz_t,\qquad U_t\in\mathbb R^{D\times r},\\
    U_t^\top U_t &= I_r,\qquad U_t^\top J_DU_t=J_r,
\end{align}
where $r$ is even and corresponds to $r/2$ canonical pairs.

For each sample $k$, define the Hamiltonian gradient with respect to the compressed variables by
\begin{align}
    g_t^{(k)} &=
    \begin{cases}
        \nabla_B H\bigl(Y_t^{(k)},m_t+U_tz_t^{(k)}\bigr),
        & \text{bath-only DLR},\\
        \nabla H\bigl(m_t+U_tz_t^{(k)}\bigr),
        & \text{full-state DLR},
    \end{cases}\\
    \bar g_t &= \frac{1}{K_D}\sum_{k=1}^{K_D}g_t^{(k)}.
\end{align}
The mean and latent coordinates satisfy
\begin{align}
    \dot m_t &= J_D\bar g_t,\\
    \dot z_t^{(k)} &= J_rU_t^\top\bigl(g_t^{(k)}-\bar g_t\bigr).
\end{align}
In the bath-only formulation, the resolved canonical variables additionally satisfy
\begin{align}
    \dot Y_t^{(k)}=J_Y\nabla_Y H\bigl(Y_t^{(k)},m_t+U_tz_t^{(k)}\bigr).
\end{align}
Writing
\begin{align}
    Z_t &= [z_t^{(1)},\ldots,z_t^{(K_D)}],\\
    G_t &= [g_t^{(1)}-\bar g_t,\ldots,g_t^{(K_D)}-\bar g_t],\\
    S_t &= Z_tZ_t^\top+J_rZ_tZ_t^\top J_r^\top+\lambda_t I_r,
    \qquad \lambda_t>0,
\end{align}
the symplectic DLR basis equation is $\dot U_t=F_t$, with
\begin{align}
    F_t=(I_D-U_tU_t^\top)
    \bigl(J_DG_tZ_t^\top-G_tZ_t^\top J_r^\top\bigr)S_t^{-1}.
\end{align}
The orthosymplectic constraints imply $J_DU_t=U_tJ_r$. Since $S_t$ commutes with $J_r$, the basis velocity satisfies $J_DF_t=F_tJ_r$ and $U_t^\top F_t=0$.

The basis is integrated using a Cayley retraction. With $\Omega=FU^\top-UF^\top$, the update is
\begin{align}
    U_{\mathrm{new}}=
    \left(I_D-\frac{h}{2}\Omega\right)^{-1}
    \left(I_D+\frac{h}{2}\Omega\right)U.
\end{align}
The matrix $\Omega$ is skew-symmetric and commutes with $J_D$, so its Cayley transform preserves both orthogonality and symplecticity in exact arithmetic. The corresponding constraint residuals are monitored during DLR training.

For PM--DLR, the mean $m_t$ and basis $U_t$ obtained during training are archived and reused in the global calibration and conditional online stages. The symplectic constraints apply to the learned microscopic representation, while marginal compatibility of the resolved surrogate is imposed through conditional centering.

\section{Beyond finite-variation noise}\label{app:beyond_inf_var}
Corollary~\ref{thm:consistent-noise} concerns absolutely continuous paths driven by finite-variation fluctuations $Z_tdt$. Consider instead an It\^o perturbation driven by a Brownian motion $W_t$
\begin{align}d\hat Y_t=(M_t(\hat Y_t)+Z_t)dt+\Sigma_t\,dW_t,\end{align}
Assuming $\mathbb E\int_0^T(|M_t(\hat Y_t)|+|Z_t|+\|\Sigma_t\|_{\mathrm F}^2)\,dt<\infty$, It\^o's formula gives, for $\varphi\in C_c^2(\hat\Gamma)$ and almost every $t$
\begin{align}
\frac{d}{dt}\mathbb E[\varphi(\hat Y_t)]&=\mathbb E[\nabla\varphi(\hat Y_t)\cdot M_t(\hat Y_t)]
+\mathbb E[\nabla\varphi(\hat Y_t)\cdot Z_t]
+\frac12\mathbb E[\nabla^2\varphi(\hat Y_t):\Sigma_t\Sigma_t^\top].
\end{align}
Let $\nu_t=\operatorname{Law}(\hat Y_t)$, $\bar Z_t(y)=\mathbb E[Z_t\mid\hat Y_t=y]$, and $a_t(y)=\mathbb E[\Sigma_t\Sigma_t^\top\mid\hat Y_t=y]$. Compatibility with the reference marginal continuity equation requires the \emph{combined} additional generator to vanish:
\begin{align}-\nabla\cdot(\bar Z_t\nu_t)+\frac12\sum_{i,j=1}^m\partial_{y_i y_j}(a_{ij,t}\nu_t)=0\quad\text{in distributions}.\end{align}
If $\bar Z_t=0$, compatibility requires $\sum_{i,j=1}^m\partial_{y_i y_j}(a_{ij,t}\nu_t)=0$. On $\mathbb R^m$, under the above integrability assumption, testing this identity with compactly supported approximations of $|y|^2$ yields $\int\operatorname{tr}(a_t(y))\,\nu_t(dy)=0$, and hence $\Sigma_t=0$ almost surely for almost every $t$. A nontrivial diffusion therefore requires a compensating drift to preserve the prescribed marginal law.

\section{Well-posedness of the reduced dynamics}\label{app:well-posedness}
Corollary~\ref{thm:consistent-noise} establishes marginal preservation under the assumption that the centered dynamics admits a solution with the required integrability. Existence and uniqueness for the nonlinear PM--DLR dynamics depend in particular on the regularity of the law-dependent centering map
\begin{align}
m_p(y):=\mathbb E_p[V\mid Y=y],\qquad p=\operatorname{Law}(Y,V),
\end{align}
The conditional-expectation map $p\mapsto m_p$ need not be continuous in a fixed $L^2$ space with respect to $\mathcal W_2$ perturbations of the joint law, even when the conditioning marginal is fixed. Regularity of the projected drift $M_t$ alone is therefore insufficient to establish well-posedness of the centered dynamics.
The conditional-expectation map $p\mapsto m_p$ need not be continuous in a fixed $L^2$ space with respect to $\mathcal W_2$ perturbations of the joint law, even when the conditioning marginal is fixed. Regularity of the projected drift $M_t$ alone is therefore insufficient to establish well-posedness of the centered dynamics. Related difficulties arise in the inversion of Markovian projections, particularly in local stochastic volatility models \cite{LackerShkolnikovZhang2020}, although the additive velocity correction considered here leads to a different law-dependent evolution.

For the finite-ensemble implementation, one may obtain a more limited result under explicit assumptions on the regression map.
For example, let $\psi:\mathbb R^m\to\mathbb R^J$ be a locally Lipschitz feature vector and let $\lambda>0$. For sample pairs $(Y_k,V_k)_{k=1}^K$, define the ridge coefficients
\begin{align}
\Theta=(K^{-1}\Psi^\top\Psi+\lambda I_J)^{-1}K^{-1}\Psi^\top V,\qquad
\Psi_{kj}=\psi_j(Y_k).
\end{align}
The coefficient map is locally Lipschitz in the sample configuration, since the feature map is locally Lipschitz and the normal matrix is uniformly bounded below by $\lambda I_J$. If the remaining vector field satisfies the Carath\'eodory conditions with locally integrable bounds and local Lipschitz constants, the coupled finite-dimensional ODE admits a unique maximal solution on the domain where the latent covariance is nonsingular. Continuation may fail through state blow-up or loss of latent covariance rank. The argument applies to regularized regression with locally Lipschitz features. The dependence of the other centering estimators, including piecewise cubic Hermite interpolation (PCHIP), on the sample configuration requires a separate analysis. Well-posedness of the population-level law-dependent dynamics remains open in the general nonlinear setting.

\section{Sampling the Gibbs measure}\label{app:Gibbs}
The two Hamiltonian examples use different equilibrium sampling procedures. For the interacting Kac--Zwanzig model, the resolved equilibrium marginal is sampled directly, while the independent bath Gibbs distribution in the shifted coordinates is sampled by rejection sampling from its quadratic Gibbs proposal, both in the full bath and on the initial reduced manifold. The sampling procedure is described in Appendix~\ref{app:kz-implementation}. For the Lennard--Jones system, positions are sampled with parallel Metropolis-adjusted Langevin algorithm (MALA) chains \cite{RobertsTweedie1996}, and momenta are sampled from their exact Gaussian equilibrium law. For the full-order tagged-particle conditional ensembles, the resolved particle position and momentum are held fixed, while the unresolved coordinates are sampled from the corresponding conditional Gibbs distribution.
For the reduced Lennard--Jones manifolds we use replica-exchange MALA with reusable Gibbs libraries; the tagged-particle conditional resampling and approximate stress-matching procedures are specified in Appendix~\ref{app:lj-compact}. More scalable equilibrium sampling strategies, including learned samplers, may be considered in higher dimensions \cite{NoeEtAl2019}.

\section{Numerical parameters and implementation details}
\label{app:numerical_parameters}
\subsection{Coupled cubic dynamics}
\label{app:bimodal-parameters}

The final time is $T=5$. For each considered dimension $N$, the matrix $B\in\mathbb R^{(N-2)\times N}$ is defined using zero-based indices by
\begin{align*}
    B_{i-2,(i+\ell)\bmod N}&=a_\ell,
    \qquad i=2,\ldots,N-1,\quad \ell=0,\ldots,4,
\end{align*}
with $(a_0,\ldots,a_4)=(0.4,0.3,0.2,0.1,0.05)$, and set all other entries and the first two columns to zero. Let $B_\perp$ denote the last $N-2$ columns of $B$ and define
\begin{align*}
    v&=\begin{pmatrix}
        0.16\\
        \operatorname{diag}(B_\perp^\top B_\perp)
    \end{pmatrix},\\
    \kappa&=(0.5,0.15,\ldots,0.15)^\top,\\
    s_j&=\sqrt{\max\{v_j-0.16\kappa_j^2,10^{-12}\}}.
\end{align*}
The covariance is $\Sigma_N=L_NL_N^\top$, where
\begin{align*}
    L_N&=\begin{pmatrix}
        0.4&0\\
        0.4\kappa&L_\perp
    \end{pmatrix},\\
    L_\perp L_\perp^\top
    &=0.7\operatorname{diag}(s^2)+0.3ss^\top,
\end{align*}
and $L_\perp$ is the lower-triangular Cholesky factor.

\subsubsection{Branchwise weak approximation and computational scaling}\label{app:cubic_efficiency}
\paragraph{Probability-flow approximation}
For $I\in\{L,R\}$ with weights $(0.2,0.8)$ and independent $\xi\sim\mathcal N(0,I_N)$, write $X_0=m_I+L_N\xi$. The branchwise Hermite Galerkin index set is
\begin{align*}
 \Lambda_K=\{\alpha\in\mathbb N_0^N:\prod_{j=1}^N(\alpha_j+1)\le K\}.
\end{align*}
For $K=3$, $|\Lambda_K|=2N+1$. We use RK4 (step $0.1$) and cubic spline interpolation at intervals $0.025$. Set $Y=X_{1,t}^{\rm PC,k}$, $B=H(X_t^{\rm PC,k})$, and $v_j(y)=((y-\mathbb E_kY)/\sqrt{\operatorname{Var}_kY})^j$, $j=0,\ldots,3$. The weak system is
\begin{align*}
 G_{ij}=\mathbb E_k[w(Y)v_i(Y)v_j(Y)],\qquad h_i=\mathbb E_k[w(Y)Bv_i(Y)],\qquad Ga=h.
\end{align*}
For positive $w$ and finite moments, conditional orthogonality gives
\begin{align*}
 \mathbb E_k[w(Y)|P(Y)-B|^2]
 =\mathbb E_k[w(Y)|P(Y)-\mathbb E_k[B\mid Y]|^2]+\mathbb E_k[w(Y)\operatorname{Var}_k(B\mid Y)].
\end{align*}
Thus weighting changes only the approximation norm.

\paragraph{Adaptation to rare configurations}
The standard approximation uses $w=1$. The adapted fit uses
\begin{align*}
 w(y)=(1-\theta)+\frac{\theta}{3}\sum_{\ell=1}^3\exp(\lambda_\ell y-\kappa(\lambda_\ell)),
 \quad \theta=1/2,\quad \kappa(\lambda)=\log\mathbb E_k[e^{\lambda Y}].
\end{align*}
With $Y=c+a^\top\xi+\xi^\top D\xi$, $D$ diagonal, the tilted input is Gaussian with
\begin{align*}
 \Sigma_\lambda=(I-2\lambda D)^{-1},\qquad \mu_\lambda=\lambda\Sigma_\lambda a,
 \qquad I-2\lambda D\succ0.
\end{align*}
The tilts solve $\kappa'(\lambda_\ell)=y_\ell^*$. The targets $(-0.2,0,0.2)$ are clipped to the attainable interval under $|\lambda_\ell|\sqrt{\operatorname{Var}_kY}\le20$ and $\Sigma_{\lambda_\ell}\preceq4I$. With $Z=(Y-\mathbb E_kY)/\sqrt{\operatorname{Var}_kY}$, Gram and right-hand-side entries are derivatives at zero of $\mathbb E[e^{sZ}]$ and $\mathbb E[Be^{sZ}]$ under each original or tilted Gaussian measure. The quadratic PC map and polynomial $B$ permit analytical evaluation after affine Gaussian transformation.

For the standard and weighted polynomials $P_t^k,P_{t,w}^k$, set $s(y)=\min(1,\max(0,(0.5-|y|)/0.2))$ and $\chi=3s^2-2s^3$. The localized drift is
\begin{align}\label{eq:cubic_local_weak}
 \widetilde M_t(y)=g(y)+\frac{\sum_k\pi_k\rho_t^{\rm PC,k}(y)[(1-\chi(y))P_t^k(y)+\chi(y)P_{t,w}^k(y)]}{\sum_k\pi_k\rho_t^{\rm PC,k}(y)}.
\end{align}
We restrict the standardized argument of the standard polynomial to $[-6,6]$ by clipping, while the weighted polynomial is evaluated without clipping. The localization and tilt parameters are selected in preliminary experiments and held fixed during validation. At $N=200$, the weighted Gram matrices have condition numbers of up to $7.2\times10^7$, motivating the restriction to cubic polynomials.

\paragraph{Scalar branch densities}
Write $\xi=(u,\eta)$ with independent standard Gaussian coordinates and let $T_t^k$ be the branchwise PC map. For regular conditioning values, the change of variables in $u$ gives
\begin{align}\label{eq:bimodal_preintegration}
 \rho_t^{\rm PC,k}(y)=\int\sum_{u:T_{1,t}^k(u,\eta)=y}
 \frac{\varphi(u)}{|\partial_uT_{1,t}^k(u,\eta)|}\,d\gamma_{N-1}(\eta),
\end{align}
Here $\varphi$ is the standard Gaussian density. We compute the quadratic roots analytically and approximate the integral using $2048$ scrambled Sobol points (seed $101$), restricting the roots to $|u|\leq15$ and imposing a lower bound of $10^{-12}$ on the absolute Jacobian. Vanishing denominators are treated by interpolation or endpoint continuation. The projected drift is tabulated at $801$ points in $[-4.9,4.9]$ at time intervals of $0.025$, with linear spatial interpolation and endpoint continuation.

\paragraph{DLR and centering}
The DLR manifold is trained using $3000$ samples (seed $101$), with the explicit midpoint method and QR retraction at time steps of $0.05$. The surrogate is integrated using the same midpoint step, while the reference trajectories are integrated using RK4 with step $0.05$. The initial latent coordinates are sampled directly from the conditional Gaussian mixture. At rank two, we perform the centering calibration using $24$ Gauss--Hermite nodes for the scalar conditional latent fluctuation and $801$ initial resolved nodes in $[-4.9,4.9]$ per mixture branch and quadrature node. At each midpoint stage, the conditional mean of $b_1(R_t^{(2)})-g(\hat Y_t)$ is evaluated from all piecewise-linear fiber preimages using inverse-Jacobian weights, excluding increments with magnitude below $10^{-14}$. The resulting ratios are tabulated at $801$ resolved coordinates over the intersection of the fiber range and the drift grid. Values corresponding to densities below $10^{-200}$ are obtained by interpolation, and the centering map is represented by PCHIP with endpoint continuation. The self-drift cancels under conditional centering, and calibration is performed under the original, untilted mixture.

\paragraph{Exact polynomial contraction}
Since the microscopic vector field is cubic, both the latent velocity and the reconstructed resolved velocity are polynomials of degree at most three in the latent coordinates. At each midpoint stage, we precompute and store the coefficient matrix $E_t^{(r)}$ satisfying
\begin{align}
\begin{pmatrix}
U_t^\top[b(m_t+U_tz)-\dot m_t]\\
e_1^\top b(m_t+U_tz)
\end{pmatrix}
=E_t^{(r)}\mathcal P_3(z),
\end{align}
where $\mathcal P_3(z)$ collects all monomials of total degree at most three in $z$, including the constant. The number of monomials is $\binom{r+3}{3}$, which equals ten at rank two. The online computation evaluates these polynomials directly and applies the archived QR transformations and latent recentering shifts. Together with the stored projected drift, centering map and conditional latent initialization parameters, this eliminates full-dimensional reconstruction and microscopic vector-field evaluation during the online propagation.

For the rank study, we use $12\,000$ calibration trajectories with initial resolved proposal $q_0=0.65p_0+0.35\mathcal U[-3.5,3.5]$ and transported importance weights $p_0/q_0$. Weighted conditional means are estimated in $100$ bins of equal sample count and interpolated using PCHIP. Both centering estimators use the same projected drift, with regression-based centering considered across ranks and quadrature-based centering at rank two.

\begin{figure}[htbp]
 \centering
 \includegraphics[width=\linewidth]{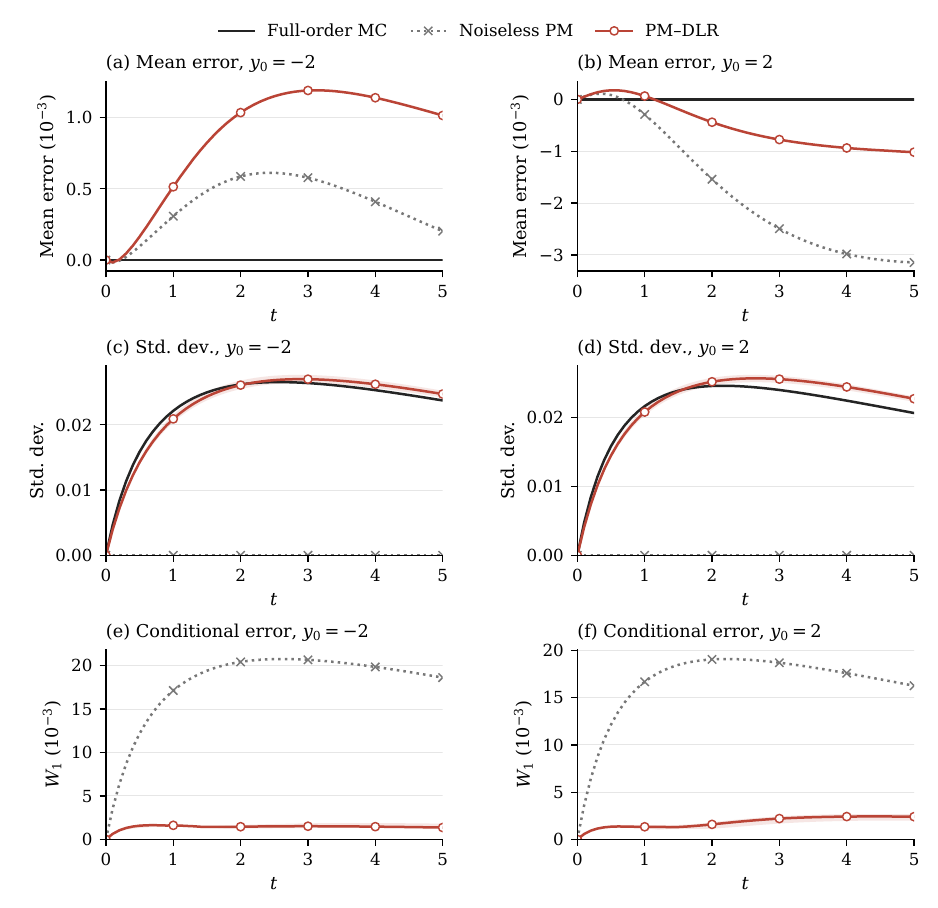}
 \caption{Typical conditional queries ($N=200$), $y_0=-2$ (left) and $2$ (right). Rows show conditional mean error relative to MC, standard deviation, and conditional $W_1$ discrepancy. Pointwise medians over six independent 2048-path validation ensembles; bands in the standard-deviation and conditional-error panels show interquartile ranges with independent 8192-path references. Only adapted PM--DLR is displayed, as the standard results are indistinguishable at these states.}
 \label{fig:cubic_typical}
\end{figure}

\begin{figure}[htbp]
 \centering
 \includegraphics[width=\linewidth]{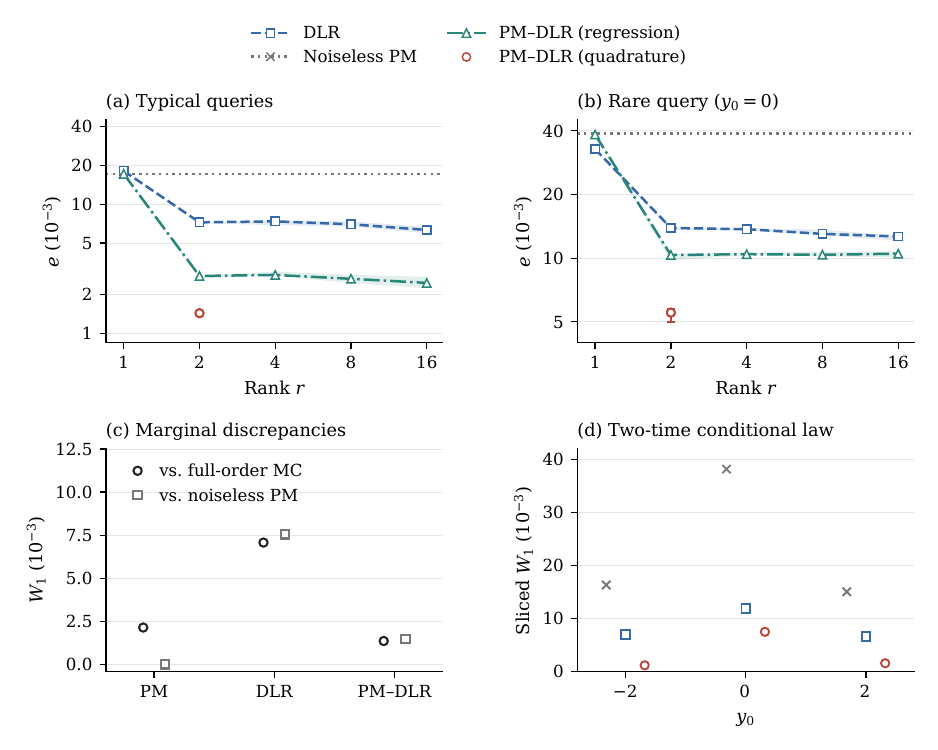}
 \caption{Rank and statistical diagnostics ($N=200$). (a) Conditional error averaged over $y_0=\pm2$ for each ensemble; (b) error at $y_0=0$. Medians and interquartile ranges over six independent 2048-path ensembles with 8192 independent reference paths. Regression centering is used across ranks; quadrature centering is shown at rank two only. (c) Time-averaged marginal discrepancies to full-order MC and noiseless PM (4000 paired paths); (d) sliced $W_1$ discrepancy of the joint conditional law at times $1,5$ (64 directions, 2048 paired paths per state). Paired comparisons use rank two with quadrature centering for PM--DLR; the angular integral defining sliced $W_1$ is approximated using 64 equally spaced directions for every method, from the empirical two-time joint laws of the propagated paths. Horizontal marker displacements separate discrete categories.}
 \label{fig:cubic_rank_diagnostics}
\end{figure}

\paragraph{Rank and statistical diagnostics}
Figure~\ref{fig:cubic_rank_diagnostics} uses identical trained representations at each positive rank. Paired marginal errors to MC are $(2.137,7.069,1.355)\times10^{-3}$ for PM, DLR and PM--DLR; the latter differs from PM by $1.458\times10^{-3}$. Standard and adapted drifts give nearly identical typical-query results (Figure~\ref{fig:cubic_typical}).

\paragraph{Numerical sensitivity}
Doubling the Sobol count with an independent scramble, using 48 Gaussian nodes and 1601 fiber points, or clipping at eight instead of six changes median conditional errors by less than $10^{-5}$ at the five queries. Halving all integration steps and rebuilding calibration changes $e(-2),e(0),e(2)$ from $(1.223,5.526,1.611)$ to $(1.230,5.523,1.640)$ in $10^{-3}$ units; the paired RK4 discrepancy is below $9\times10^{-10}$. Reference half-sample discrepancies are $(0.534,1.025,0.709)\times10^{-3}$. An earlier pointwise-drift test at $N=50$ with $K=3\to4$ reduces the PC marginal error from $2.36\times10^{-3}$ to $3.86\times10^{-4}$ and the full-rank rare-state error from $3.42\times10^{-3}$ to $7.96\times10^{-4}$. These refinement results concern the pointwise drift approximation rather than the branchwise weak approximation used here.

\paragraph{Computational protocol}
With $C_N=0.09A^{(N)}/N-0.1I$, $L=N+7$, $p_j=e^{0.13\mathrm i j}$, and $F_i(v)=\sum_jv_j\overline p_j e^{2\pi\mathrm i ij/L}$, we have
\begin{align*}
 (C_Nv)_i=\frac{0.09}{N}\big[0.48\sum_jv_j+0.42\operatorname{Im}(p_iF_i(v))-(0.48+0.42\sin(2\pi i^2/L))v_i\big]-0.1v_i.
\end{align*}
The zero-padded inverse DFT costs $O(N\log N)$; dense multiplication is faster at tested dimensions. Offline timing includes construction and serialization, excluding startup, parameter screening and reference generation. Online timing includes initialization and propagation, excluding loading and error evaluation. Contraction discrepancies are below $1.2\times10^{-14}$.

\begin{figure}[htbp]
 \centering
 \includegraphics[width=\linewidth]{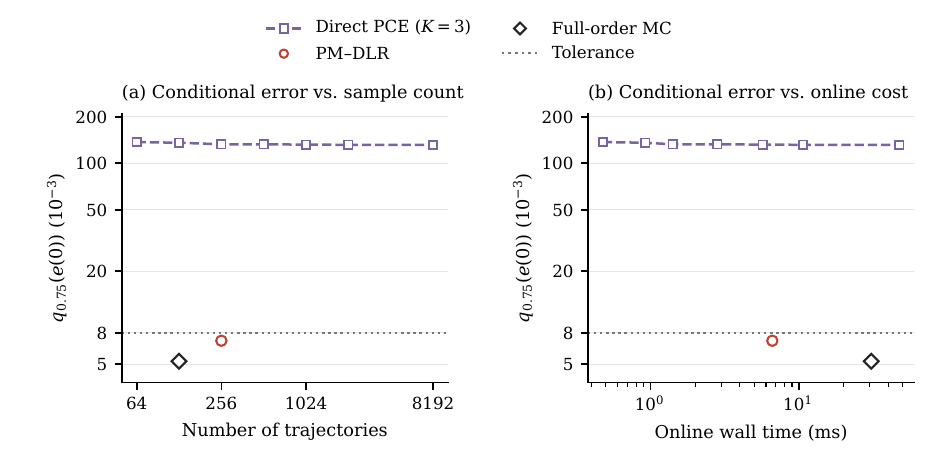}
 \caption{Rare conditional query at $N=200$ and $y_0=0$. Empirical 75th percentile of the time-averaged conditional Wasserstein error versus (a) sample count and (b) median online wall time. Direct PC uses 12 seeds per sample count; MC and PM--DLR use 24 confirmation seeds. The dotted line is the prescribed tolerance $\varepsilon=0.008$. MC uses midpoint step $0.1$. The MC and PM--DLR markers correspond to the configurations selected by the empirical tolerance criterion. Offline costs are excluded here.}
 \label{fig:cubic_efficiency}
\end{figure}

The $N=200$ benchmark is performed on a single logical CPU of an Intel Xeon Platinum 8573C processor, using single-threaded BLAS and precompiled Numba kernels. Offline stage times (s): PCE $4.980$, density $6.917$, weak fits $3.025$, DLR $2.797$, contraction/initialization $0.049$, centering/serialization $2.644$, plus archive overhead. Sample sizes are selected in preliminary experiments and assessed using 24 independently seeded repetitions, with larger sample sizes considered when the empirical tolerance criterion is not met. At $y_0=-2,0,2$, MC counts are $(256,128,256)$ and PM--DLR counts 256; successes are $(24,22,23)$ for MC (step $0.1$) and $(23,21,21)$ for PM--DLR (step $0.05$). Equal-step speedups are $(17.2,9.1,17.0)$. Direct PC uses the same $K=3$ coefficients and conditional initial law, with 12 seeds per count. At 8192 paths its median errors are $(4.233,130.897,3.539)\times10^{-3}$; no tested count meets the percentile criterion (Figure~\ref{fig:cubic_efficiency}).

\paragraph{Extended scaling}
The scaling experiments are performed on a separate AMD EPYC 9V74 processor with a computational allocation equivalent to four CPUs. Disk-backed RK4 knots and not-a-knot spline slopes avoid storing interpolated histories of all $2N(2N+1)$ coefficients; small-dimensional interpolation agrees to $4.5\times10^{-16}$. Three interleaved online repetitions use 512 paths and midpoint step $0.05$. Accuracy uses six independent reduced ensembles; reference half-sample discrepancies at $N=500,1000$ are $1.1$--$4.6\times10^{-3}$. Timings across hosts are not combined.

We initially use the sample sizes selected at $N=200$, with eight independent repetitions per configuration. At $N=1000$ and $y_0=-2$, the reduced sample size is increased from 256 to 512 to meet the empirical tolerance criterion. Both methods are then assessed using twelve independently seeded repetitions (Table~\ref{tab:cubic_extended_matched}). The reported sample sizes are selected from the tested configurations according to their empirical 75th-percentile errors. Break-even counts include the complete offline cost and assume distinct comparable queries without path reuse.
\begin{table}[htbp]
 \centering
 \caption{Matched-tolerance comparisons at $N=500$ and $N=1000$. Errors in $10^{-3}$ units; $n_M,n_P$ denote sample counts. MC uses step $0.1$; PM--DLR uses step $0.05$.}
 \label{tab:cubic_extended_matched}
 \small
 \begin{tabular}{rrrrrrrrr}\hline
 $N$ & $y_0$ & $n_M$ & $n_P$ & tolerance & MC $q_{.75}$ & PM--DLR $q_{.75}$ & speedup & $Q_*$\\\hline
 500&-2&256&256&3&2.702&2.595&33.9&190\\
 500&0&128&256&8&6.854&6.503&16.1&359\\
 500&2&256&256&3&2.581&2.553&30.2&218\\
 1000&-2&256&512&3&1.821&2.306&54.4&245\\
 1000&0&128&256&8&5.065&6.865&40.6&482\\
 1000&2&256&256&3&1.955&2.347&87.3&216\\\hline
 \end{tabular}
\end{table}

\subsubsection{Covariance stress test}\label{app:cubic_stress}
\paragraph{Initial distribution and exact drift bias.}
In the construction of Appendix~\ref{app:bimodal-parameters}, replace $s$ by $\tilde s=(s_1,2s_2,\ldots,2s_{N-1})^\top$ (using one-based indices for the conditional bath vector) and set
\begin{align*}
 \tilde L_\perp\tilde L_\perp^\top=0.95\operatorname{diag}(\tilde s^2)+0.05\tilde s\tilde s^\top.
\end{align*}
All other initial-law parameters remain unchanged. We selected this covariance from eleven variants at $N=50$ and held it fixed for independent experiments at $N=200$. We use the same localized weak approximation ($K=3$, $p=3$) and quadrature centering at rank $r=2$.

\begin{figure}[htbp]
 \centering
 \includegraphics[width=\linewidth]{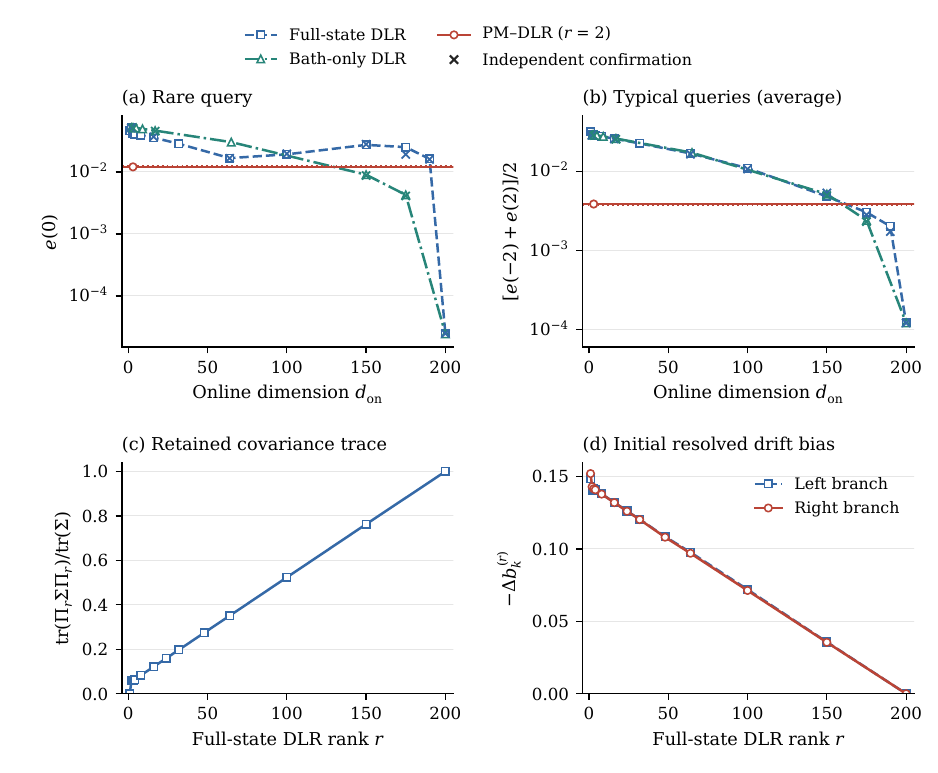}
 \caption{Covariance stress test ($N=200$). (a,b) Rare and averaged typical conditional errors versus online dimension $d_{\mathrm{on}}$ for full-state and bath-only DLR, with rank-two PM--DLR ($d_{\mathrm{on}}=3$) as a reference. Connected markers and solid horizontal lines correspond to test A; crosses and dotted horizontal lines correspond to test B. (c,d) Retained within-component covariance trace and negative branchwise initial mean drift bias for the full-state DLR training subspaces of test A.}
 \label{fig:cubic_stress_rank}
\end{figure}

Let $\Pi_r=U_0U_0^\top$ and $m$ be the training mean. Within Gaussian component $k$, the initial projected state has mean $m_k^{(r)}=m+\Pi_r(m_k-m)$ and covariance $\Sigma^{(r)}=\Pi_r\Sigma\Pi_r$. Because $e_1$ belongs to the initial subspace, the exact difference of the initial expected resolved velocities is
\begin{align*}
 \Delta b_k^{(r)}&=\frac{0.09}{N}\sum_{j\ne1}A_{1j}^{(N)}\Big[(m_{k,j}^{(r)})^3-m_{k,j}^3
 +3(m_{k,j}^{(r)}-m_{k,j})\Sigma_{jj}\\
 &\hspace{44mm}+3m_{k,j}^{(r)}(\Sigma_{jj}^{(r)}-\Sigma_{jj})\Big].
\end{align*}
The final term accounts for covariance loss and exceeds $99\%$ of the initial bias magnitude at rank sixteen in both branches (Figure~\ref{fig:cubic_stress_rank}).

\begin{figure}[htbp]
 \centering
 \includegraphics[width=\linewidth]{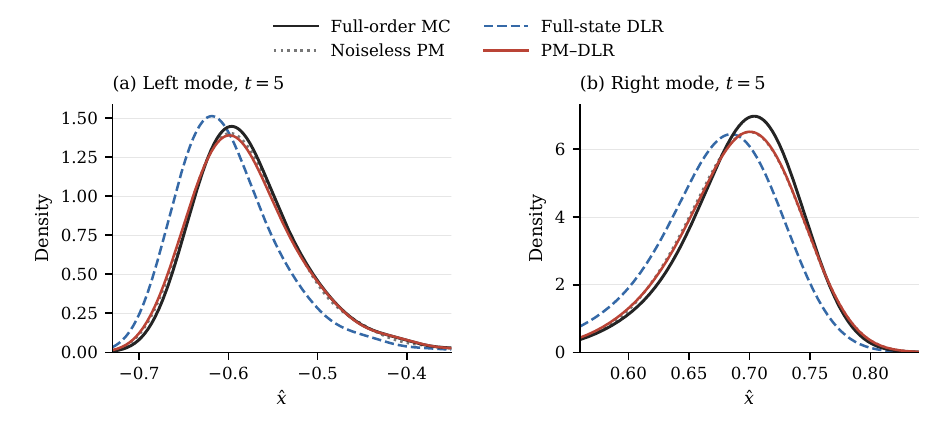}
 \caption{Terminal marginal density at $t=5$ for the covariance stress test ($N=200$, $r=2$). Zooms of the left and right modes in Figure~\ref{fig:cubic_stress_marginals}(b). All methods use the same Gaussian kernel bandwidth $0.025$ and 4096 paired held-out paths; the densities are not renormalized within the displayed intervals.}
 \label{fig:cubic_density_t5_zoom}
\end{figure}

\paragraph{Terminal marginal density}
On the separate 4096-path density ensemble, terminal $W_1$ errors to MC are $(20.201,3.523,3.574)\times10^{-3}$ for DLR, PM and PM--DLR; the PM--DLR--PM discrepancy is $0.999\times10^{-3}$. Distances use unsmoothed empirical laws. Figure~\ref{fig:cubic_density_t5_zoom} magnifies the original density estimates.

\begin{figure}[htbp]
 \centering
 \includegraphics[width=\linewidth]{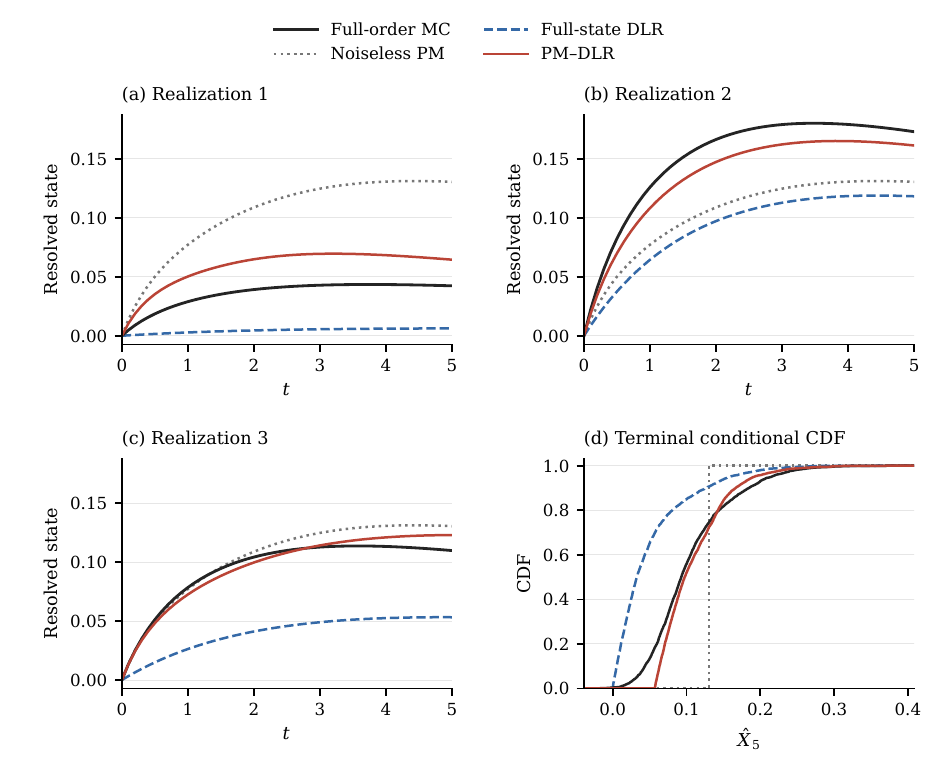}
 \caption{Covariance stress test ($N=200$), conditioned on $\hat X_0=0$. (a)--(c) First three paired held-out realizations, one per panel, selected by index; all methods share the same initial realization within each panel, and identical axes are used. (d) Terminal conditional CDF based on all 4096 held-out realizations. Both full-state DLR representations have rank two.}
 \label{fig:cubic_stress_paths}
\end{figure}

\paragraph{Rank and conditional validation}
Full-state DLR includes $e_1$ and the leading $r-1$ empirical bath POD modes. Tests A/B use 3000 training paths (seeds 101/202) and 1024/2048 paired held-out paths per query (seeds 40121/50121), respectively. High ranks use direct vector-field evaluation, not contraction; the full-rank endpoint is equivalent full-order midpoint (step $0.05$). For training sensitivity, rank-two seeds 101, 202, 303, 404 share held-out seed 40121 with separate centering calibration. Median marginal errors are $0.00336$ (PM--DLR) and $0.02857$ (DLR); test B gives $0.00309$ and $0.02810$. The separate 4096-path test (seed 18820) supplies Figures~\ref{fig:cubic_stress_paths} and~\ref{fig:cubic_stress_conditional}. DLR better captures the rare-state standard deviation, but underestimates its mean.
\paragraph{Bath-only DLR control}
Bath-only DLR evolves $\dot Y_t=b_1(Y_t,R_t^\perp)$ and $R_t^\perp=m_t^\perp+U_t^\perp z_t$ by the coupled DO equations with $F_t=b^\perp(Y_t,R_t^\perp)$, without PM or centering. The initial basis consists of the leading $r$ empirical bath POD modes obtained from the same $3000$ unconditional training trajectories. The resulting initial reconstruction coincides with that of full-state DLR at rank $r+1$, up to an orthogonal change of latent coordinates. The DLR equations are integrated using the explicit midpoint method with step $0.05$ and QR retraction with the corresponding coordinate transformations. The trained mean and basis are reused for the independent conditional queries. Table~\ref{tab:cubic_bath_dlr} shares the full-state test ensembles and RK4 references.

\begin{table}[htbp]
 \centering
 \caption{Bath-only DO-DLR comparison in the covariance stress test ($N=200$). Time-averaged $W_1$ errors in units of $10^{-3}$ for test A ($1024$ paired held-out paths per initial state). The last row corresponds to full-state PM--DLR at rank two. The online state dimension is denoted by $d_{\mathrm{on}}$.}
 \label{tab:cubic_bath_dlr}
 \small
 \begin{tabular}{lrrrrr}\hline
 Method (rank) & $d_{\mathrm{on}}$ & marginal & $e(-2)$ & $e(0)$ & $e(2)$\\\hline
Bath DLR (1) & 2 & 28.611 & 29.939 & 51.743 & 27.630\\
Bath DLR (2) & 3 & 28.403 & 30.389 & 51.780 & 27.249\\
Bath DLR (4) & 5 & 27.964 & 29.972 & 50.996 & 26.829\\
Bath DLR (8) & 9 & 27.118 & 29.037 & 49.360 & 26.008\\
Bath DLR (16) & 17 & 25.383 & 27.305 & 46.256 & 24.403\\
Bath DLR (64) & 65 & 16.597 & 18.311 & 30.183 & 15.957\\
Bath DLR (149) & 150 & 4.881 & 5.609 & 9.001 & 4.658\\
Bath DLR (174) & 175 & 2.233 & 2.650 & 4.250 & 2.141\\
Bath DLR (199) & 200 & 0.120 & 0.157 & 0.024 & 0.084\\
PM--DLR (2) & 3 & 3.362 & 3.570 & 12.048 & 4.124\\\hline
 \end{tabular}
\end{table}
Test B gives marginal errors $(27.894,24.981,4.871,2.231)\times10^{-3}$ for bath ranks $(2,16,149,174)$, versus $3.085\times10^{-3}$ for PM--DLR. At bath rank two, $e(0)=0.05092$ versus $0.01253$. In both tests bath rank 149 improves $e(0)$ but not marginal accuracy relative to PM--DLR. Full bath rank 199 agrees with direct midpoint to $6.0\times10^{-14}$ in the terminal full state and $1.7\times10^{-15}$ along resolved paths. Halving the step at bath rank two changes marginal/rare errors from $(0.028403,0.051780)$ to $(0.028459,0.051778)$. These are accuracy tests, not timing comparisons.

\paragraph{High-rank conditional error}
In test A, increasing rank 64 to 150 reduces time-averaged conditional full-state RMSE per coordinate from $0.476$ to $0.296$ while increasing $e(0)$ from $0.01667$ to $0.02726$. With half the midpoint step the latter errors are $0.01667$ and $0.02727$; rank 190 remains at $0.01615$. Latent covariances stay positive definite with condition numbers below $1.34\times10^3$. The resolved initial coordinate is exact to roundoff, and actual rank-200 DO integration agrees with direct midpoint to $5.6\times10^{-14}$ in the terminal full state.

For $D_t^{(r)}=\mathbb E[\hat R_t^{(r)}-\hat X_t\mid\hat X_0=0]$, the continuous DO equations give
\begin{align*}
\dot D_t^{(r)}={}&\mathbb E[b_1(R_t^{(r)})-b_1(X_t)\mid\hat X_0=0]\\
&+\mathbb E[\dot R_{1,t}^{(r)}-b_1(R_t^{(r)})\mid\hat X_0=0].
\end{align*}
The second term uses $\dot R_t=\dot m_t+U_t\dot z_t+\dot U_tz_t$. Integrating both empirical velocity defects on the output grid (step $0.1$) gives $(-0.0421,0.0526)$ at rank 64 and $(-0.0249,0.0755)$ at rank 150, with terminal mean biases $0.0107$ and $0.0506$. Improved force reconstruction is offset by a larger positive tangent-projection contribution. The observed increase in conditional mean bias is thus associated with the loss of cancellation between the two contributions.

\paragraph{Numerical refinement}
Halving the PC, DLR and surrogate steps and rebuilding calibration changes the RK4 reference by less than $9\times10^{-9}$ in time-averaged $W_1$. PM--DLR marginal and conditional errors change from $(3.362,3.570,12.048,4.124)$ to $(3.346,3.505,12.050,4.157)$ in $10^{-3}$ units. We also consider enriched polynomial bases obtained by adding the mixed quadratic modes $\xi_i\xi_j$, $1\leq i<j\leq b$, to $\Lambda_3$, with $b=8,16$, corresponding to $28$ and $120$ additional modes, respectively. The cubic Galerkin terms and weak moments use Gaussian identities checked by tensor Gauss--Hermite quadrature in dimension three; the PC map remains quadratic. The enrichment does not systematically improve conditional accuracy at $N=50,200$ (Table~\ref{tab:cubic_stress_refinement}). We therefore retain the original hyperbolic-cross basis $\Lambda_3$.
\begin{table}[htbp]
 \centering
 \caption{Sensitivity to mixed quadratic PC modes in the covariance stress test, $N=200$, rank-two PM--DLR. Time-averaged $W_1$ errors in units of $10^{-3}$; paired 1024-path validation, seed 40121.}
 \label{tab:cubic_stress_refinement}
 \small
 \begin{tabular}{lrrrr}\hline
 PC basis & marginal & $e(-2)$ & $e(0)$ & $e(2)$\\\hline
 $\Lambda_3$ &3.362&3.570&12.048&4.124\\
 $\Lambda_3$ plus 28 modes &3.321&3.642&12.680&4.071\\
 $\Lambda_3$ plus 120 modes &3.295&3.697&13.104&4.040\\\hline
 \end{tabular}
\end{table}

\subsection{Reciprocal energy transfer with a rotating bath}
\label{app:rotating-parameters}

\paragraph{Model parameters and reference dynamics}
The bath dimension is $d=49$. For $j=1,\ldots,24$, the $(2j-1,2j)$ block of $B=S-\Omega$ is
\begin{align*}
    B_j&=\begin{pmatrix}-\omega_{2j-1}&-s_j\\s_j&-\omega_{2j}\end{pmatrix},\qquad
    s_j=0.35+\frac{1.4-0.35}{24}(j-1).
\end{align*}
The last coordinate has $B_{49,49}=-\omega_{49}$. The damping rates are $\omega_i=0.08+0.2p_i/48$, with the zero-based permutation
\begin{align*}
(p_i)_{i=1}^{49}=(&13,0,14,38,1,24,12,29,31,40,11,46,16,19,25,15,10,41,39,43,\\
&48,21,36,7,30,22,8,47,9,35,27,5,34,17,32,42,45,23,3,28,4,44,\\
&33,18,6,20,37,26,2).
\end{align*}
The bath covariance has diagonal entries four at coordinates $1,3,5$, and one elsewhere. We choose the initial bath POD directions in decreasing order of variance, with coordinate order resolving ties. For the conventional full-state DLR calculation, let $P_r$ be the orthogonal projector onto these $r-1$ directions. With $G_t=e^{Bt}$, the initial bath vector $w=z_0$ (full order) or $w=P_rz_0$ (DLR) gives the common-factor equations
\begin{align}\label{eq:rotating_factor_system}
    \dot y&=-ay+e^{-2gI}E_t(w),\nonumber\\
    \dot I&=y,\qquad E_t(w)=g\|G_tw\|^2,\quad I_0=0.
\end{align}
We integrate these two equations by RK4 with step $0.025$ and evaluate $G_t$ by block matrix exponentials. The reconstructed state supplies the candidate velocity $H_t^{(r)}=-aR_t+e^{-2gI_t^{(r)}}E_t(P_rz_0)$, where $R_t$ is the resolved component of the autonomous DLR trajectory. An independent RK4 integration of the original vector equations with step $0.005$ on 128 globally initialized trajectories agrees at $T=5$ in the resolved coordinate to a maximum absolute discrepancy of $1.38\times10^{-10}$. The rank-four bath subspace has principal angles of approximately $20.6^\circ$, $21.5^\circ$ and $24.0^\circ$ relative to its initial subspace at $t=1$.

The energy-completion baseline integrates~\eqref{eq:rotating_factor_system} with the coefficient
\begin{align*}
    E_t^{\mathrm{comp}}(z_0)=E_t(P_rz_0)+g\operatorname{tr}\bigl(G_t(I-P_r)\Sigma(I-P_r)G_t^\top\bigr).
\end{align*}
This approximation accounts for the missing initial quadratic contribution through its expectation, while the subsequent evolution of the bath force also depends on the nonlinear trajectory feedback.

\paragraph{Probability-flow approximation}
Let $k\in\{L,R\}$ denote the initial mixture component, and let $u\sim\mathcal N(0,1)$ and $\eta\sim\mathcal N(0,I_{49})$ be independent. The initial map is $y_0=\mu_k+0.6u$, $z_0=\Sigma^{1/2}\eta$, where $(\mu_L,\mu_R)=(-1.5,1.5)$ and $(\pi_L,\pi_R)=(0.2,0.8)$. We use orthonormal Hermite Galerkin expansions on the hyperbolic-cross index set
\begin{align*}
    \Lambda_K=\{\alpha\in\mathbb N_0^{50}:\prod_i(\alpha_i+1)\leq K\}.
\end{align*}
The full index sets have $101$ and $1376$ modes for $K=3$ and $4$, respectively. The calculation exploits the sign symmetry within each bath block: at $K=4$ the resolved expansion is a sum of a quadratic polynomial in $u$ and quadratic forms in the individual Gaussian bath blocks. Each two-dimensional bath block has an expansion in its two Gaussian inputs, their products with $u$, and their univariate third Hermite polynomials. Coefficients that vanish by symmetry are omitted; the final scalar block is handled by zero padding. At $K=3$ the mixed quadratic and cubic terms are omitted. The Galerkin products are evaluated using five-point tensor Gauss--Hermite quadrature on the local triples $(u,\eta_{2j-1},\eta_{2j})$ and the coefficient equations are integrated with an adaptive explicit RK solver (relative tolerance $2\times10^{-9}$, absolute tolerance $2\times10^{-11}$). The resulting Galerkin energy derivative satisfies the projected form of~\eqref{eq:rotating_energy} to machine precision.

\paragraph{Projected drift}
Write $(y_t^{k,\mathrm{PC}},z_t^{k,\mathrm{PC}})$ for the branchwise PC map. To estimate the conditional mean of the microscopic velocity, we define the Gaussian Fourier transforms
\begin{align*}
    \widehat\rho_t(\xi)&=\sum_k\pi_k\mathbb E[e^{-\mathrm i\xi y_t^{k,\mathrm{PC}}}],\\
    \widehat n_t(\xi)&=\sum_k\pi_k\mathbb E[g\|z_t^{k,\mathrm{PC}}\|^2e^{-\mathrm i\xi y_t^{k,\mathrm{PC}}}].
\end{align*}
For the present quadratic resolved PC map, these transforms are evaluated analytically from Gaussian quadratic-form integrals and polynomial moments. Inverse FFT on $4096$ points in $[-12,12)$ gives approximations of the density $\rho_t$ and weighted density $n_t$, yielding $\widetilde M_t(y)=-ay+n_t(y)/\rho_t(y)$. We interpolate the ratio using points with $\rho_t(y)>\max(10^{-10}\max\rho_t,10^{-13})$ and use constant extrapolation of the force ratio beyond the accepted points. The table is evaluated at time intervals of $0.025$ and linearly interpolated in the resolved variable. This estimates the microscopic velocity under the PC law, not the conditional velocity of the Galerkin trajectories themselves; the two need not agree at finite truncation.

As an independent check, we also evaluate the conditional force at selected points by preintegration~\cite{gilbert2023preintegration}. For fixed $\eta$, the equation $y_t^{k,\mathrm{PC}}(u,\eta)=y$ is at most quadratic even for $K=4$ in this particular system. Each regular root contributes with weight $\varphi(u)/|\partial_u y_t^{k,\mathrm{PC}}(u,\eta)|$, where $\varphi$ is the standard normal density; the two branch contributions are combined before taking the ratio. Two scrambled Sobol sequences of $2^{16}$ bath nodes are used, with a root cutoff $|u|<15$ and an absolute Jacobian threshold of $10^{-12}$. At the tested points with estimated density exceeding $0.01$, the largest discrepancy of the conditional force from the Fourier estimate is $5.42\times10^{-4}$. The agreement deteriorates in the tails.

\paragraph{Regression centering and validation}
The main study uses $K=4$, step $h=0.05$ for explicit midpoint integration of the PM and PM--DLR equations, and ranks $4,8,16,32,50$. A separately initialized calibration ensemble of $K_C=24000$ samples uses the initial resolved importance density $q_0=0.65p_0+0.35\mathcal U[-3.5,3.5]$, where $p_0$ is the physical resolved mixture density. The weights $p_0/q_0$ are carried along the trajectories, and the bath inputs are independent physical Gaussian samples. At each midpoint stage we estimate the conditional mean of $H_t^{(r)}+a\hat Y_t^{(r)}$ by weighted averaging in $240$ equal-count bins, followed by PCHIP interpolation with constant extrapolation. The resolved velocity is then $\widetilde M_t(\hat Y_t^{(r)})+H_t^{(r)}+a\hat Y_t^{(r)}$ minus this estimate. This is equivalent to conditional centering at the population level; the numerical approximation acts on the displayed residual. The same global maps are used for every conditional query without refitting.

The paired held-out ensemble contains $8000$ globally initialized trajectories (random seed $203$) and $3000$ trajectories for each initial resolved value $-1.5,0,1.5$ (seeds $301,302,303$). All methods use the same microscopic initial states. The main rank sweep uses calibration seed $103$, with repetitions at ranks four and sixteen for seeds $104$ and $105$. The time-averaged Wasserstein discrepancies are arithmetic means over the $101$ stored time levels, including initialization. Joint-law discrepancies at times $1$ and $5$ are estimated by sliced $W_1$ using $64$ equally spaced directions on the half circle. The ranges across calibrations are not confidence intervals.

\paragraph{Finite-volume centering and consistency checks}
To examine the full-rank error separately from the DLR truncation, we use a structured quadrature of the initial law instead of binned regression. For a fixed initial bath input $\eta$, let $Y_t(u,\eta)$ be the surrogate trajectory with physical initial resolved coordinate $u$, and $A_t(u,\eta)=H_t^{(r)}(u,\eta)+aY_t(u,\eta)$. For a resolved cell $C$, the conditional average is
\begin{align}\label{eq:rotating_fiber_centering}
    \mathbb E[A_t\mid Y_t\in C]=
    \frac{\int\int_{\{u:Y_t(u,\eta)\in C\}} A_t(u,\eta)p_0(u)\,du\,d\gamma_{49}(\eta)}{\int\int_{\{u:Y_t(u,\eta)\in C\}}p_0(u)\,du\,d\gamma_{49}(\eta)}.
\end{align}
The numerical approximation uses $1024$ scrambled Sobol Gaussian bath configurations, each with $241$ uniformly spaced initial resolved values in $[-5.7,5.7]$, and $481$ cell centers in $[-5.8,6.2]$. Piecewise linear interpolation along each initial resolved fiber identifies all segment preimages of a cell; Gaussian mixture mass and first moments are integrated analytically on these segments. Segments with resolved displacement below $10^{-14}$ are omitted. We interpolate the conditional averages linearly between cells with mass exceeding $10^{-10}$ and use constant extrapolation outside them. Calibration is performed at both midpoint stages.

\begin{figure}[htbp]
    \centering
    \includegraphics[width=\linewidth]{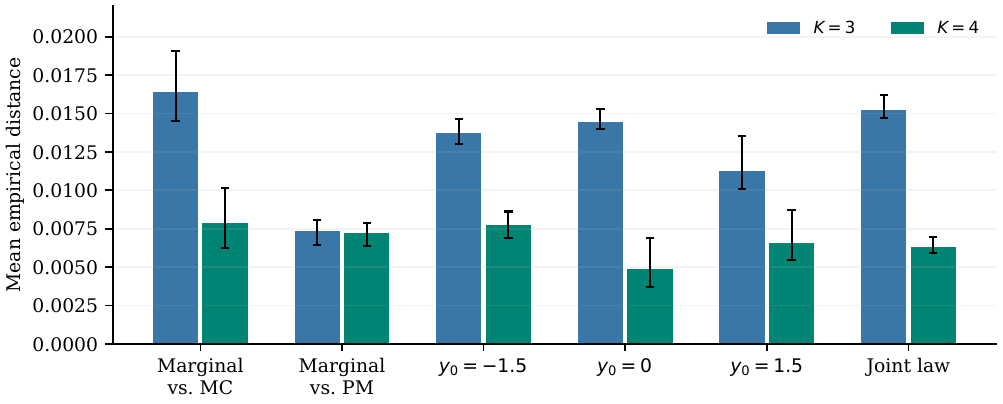}
    \caption{Full-rank consistency study of PC truncation at fixed finite-volume centering resolution. Marginal errors are measured relative to full-order MC and noiseless PM; the three conditional errors and the joint two-time error are measured relative to full-order MC. Bars indicate means over three matched Sobol scrambles and error bars span the observed ranges.}
    \label{fig:rotating_refinement}
\end{figure}

Figure~\ref{fig:rotating_refinement} shows a matched comparison of the two PC resolutions at full rank, for three Sobol scrambles (seeds $104$--$106$) and otherwise identical finite-volume calibration parameters. Refining $K$ from three to four decreases the mean marginal discrepancy from full-order MC from $1.64\times10^{-2}$ to $7.86\times10^{-3}$, and the conditional discrepancy given $y_0=0$ from $1.44\times10^{-2}$ to $4.88\times10^{-3}$. The discrepancy from noiseless PM changes much less, emphasizing the distinction between approximation of the physical probability flow and numerical compatibility with the prescribed drift.

For $K=4$ and calibration seed $104$, halving $h$ from $0.05$ to $0.025$ at ranks four and fifty, with the original drift archive linearly interpolated in time, changes the marginal and joint conditional errors by less than $1\%$ at the common stored times. Doubling the number of Sobol bath nodes at full rank instead changes the time-averaged marginal discrepancy from noiseless PM from $7.37\times10^{-3}$ to $6.42\times10^{-3}$, while the discrepancy from full-order MC increases slightly from $7.17\times10^{-3}$ to $7.49\times10^{-3}$. These results illustrate the sensitivity of the numerical solution to time discretization and centering quadrature. The finite-volume calibration requires a greater computational effort than regression.

\subsection{Summary of numerical parameters and equilibrium benchmarks}
Table~\ref{tab:pm_dlr_parameters} summarizes the cubic and tagged-particle Hamiltonian configurations. The rotating-bath parameters are given in Appendix~\ref{app:rotating-parameters}. The Kac--Zwanzig and Lennard--Jones systems are initialized from Gibbs distributions, with reduced bath coordinates sampled on their respective initial reduced manifolds as described in Appendix~\ref{app:Gibbs}.

\begin{table}[t]
\centering
\small
\setlength{\tabcolsep}{4pt}
\begin{tabular}{@{}p{.29\linewidth}p{.19\linewidth}p{.22\linewidth}p{.22\linewidth}@{}}
\hline
Parameter & Cubic system & Kac--Zwanzig & Lennard--Jones \\
\hline
Full-state dimension $N$ & $200$ & $200$ & $40$ \\
Resolved dimension $m$ & $1$ & $2$ & $4$ \\
DLR dimension $d_{\mathrm{DLR}}$ & $200$ & $198$ & $36$ \\
Initial law & Gaussian mixture & Gibbs, $\beta=1$ & Gibbs, $\beta=1$ \\
DLR initial basis & $e_1$ + bath POD & paired Krylov & paired POD \\
Final time $T$ & $5$ & $6$ & $2$ \\
Time step $\Delta t$ & $0.05$ & $0.004$ & $0.005$ \\
DLR substeps per $\Delta t$ & $1$ & $1$ & $1$ \\
DLR training ensemble $K_D$ & $3\,000$ & $600$ & $4\,000$ \\
Calibration ensemble $K_C$ & $12\,000$ (regression) & $12\,000$ & $64\,000$ \\
Conditional paths per initial state & $2\,048$ & $1\,200$ & $6\,000$ \\
Reference paths per initial state & $8\,192$ & $1\,200$ & $12\,000$ \\
Reduced Gibbs sampling & --- & rejection & see App.~\ref{app:lj-compact} \\
Centering representation & Regression / quadrature & polynomial ($16$ coefficients) & equivariant ($45+33$ coefficients) \\
\hline
\end{tabular}
\caption{Numerical parameters for the cubic and tagged-particle Hamiltonian benchmarks. The cubic system uses full-state DLR; the Hamiltonian benchmarks listed use bath-only DLR. For the cubic system, the conditional and reference sample sizes refer to each replicate of Figure~\ref{fig:cubic_conditional}. The rank-two quadrature calibration uses $24$ Gauss--Hermite nodes and $801$ initial resolved nodes per mixture branch and Gauss--Hermite node. Further calibration details and sample sizes for the additional rank and computational scaling experiments are specified in Appendix~\ref{app:bimodal-parameters}. Rotating-bath parameters are specified in Appendix~\ref{app:rotating-parameters}. The Kac--Zwanzig equilibrium ensembles contain $12\,000$ trajectories per method and rank, with separate $1200$-trajectory validation ensembles. The tagged-particle LJ equilibrium reference and model ensembles each comprise two separately sampled batches of $12\,000$ trajectories. The separate full-state stress parameters are given in Appendix~\ref{app:lj-compact}.}
\label{tab:pm_dlr_parameters}
\end{table}

\subsection{Kac--Zwanzig implementation and additional diagnostics}\label{app:kz-implementation}

\paragraph{Initial subspace and Gibbs sampling}
Let $K_y=\operatorname{diag}(\omega_j^2)+\varepsilon\kappa_2 L$, where $L$ is the graph Laplacian of the bath chain, and define $K_B=\operatorname{diag}(K_y,I_{n_b})$. The bath Hamiltonian in the shifted coordinates $B=(y,v)$ can be written as
\begin{align}
    H_B(B)=\frac12 B^\top K_B B+R(B),\qquad R(B)=\frac{\varepsilon\kappa_4}{4}\sum_{j=1}^{n_b-1}(y_{j+1}-y_j)^4.
\end{align}
Since $K_y$ is positive definite and $R(B)\geq0$, the Gibbs distribution restricted to an initial linear manifold $B=U_0z$ can be sampled by rejection sampling. Specifically, we draw
\begin{align}
    z^\star\sim\mathcal N\left(0,(\beta U_0^\top K_BU_0)^{-1}\right)
\end{align}
and accept the sample with probability $\exp[-\beta R(U_0z^\star)]$. The full bath Gibbs distribution is sampled using $U_0=I_{2n_b}$. The initial population mean of the bath vanishes by symmetry. The resolved equilibrium distribution is sampled independently, using numerical inverse-CDF sampling for the position on $[-2.5,2.5]$ with grid spacing $10^{-4}$, and Gaussian sampling for the momentum. For conditional simulations, the resolved initial state is fixed while the same bath Gibbs distribution is used.

For $r=2k<2n_b$, we construct the initial basis as
\begin{align}
    U_0=\begin{bmatrix}
        Q_k&0\\
        0&Q_k
    \end{bmatrix},
\end{align}
where the orthonormal columns of $Q_k$ span the Krylov space
\begin{align}
    \mathcal K_k(K_y,g)=\operatorname{span}\{g,K_yg,\ldots,K_y^{k-1}g\}.
\end{align}
The basis is constructed using two-pass reorthogonalization. This initialization accounts for the bath directions coupled to the resolved particle, rather than selecting directions exclusively according to their equilibrium variance. The basis subsequently evolves according to the DLR factor equations~\eqref{eq:DLR_factor_main}. Both conventional DLR and PM--DLR use the same initial basis and reduced microscopic initial states at each rank. The empirical initial mean is absorbed into the affine mean, with corresponding recentering of the latent coordinates. As discussed in Section~\ref{sec:numerical_DLR}, the Gibbs distribution restricted to the reduced manifold does not generally coincide with the projection of the full Gibbs distribution. The full-order reference trajectories use independently sampled bath configurations with the same initial resolved states.

\paragraph{Time integration}
The full-order trajectories are integrated using velocity Verlet in the shifted coordinates. The DLR factor equations are integrated using Heun's method, followed by QR retraction and corresponding transformation and recentering of the latent coordinates. We regularize the covariance inversion by adding $10^{-9}\operatorname{tr}(C_t)I_r/r$ to the latent covariance matrix. The DLR manifold is trained using $K_D=600$ trajectories. The PM--DLR calibration and online trajectories are subsequently integrated on the archived manifold using the projected Heun scheme, with the conditional-centering correction evaluated at both stages. At full bath rank, $r=198$, the bath projector reduces to the identity and the equations are integrated directly using Heun's method. All simulations use $\Delta t=0.004$, with statistics evaluated at time intervals of $0.1$. For conventional DLR, the mean, basis and latent coordinates evolve separately for the equilibrium ensemble and each conditional ensemble, whereas PM--DLR uses the same globally trained manifold and centering correction for all conditional queries.

\paragraph{Conditional-centering regression}
Since the projected drift is known exactly and the position component of the raw fluctuation vanishes, the conditional-centering correction is obtained by approximating the conditional mean of the bath force $F(y)=g^\top\nabla\Phi(y)$. We introduce the transformed resolved coordinates $\bar q=\tanh(q/1.3)$ and $\bar p=\tanh(p/2)$, and use the feature vector
\begin{align}
    \psi(q,p)=\big(1,q,p,p(p^2-3),\{\bar q^i\bar p^j:i+j\in\{1,3,5\}\}\big).
\end{align}
The regression comprises $16$ scalar coefficients. Except for the constant feature, which accounts for finite-ensemble asymmetry, the features are odd under simultaneous inversion of the resolved variables. At each integration stage, the regression coefficients are obtained by minimizing
\begin{align}
    \frac1{K_C}\sum_{k=1}^{K_C}|F(y_k)-\theta^\top\psi(q_k,p_k)|^2+\lambda\theta^\top P\theta+10^{-12}\|\theta\|^2,
\end{align}
where $P$ is diagonal, with zero entries for the first four features and unit entries for the remaining features. The regularization parameter $\lambda$ is selected from $\{10^{-6},10^{-5},10^{-4},10^{-3}\}$ by minimizing the force prediction error on a separate validation ensemble of $1200$ trajectories. This selection is performed at time intervals of $0.1$, and the selected regularization parameter is retained between these times. The calibration ensemble consists of $K_C=12\,000$ trajectories, independently of the $12\,000$ equilibrium evaluation trajectories and the conditional ensembles.

The inclusion of the raw momentum features is motivated by the weak evolution equations for the kinetic moments. Indeed, for a smooth function $h(p)$, the contribution of the unresolved fluctuation $Z_{p,t}^{(r)}$ to the evolution of its expectation is
\begin{align}
    \mathbb E[h'(p_t)Z_{p,t}^{(r)}].
\end{align}
The features $p$ and $p(p^2-3)$ therefore allow the regression to control the corresponding contributions to the evolution of the second and fourth momentum moments. These contributions vanish in the unregularized population regression limit. In the numerical implementation, finite-sample estimation, regularization and time discretization introduce residual errors.

\paragraph{Distributional and temporal diagnostics}
The marginal $W_1$ discrepancies of position and momentum are evaluated using sorted samples and numerical midpoint quantiles of the corresponding equilibrium distributions. The joint marginal squared MMD is evaluated using the Gaussian-mixture kernel described in Appendix~\ref{app:lj-compact}, with the position scaled by its equilibrium root mean square and the momentum scale equal to one. Here the comparison is performed against the exact product Gibbs distribution, using numerical quadrature on a common grid of spacing $0.04$ in the resolved phase space. The finite-sample diagonal correction is retained in the model self-interaction term. The numerical and reference densities are smoothed with a common Gaussian bandwidth of $0.10$ for visualization, whereas the Wasserstein discrepancies, momentum moments and tail probabilities are evaluated without smoothing.

The conditional-law discrepancies are evaluated using $64$ fixed projection directions in the standardized resolved phase space. The model and reference ensembles are each split into two samples of $600$ trajectories. The squared sliced Wasserstein discrepancies between the crossed half-samples are averaged before taking the square root. The corresponding split-reference discrepancy is used to assess the finite-sample sensitivity of the comparison. The root-mean-square errors of the conditional means are evaluated using the full conditional ensembles of $1200$ trajectories. The shaded regions in the conditional mean figures correspond to nominal pointwise $95\%$ MC standard-error bands.

To assess temporal statistics beyond the conditional laws at individual times, we also consider the joint distribution of the resolved variables at times $0$, $T/2$ and $T$. The corresponding $SW_2$ discrepancy is evaluated in the concatenated resolved phase space using $128$ fixed projection directions and crossed half-samples of $6000$ trajectories.

The first-crossing times of the potential barrier $q=0$ are estimated by linear interpolation within the integration step. In addition to the cumulative distribution functions shown in Figure~\ref{fig:kz_hitting_statistics}, we evaluate the $W_1$ discrepancy between the distributions of the truncated first-crossing times $\tau_{\mathrm{hit}}\wedge T$. Trajectories that do not cross the barrier within the considered time interval therefore contribute at $T$. Table~\ref{tab:kz_hitting} compares the first-crossing time discrepancies obtained with conventional DLR and PM--DLR.

\begin{table}[t]
\centering
\small
\begin{tabular}{c rrrr}
\hline
 & \multicolumn{2}{c}{First initial condition} & \multicolumn{2}{c}{Second initial condition}\\
Rank & DLR & PM--DLR & DLR & PM--DLR\\
\hline
$4$ & 0.867 & 0.613 & 0.797 & 0.715 \\
$8$ & 0.744 & 0.398 & 0.493 & 0.223 \\
$16$ & 0.335 & 0.172 & 0.370 & 0.193 \\
$32$ & 0.095 & 0.051 & 0.167 & 0.189 \\
$64$ & 0.118 & 0.128 & 0.114 & 0.178 \\
$128$ & 0.085 & 0.046 & 0.095 & 0.130 \\
$160$ & 0.046 & 0.021 & 0.139 & 0.121 \\
$192$ & 0.027 & 0.031 & 0.188 & 0.225 \\
$198$ & 0.031 & 0.028 & 0.130 & 0.116 \\
\hline
\end{tabular}
\caption{Kac-Zwanzig system. $W_1$ discrepancies between the approximate and reference distributions of the truncated first-crossing times $\tau_{\mathrm{hit}}\wedge T$, with $T=6$. Each ensemble contains $1200$ trajectories. The corresponding split-reference discrepancies are $0.053$ and $0.185$ for the first and second initial conditions, respectively, using half-samples of $600$ trajectories.}
\label{tab:kz_hitting}
\end{table}

\paragraph{Sensitivity to the calibration ensemble and time discretization}
To investigate the effect of the numerical conditional-centering approximation, we increase the calibration ensemble at rank $4$ from $12\,000$ to $64\,000$ trajectories, while retaining the same DLR manifold, regression space, validation ensemble and evaluation trajectories. The time-averaged joint marginal squared MMD decreases from $1.36\times10^{-5}$ to $5.4\times10^{-6}$, compared with $3.91\times10^{-6}$ for the reference MC ensemble.

\begin{figure}[htbp]
    \centering
    \includegraphics[width=\linewidth]{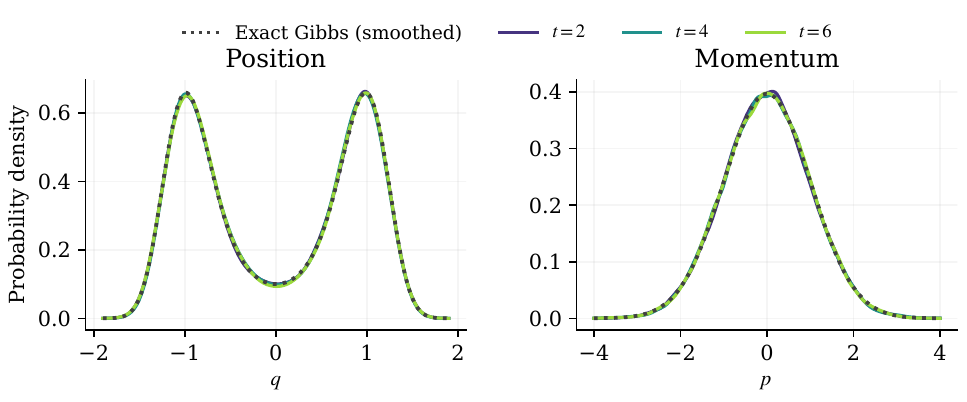}
    \caption{Kac--Zwanzig system. Position and momentum marginal densities for rank-four PM--DLR at $t=2,4,6$, compared with the smoothed Gibbs densities. The centering correction is calibrated using $64\,000$ trajectories, and the densities are estimated from $40\,000$ independent equilibrium evaluation trajectories.}
    \label{fig:kz_highstat_density}
\end{figure}

\begin{figure}[htbp]
    \centering
    \includegraphics[width=\linewidth]{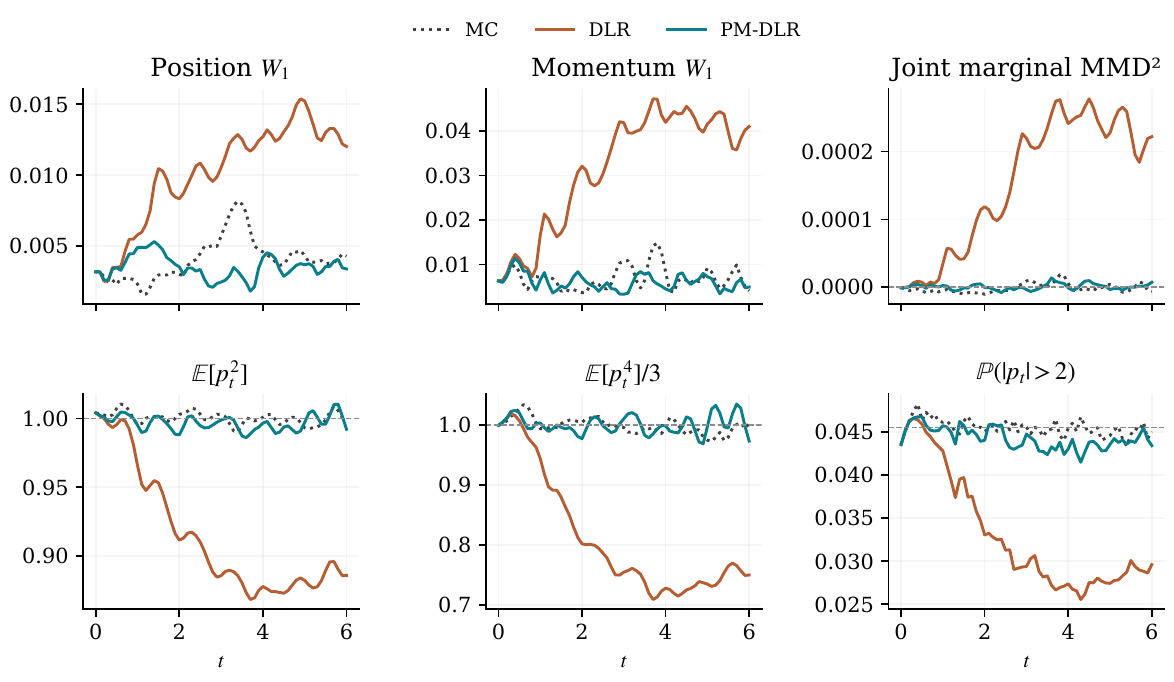}
    \caption{Kac-Zwanzig system. Comparison of the marginal discrepancies and momentum statistics at rank $4$ using $40\,000$ equilibrium evaluation trajectories. The PM--DLR centering correction is computed using $64\,000$ calibration trajectories.}
    \label{fig:kz_highstat_diag}
\end{figure}

Using the resulting centering correction, we additionally generate $40\,000$ equilibrium evaluation trajectories. The time-averaged marginal $W_1$ discrepancies of position and momentum are $0.00351$ and $0.00608$ for PM--DLR, compared with $0.00405$ and $0.00692$ for the reference MC ensemble, and $0.01012$ and $0.03166$ for conventional DLR. The corresponding normalized fourth momentum moments are $1.0005$, $0.9989$ and $0.8110$, respectively, with exact equilibrium value $1$. Figures~\ref{fig:kz_highstat_density} and~\ref{fig:kz_highstat_diag} illustrate the corresponding marginal densities and discrepancies. These results indicate that increasing the calibration ensemble improves the numerical marginal compatibility without changing the DLR rank.

To assess the sensitivity of the marginal discrepancies to time discretization, we refine the time step at rank $8$. We compare simulations using $\Delta t=0.004$ and $\Delta t=0.002$, with $2400$ calibration and evaluation trajectories and identical initial samples. The time-averaged momentum $W_1$ discrepancies obtained with conventional DLR are $0.048514$ and $0.048513$, respectively, while the corresponding discrepancies obtained with PM--DLR are $0.028494$ and $0.028435$. The marginal distortion of conventional DLR therefore persists under this refinement of the time discretization.

\begin{figure}[htbp]
    \centering
    \includegraphics[width=\linewidth]{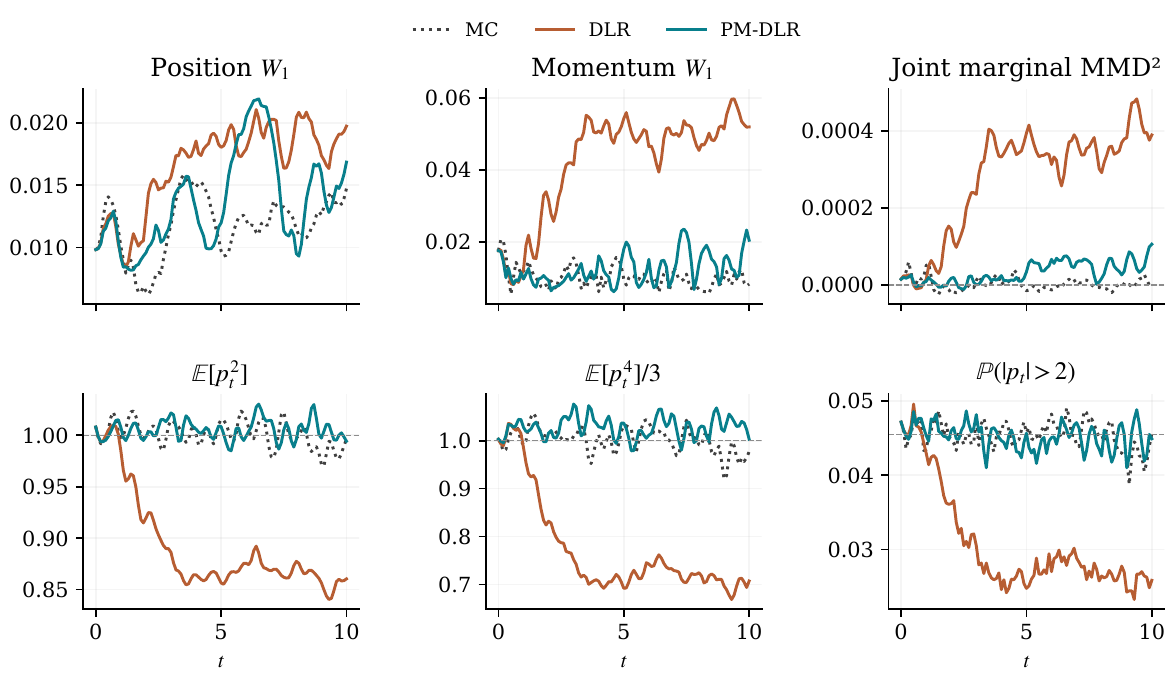}
    \caption{Kac-Zwanzig system. Evolution of the marginal discrepancies and momentum statistics over the extended time interval $[0,10]$ at rank $8$, using $12\,000$ calibration and evaluation trajectories.}
    \label{fig:kz_long}
\end{figure}

Finally, Figure~\ref{fig:kz_long} illustrates the marginal discrepancies when extending the rank-$8$ equilibrium simulations to $T=10$, using $12\,000$ calibration and evaluation trajectories. At final time, the normalized fourth momentum moment is $0.707$ for conventional DLR and $1.003$ for PM--DLR, compared with $0.977$ for the reference MC ensemble. The observed marginal discrepancy of conventional DLR thus persists over the longer time interval.

\begin{figure}[htbp]
    \centering
    \includegraphics[width=\linewidth]{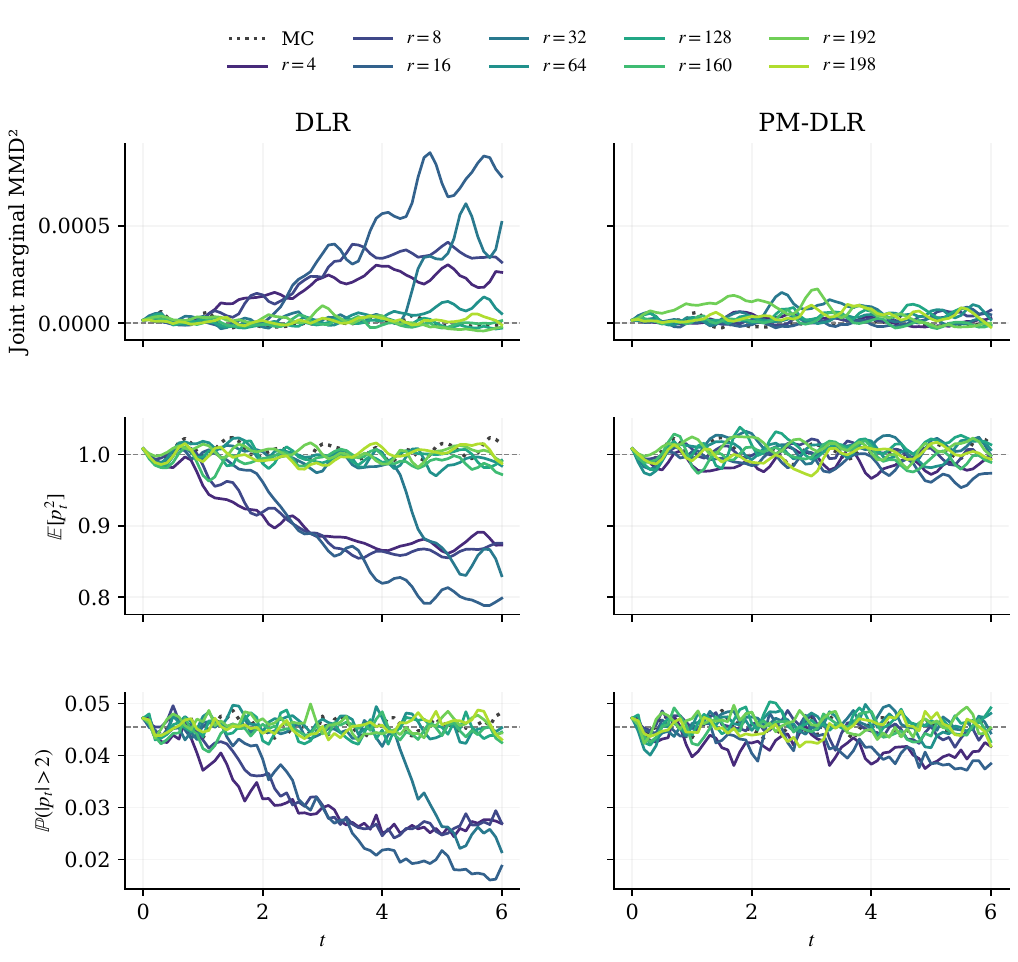}
    \caption{Kac-Zwanzig system. Evolution of the joint marginal squared MMD, the second momentum moment and the probability of $|p|>2$ for different DLR ranks. Left: conventional DLR. Right: PM--DLR. Each curve uses $12\,000$ equilibrium evaluation trajectories.}
    \label{fig:kz_marginal_time}
\end{figure}

\begin{figure}[p]
    \centering
    \includegraphics[width=0.90\linewidth]{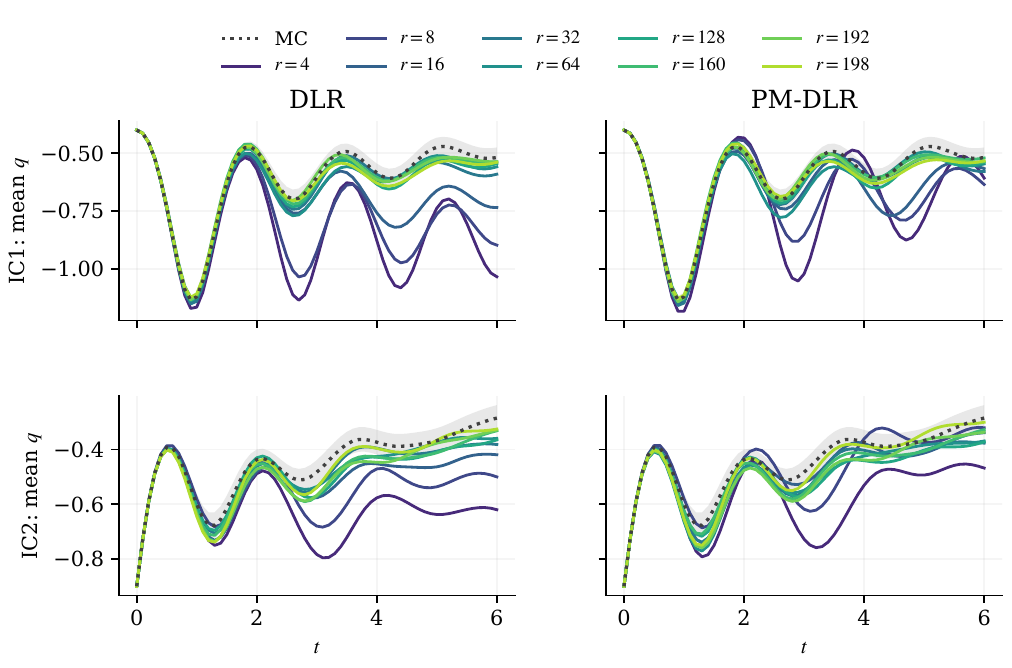}
    \caption{Kac-Zwanzig system. Conditional mean trajectories of the resolved position for two initial resolved states and different DLR ranks. Left: conventional DLR. Right: PM--DLR. The dotted curves and shaded regions indicate the reference MC conditional means and nominal pointwise $95\%$ standard-error bands. Each conditional ensemble contains $1200$ trajectories.}
    \label{fig:kz_conditional_q}
\par\vspace{0.7em}

    \centering
    \includegraphics[width=0.90\linewidth]{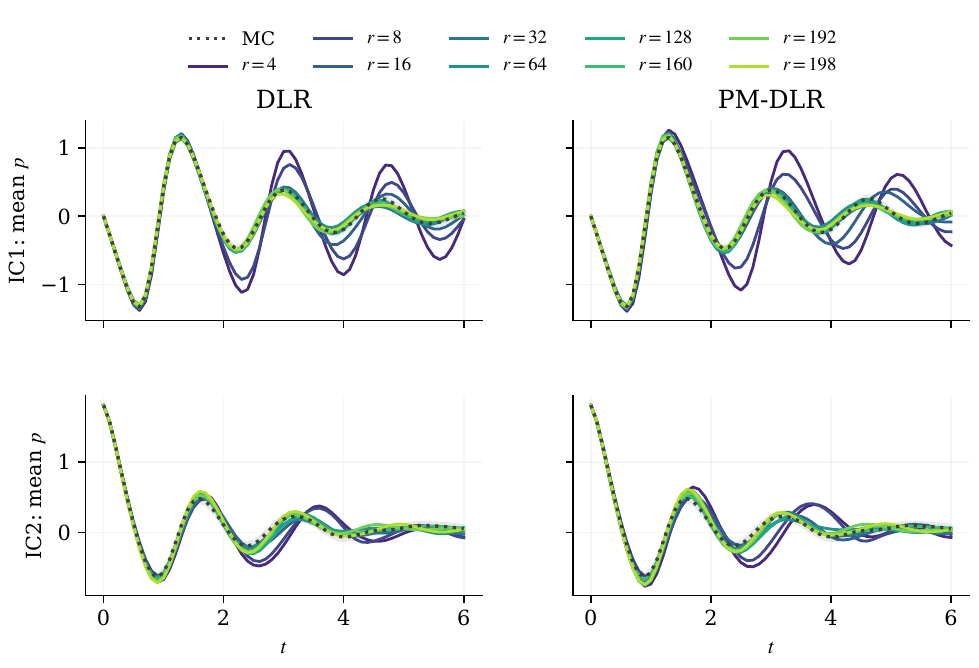}
    \caption{Kac-Zwanzig system. Conditional mean trajectories of the resolved momentum for the same initial conditions and DLR ranks as in Figure~\ref{fig:kz_conditional_q}.}
    \label{fig:kz_conditional_p}
\end{figure}

\begin{figure}[htbp]
    \centering
    \includegraphics[width=\linewidth]{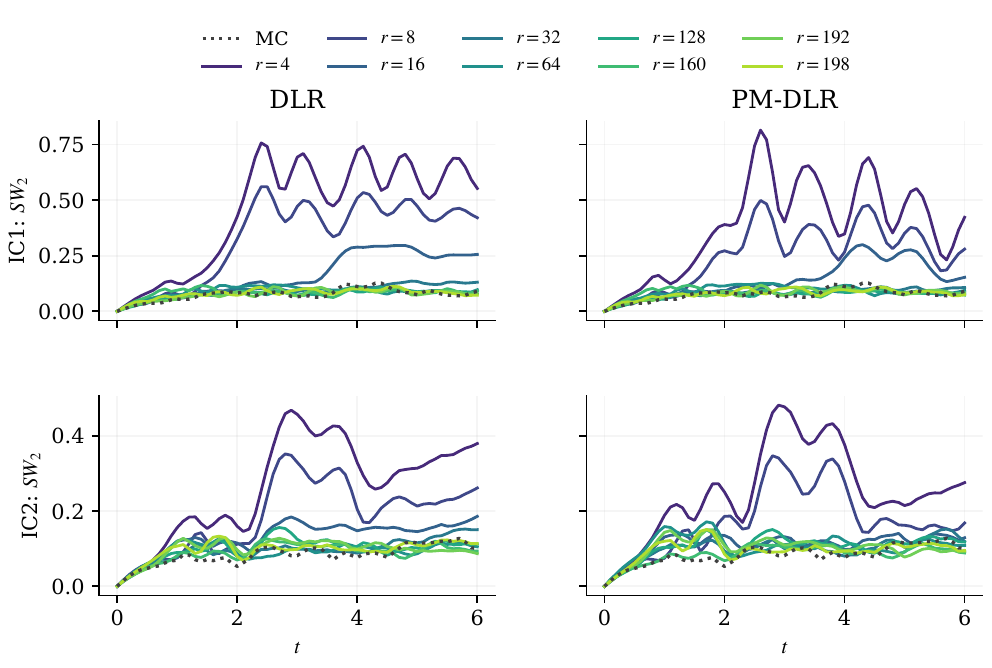}
    \caption{Kac-Zwanzig system. Conditional-law $SW_2$ discrepancy as a function of time for two different initial conditions and different DLR ranks. Left: conventional DLR. Right: PM--DLR. The dotted curves indicate the corresponding split-reference discrepancies.}
    \label{fig:kz_conditional_law}
\end{figure}

\begin{figure}[htbp]
    \centering
    \includegraphics[width=\linewidth]{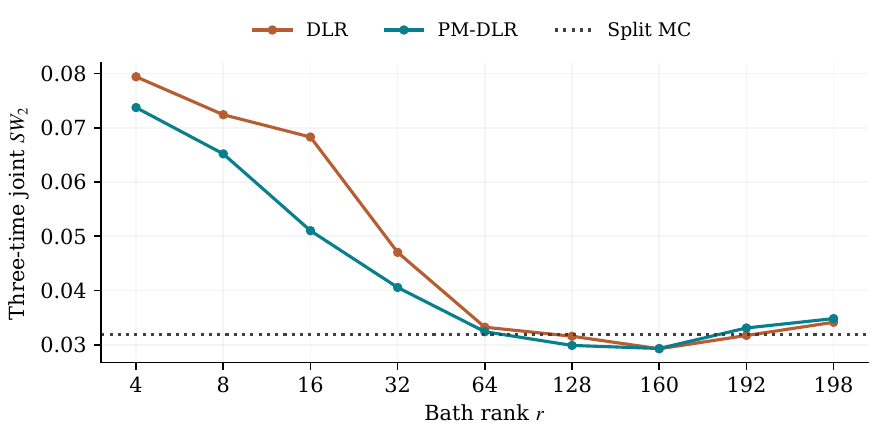}
    \caption{Kac-Zwanzig system. Convergence with DLR rank of the joint distribution of the resolved variables at times $0$, $3$ and $6$, measured by the $SW_2$ discrepancy with respect to the reference MC distribution. The dotted curve indicates the split-reference discrepancy. Each equilibrium ensemble contains $12\,000$ trajectories.}
    \label{fig:kz_joint_rank}
\end{figure}

\FloatBarrier
\subsection{Lennard--Jones implementation and additional diagnostics}\label{app:lj-compact}
\paragraph{Tagged-particle initialization and reference trajectories}
The DLR state has dimension $36$, with paired position and momentum basis $U_0=\operatorname{diag}(W,W)$, where $W\in\mathbb R^{18\times(r/2)}$ has orthonormal columns. We align the nine indistinguishable bath particles in the training position configurations by three iterations of linear assignment to a common template followed by averaging, and construct the position POD basis from these configurations. The corresponding phase-space mean is $(\bar q^\perp,0)$. Each reduced trajectory is assigned an independently sampled, fixed Haar-distributed orthogonal frame in $O(2)$; rotations and reflections act simultaneously on positions and momenta. These transformations exploit the permutation and orthogonal symmetries of the Hamiltonian without modifying the forces. The initial resolved states of the equilibrium ensembles are drawn from the physical Gibbs marginal, not from the marginal of the restricted Hamiltonian.

Write the potential as $\kappa\|q_1\|^2/2+U_{\mathrm{bath}}(q^\perp)+U_{\mathrm{int}}(q_1,q^\perp)$, where $U_{\mathrm{int}}$ contains the pair interactions of the tagged particle. For latent position $a$ and momentum $b$, the restricted conditional Gibbs law at $\beta=1$ factorizes as
\begin{align}
    \pi_r(da\,db\mid q_1,p_1)
    &\propto e^{-U_{\mathrm{int}}(q_1,\bar q^\perp+Wa)}\,\pi_{\mathrm{bath}}^{(r)}(da)\,\mathcal N(0,I_{r/2})(db),\\
    \pi_{\mathrm{bath}}^{(r)}(da)&\propto e^{-U_{\mathrm{bath}}(\bar q^\perp+Wa)}\,da.
\end{align}
We sample the bath-only law using replica-exchange MALA with the interaction strengths $0,0.008,0.025,0.06,0.12,0.22,0.36,0.53,0.72,0.87,1$ and unscaled confinement. For each rank we generate two separately seeded libraries, each consisting of $64$ chains, $2500$ burn-in and $4000$ subsequent steps, retaining every tenth state at interaction strength one ($25\,600$ entries per library). 
The initial latent positions at each replica are drawn from $\mathcal N(-W^\top\bar q^\perp,2I_{r/2})$. The initial MALA proposal step is $h=0.008$ and is adapted independently for each chain and replica during the first $60\%$ of burn-in according to $h\leftarrow\operatorname{clip}(h\exp[0.025(A-0.574)],10^{-4},0.4)$, where $A\in\{0,1\}$ is the acceptance indicator. After each MALA iteration, exchanges between adjacent interaction strengths are attempted using alternating even and odd pairs and the corresponding Metropolis acceptance probabilities.
The conditional position sample is drawn from a weighted subset of $2048$ entries sampled with replacement, using weights proportional to $\exp(-U_{\mathrm{int}})$. If $(\sum_jw_j)^2/\sum_jw_j^2<80$, all entries are used instead. The latent momentum is sampled independently from the standard Gaussian. The quantity $(\sum_jw_j)^2/\sum_jw_j^2$ measures the concentration of the importance weights. The finite-library procedure approximates the conditional Gibbs law restricted to the reduced affine space, which generally differs from the POD push-forward of the full conditional law. Both reduced methods use the same draws. The training and calibration library is separate from the library used for test trajectories.

The physical training, calibration, validation and reference configurations are obtained from parallel MALA chains with $1800$ steps. The initial particle positions are sampled independently from $\mathcal N(0,1.5^2I_2)$, followed by $60$ gradient-descent relaxation steps of size $2\times10^{-4}$, with each particle displacement limited to a norm of $0.06$. The MALA proposal is $q'=q+hF(q)+\sqrt{2h}\,\xi$, with $\xi$ standard Gaussian on the free position coordinates. The initial proposal step is $h=0.002$. During the first $60\%$ of the MALA iterations, the step is adapted according to $h\leftarrow h\exp[0.05(\bar\alpha-0.574)]$, where $\bar\alpha$ is the empirical acceptance fraction across the parallel chains. The step is held fixed thereafter. The additional $12\,000$ equilibrium states and the conditional reference ensembles are separately seeded. Physical momenta are drawn independently from the exact Gaussian, with the tagged state held fixed in the conditional reference sampler. The full-order trajectories are integrated by velocity Verlet. The DLR training and conventional DLR use the Cayley basis update and midpoint-based factor integration; PM--DLR uses Heun integration of the resolved and latent equations on the archived manifold. 
For both the tagged-particle and collective-stress experiments, the regularization parameter in the symplectic basis equation of Appendix~\ref{sec:symplectic} is chosen as
\begin{align*}
\lambda_t=10^{-10}\left(1+\frac{\operatorname{tr}(S_t^0)}{r}\right),
\qquad S_t^0=Z_tZ_t^\top+J_rZ_tZ_t^\top J_r^\top.
\end{align*}
All use $\Delta t=0.005$. The two equilibrium evaluation batches of $12\,000$ paths share a held-out reduced bath library and are pooled only for evaluation; conventional DLR evolves a separate basis for each batch and each conditional query. The actual prescribed states used in the three conditional comparisons are given in Table~\ref{tab:lj-queries}. The maximum bath rank does not imply pathwise equality with the reference when initial microscopic states are sampled separately.

\begin{table}[t]
\centering
\small
\begin{tabular}{c rr rr}
\hline
Query & $q_{1,x}(0)$ & $q_{1,y}(0)$ & $p_{1,x}(0)$ & $p_{1,y}(0)$\\
\hline
$Q_1$ & $2.1244$ & $-0.7436$ & $1.0$ & $-0.5$\\
$Q_2$ & $-1.5845$ & $2.1127$ & $0.9$ & $0.4$\\
$Q_3$ & $1.3908$ & $1.0431$ & $-0.7$ & $1.2$\\
\hline
\end{tabular}
\caption{Initial resolved states in the tagged-particle LJ experiment (positions rounded). Initial radii are the $65$th, $78$th and $45$th percentiles of the training radial distribution, respectively.}
\label{tab:lj-queries}
\end{table}

\paragraph{Projected drift and global calibration}
With $\rho_q$ denoting the tagged-position density, Gibbs integration by parts gives $M_F=\beta^{-1}\nabla\log\rho_q$. Since pair interactions depend only on relative positions, the center of mass $Q_{\rm cm}=n^{-1}\sum_i q_i$ separates from the relative coordinates in the quadratic confinement, and $Q_{\rm cm}\sim\mathcal N(0,(\beta n\kappa)^{-1}I_2)$. The conditional force consequently satisfies
\begin{align}
    M_F(q_1)=-n\kappa\,\mathbb E_{\mu_{eq}}[Q_{\rm cm}\mid q_1].
\end{align}
We estimate the distribution of relative particle radii using all labels of $20\,000$ physical configurations (the $4000$ training and original $16\,000$ calibration configurations). For a relative radius $s$ and $\alpha=\beta n\kappa$, the radial density of the tagged position after integrating the Gaussian center of mass is
\begin{align}
    d(\rho)=\alpha\rho\,\mathbb E_s[e^{-\alpha(\rho^2+s^2)/2} I_0(\alpha\rho s)],
\end{align}
where $I_0$ is the modified Bessel function. The force is obtained by differentiating $\beta^{-1}\log(d(\rho)/\rho)$ with respect to $\rho$; the resulting radial force is tabulated on a $501$-point grid over $[0,9]$ and interpolated by a cubic spline (the radial argument is clipped at the upper grid boundary). This analytic Gaussian integration reduces the sampling error associated with direct force regression.

The original $16\,000$ calibration states are augmented by $48\,000$ additional resolved states drawn from the same empirical equilibrium relative-radius mixture: a sampled relative radius, an independent uniform direction, an independent Gaussian center of mass with covariance $I_2/5$, and a standard Gaussian momentum. The corresponding reduced bath coordinates are sampled by the restricted-Gibbs procedure. The resulting calibration ensemble contains $64\,000$ trajectories. An independent ensemble of $4000$ trajectories is used exclusively to select the ridge strengths. The $4000$-trajectory globally trained DLR manifold and the centering map are reused for every evaluation trajectory. The three conditional queries were considered during method development and are excluded from both the calibration and validation ensembles.

\paragraph{Symmetry-adapted regression}
Let $K=\|p_1\|^2/2$, $s=1-2e^{-\rho^2/(2\ell_q^2)}$ with $\ell_q=1.7$, $w=1-2e^{-K}$, $\bar u=3\tanh(u/3)$ and $\bar v=3\tanh(v/3)$, where $(\rho,u,v)$ are defined in Section~\ref{sec:numerical_centering}. Denote the degree-$j$ Legendre polynomial by $P_j$. We fit the radial and tangential components of the microscopic force $F_1(\widetilde X_t^{(r)})$ using the feature vectors
\begin{align*}
 \psi_\parallel={}&\bigl(1,u,uK,\rho/\ell_q,\ \{P_j(s)\,m:m\in\mathcal M_\parallel,\ 0\leq j\leq5\},\ \{uP_j(w):1\leq j\leq5\}\bigr),\\
 \psi_\perp={}&\bigl(v,vK,uv,\rho v/\ell_q,\ \{P_j(s)\,m:m\in\mathcal M_\perp,\ 0\leq j\leq5\},\ \{vP_j(w):1\leq j\leq5\}\bigr),\\
 \mathcal M_\parallel={}&\{1,\bar u,\bar u^2,\bar v^2,\bar u^3,\bar u\bar v^2\},\qquad
 \mathcal M_\perp=\{\bar v,\bar u\bar v,\bar u^2\bar v,\bar v^3\}.
\end{align*}
The radial and tangential regression designs contain $45$ and $33$ scalar coefficients, respectively. The constant feature appears twice in the radial design. The positive numerical ridge ensures that the regression system remains nonsingular. During offline calibration, at both Heun stages, for each component $a\in\{\parallel,\perp\}$, we minimize
\begin{align}
    \frac{1}{K_C}\sum_{k=1}^{K_C}\bigl|D_{a,k}-\theta_a^\top\psi_a(\hat Y_k)\bigr|^2
    +\lambda\,\theta_a^\top P_a\theta_a+10^{-10}\|\theta_a\|^2,
\end{align}
where $D_{a,k}$ is the corresponding microscopic-force component. The diagonal penalty $P_a$ has weight $10^{-8}$ for the first four and last five features, and one otherwise. The common ridge strength is selected from $\{10^{-5},10^{-4},10^{-3},10^{-2},10^{-1}\}$ by the validation force mean-square error every $0.1$ time units and held fixed between selections. The same feature vectors and rule are used at every rank. The kinetic features are motivated by the weak marginal flux: for a test function $h(K)$ the additional term is $\mathbb E[h'(K)p_1\cdot Z_{F,t}^{(r)}]$. In the unregularized population limit, orthogonality to the corresponding momentum-gradient components eliminates the associated contributions to the weak marginal flux. In the numerical realization, these orthogonality conditions are approximated through regularized regression, finite sampling and time discretization. The equivariant regression estimates the global conditional mean of the microscopic force given the resolved state.
The resulting time-dependent regression coefficients are stored and reused unchanged for all online simulations.

\paragraph{Distributional diagnostics}
For the tagged particle, the position coordinates are scaled by a common physical equilibrium scale (estimated from the first $20\,000$ configurations), with momentum scale one. For joint stress discrepancies we standardize the three Cartesian components using the physical calibration mean and standard deviation. We estimate squared MMD~\cite{gretton2012kernel} using the paired off-diagonal estimator in blocks of $300$ trajectories, with the Gaussian-mixture kernel $k(x,y)=\frac13\sum_\ell\exp(-\|x-y\|^2/(2\ell^2))$, $\ell\in\{1/2,1,2\}$:
\begin{align*}
    \widehat{\mathrm{MMD}}^2=\frac{1}{L(L-1)}\sum_{i\ne j}[k(y_i,y_j)+k(x_i,x_j)-k(y_i,x_j)-k(x_i,y_j)].
\end{align*}
Here $L=300$ within each block, and the block estimates are averaged. The initial physical states and the current model states form the two samples. Negative finite-sample estimates are retained without subtracting a sampling floor. The split-reference estimates and MC discrepancies provide an indication of the sampling variability, subject to the finite MCMC burn-in and the dependencies induced by the shared fitted coefficients and bath libraries.

For temporal and conditional statistics we use
\begin{align*}
    SW_2(\mu,\nu)=\left(\frac{1}{128}\sum_{j=1}^{128}W_2^2((\omega_j^\top)_\#\mu,(\omega_j^\top)_\#\nu)\right)^{1/2},
\end{align*}
with fixed unit directions. Joint states are concatenated at $0,T/2,T$ and compared by crossed disjoint half-samples, averaging the squared projected discrepancies before taking the square root. Each conditional reduced sample is compared to both $6000$-trajectory reference halves in the same manner. The conditional-mean RMSE uses the pooled reference and averages squared standardized component errors over the three queries, two components and stored times. Time averages are discrete averages over the snapshots (spacing $0.1$, including zero). Shaded bands in the conditional figures are nominal pointwise $95\%$ standard-error bands for the reference mean, not simultaneous intervals or uncertainty over training.

\begin{figure}[htbp]
    \centering
    \includegraphics[width=\linewidth]{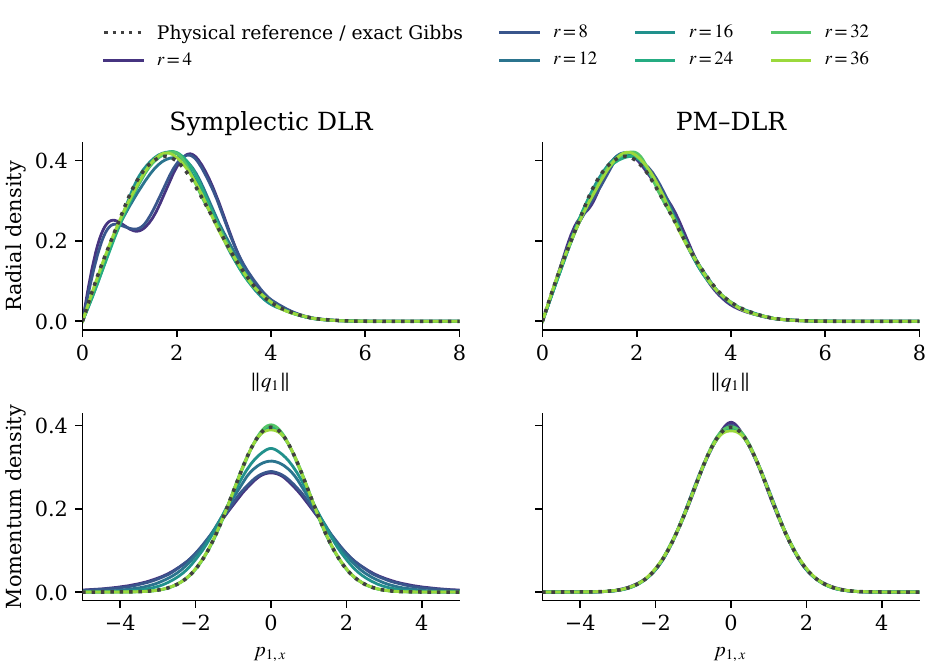}
    \caption{LJ tagged particle. All-rank equilibrium densities at $t=1$, with the same layout, sample counts and density estimators as Figure~\ref{fig:lj-tagged-density}.}
    \label{fig:lj-density-T1}
\end{figure}

\begin{figure}[htbp]
    \centering
    \includegraphics[width=\linewidth]{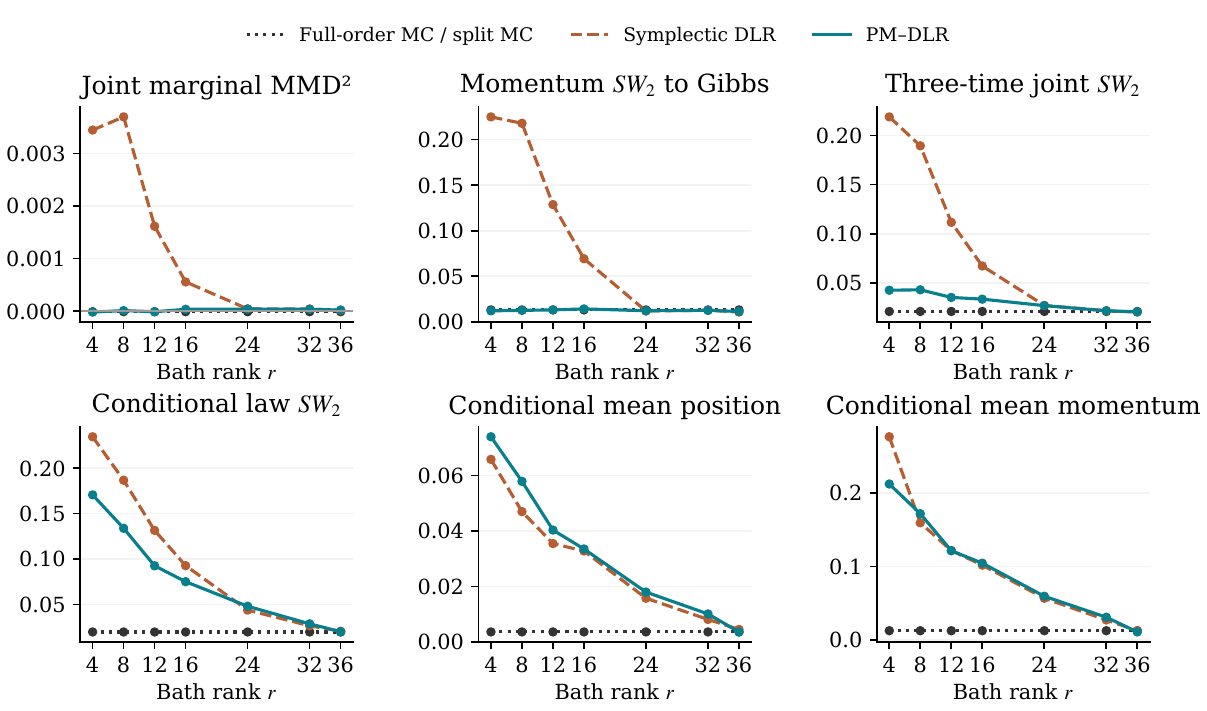}
    \caption{LJ tagged particle. Rank dependence of the approximation errors over $[0,1]$, using the same trajectories and diagnostics as in Figure~\ref{fig:lj-marginal-preservation}. Three-time states are sampled at $0,0.5,1$.}
    \label{fig:lj-rank-T1}
\end{figure}

\begin{figure}[htbp]
    \centering
    \includegraphics[width=\linewidth]{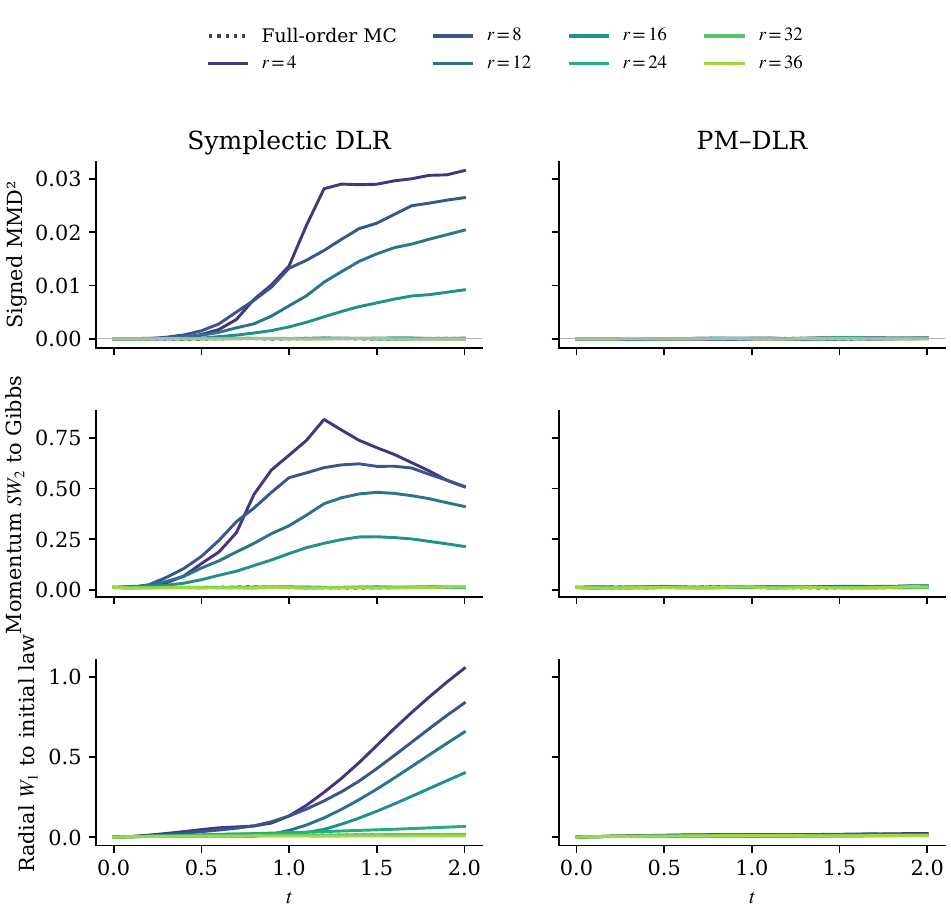}
    \caption{LJ tagged particle. Time-dependent estimates of the joint marginal squared MMD, Gaussian momentum $SW_2$, and radial-position $W_1$ discrepancy to the initial empirical law, for all ranks. Each method uses $24\,000$ equilibrium evaluation trajectories.}
    \label{fig:lj-marginal-time}
\end{figure}

\begin{figure}[htbp]
    \centering
    \includegraphics[width=\linewidth]{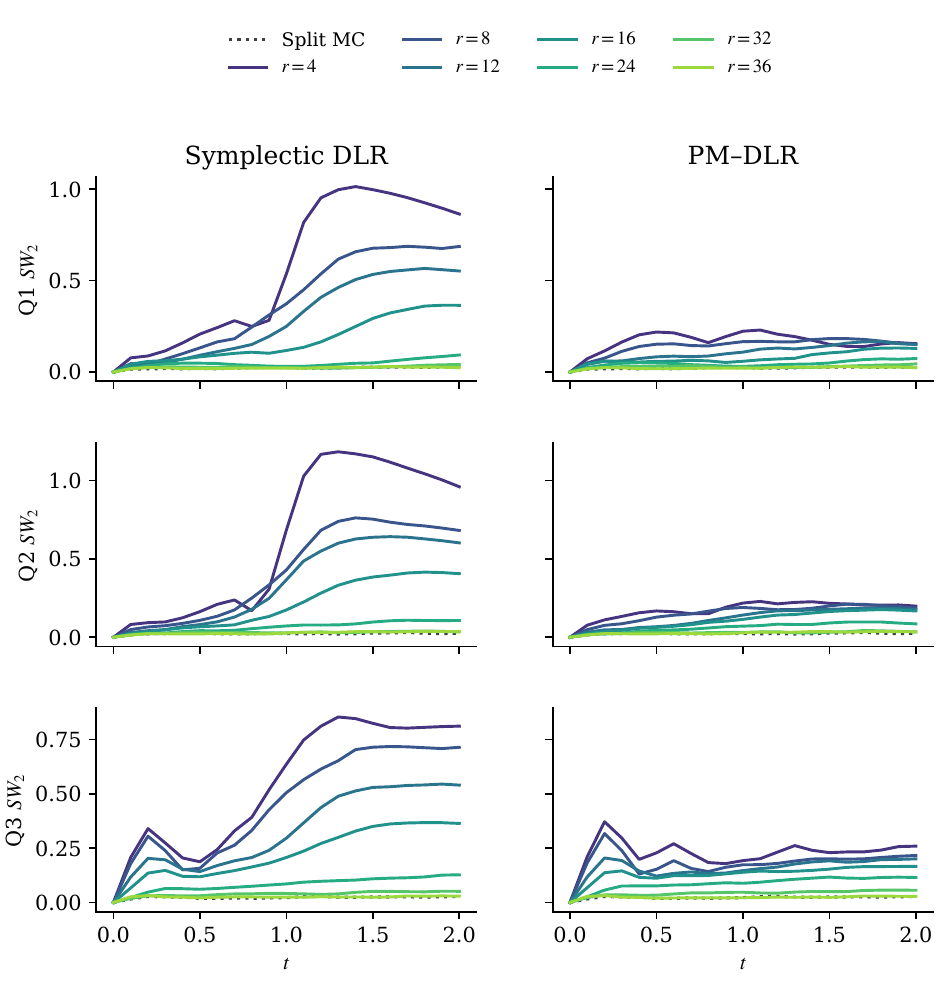}
    \caption{LJ tagged particle. Conditional-law $SW_2$ discrepancies for all three queries (rows) and seven bath ranks. Each reduced method uses $6000$ trajectories per query; the dotted split-MC comparison uses two $6000$-trajectory reference halves.}
    \label{fig:lj-conditional-law-time}
\end{figure}

\begin{figure}[htbp]
    \centering
    \includegraphics[width=\linewidth]{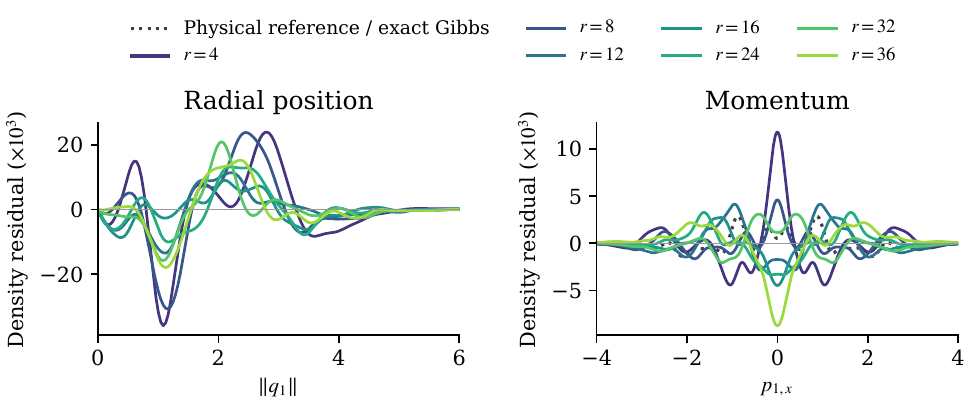}
    \caption{LJ tagged particle. Magnified PM--DLR density residuals at $t=1$ relative to the physical radial reference and exact smoothed Gaussian momentum target. The same estimators as in Figure~\ref{fig:lj-density-T1} are used, without additional smoothing.}
    \label{fig:lj-density-residuals-T1}
\end{figure}

\begin{figure}[htbp]
    \centering
    \includegraphics[width=\linewidth]{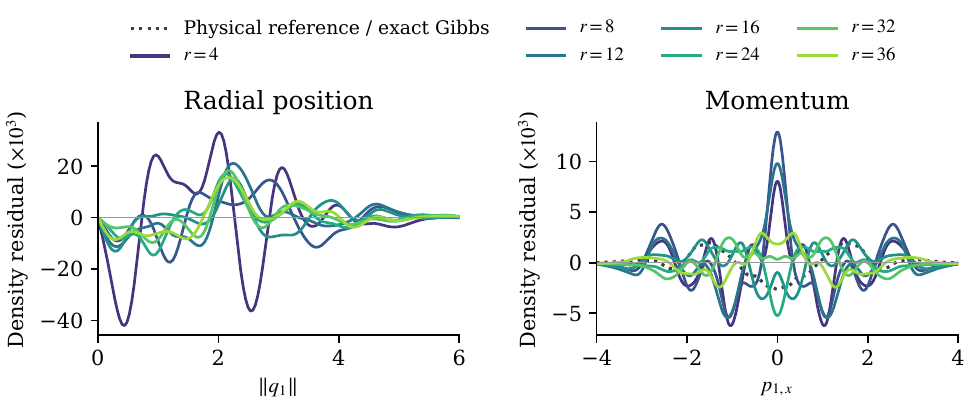}
    \caption{LJ tagged particle. Magnified PM--DLR density residuals at $t=2$, using the same estimators as Figure~\ref{fig:lj-tagged-density}.}
    \label{fig:lj-density-residuals-T2}
\end{figure}

At Gibbs equilibrium $p_1\sim\mathcal N(0,I_2)$ and $K$ is exponentially distributed with rate one. The Gaussian momentum discrepancy is computed with $32$ equally spaced projection directions and the exact normal quantile function, without smoothing. The radial $W_1$ compares the empirical position radius to the initial physical empirical law. The radial densities in Figures~\ref{fig:lj-tagged-density} and~\ref{fig:lj-density-T1} are the radial marginal of the isotropic two-dimensional Gaussian KDE with bandwidth $0.17$. The one-component momentum densities are obtained by angular averaging the empirical momentum radii and smoothing the common density grid with Gaussian bandwidth $0.12$; the analytical target is smoothed by the same bandwidth. No density is renormalized on the displayed range. Figures~\ref{fig:lj-density-residuals-T1} and~\ref{fig:lj-density-residuals-T2} show the density residuals at $t=1$ and $t=2$, respectively. Figures~\ref{fig:lj-rank-T1}, \ref{fig:lj-marginal-time} and~\ref{fig:lj-conditional-law-time} complement the rank summaries with shorter-horizon and time-dependent diagnostics.

\paragraph{Time-step sensitivity}
A separate conventional DLR calculation at bath rank eight, with $2000$ matched evaluation trajectories through $T=5$, reduces the relative range of the ensemble-mean reconstructed Hamiltonian from $8.69\%$ to $0.84\%$ when the step is halved from $0.005$ to $0.0025$. Nevertheless, the final Gaussian momentum discrepancy changes only from $0.7298$ to $0.7204$. The persistence of the momentum discrepancy despite the substantially smaller variation of the reconstructed Hamiltonian indicates that time discretization alone does not account for the observed marginal distortion.

\paragraph{Collective stress experiment}
We use full-state paired POD on unaligned positions, with ranks $8,16,24,32,40$. For each rank, we generate two restricted full-state Gibbs libraries using the same interaction-strength ladder, with $96$ chains, $2500$ burn-in steps and $4000$ subsequent sampling steps. Every tenth position sample is retained, and the latent momenta are drawn independently from the Gaussian distribution. 
The same proposal initialization, adaptation rule and replica-exchange schedule are used as in the tagged-particle experiment, with the corresponding full-state position basis and mean.
We approximate the stress-conditioned initial distribution by sampling uniformly from the $32$ library entries nearest to the prescribed physical stress in standardized Cartesian stress space. Both reduced methods share the selected microscopic state, while PM--DLR initializes the resolved stress at its prescribed physical value. The reduced and full-order microscopic initial states are therefore generally different, including at rank $40$.

\begin{figure}[htbp]
    \centering
    \includegraphics[width=\linewidth]{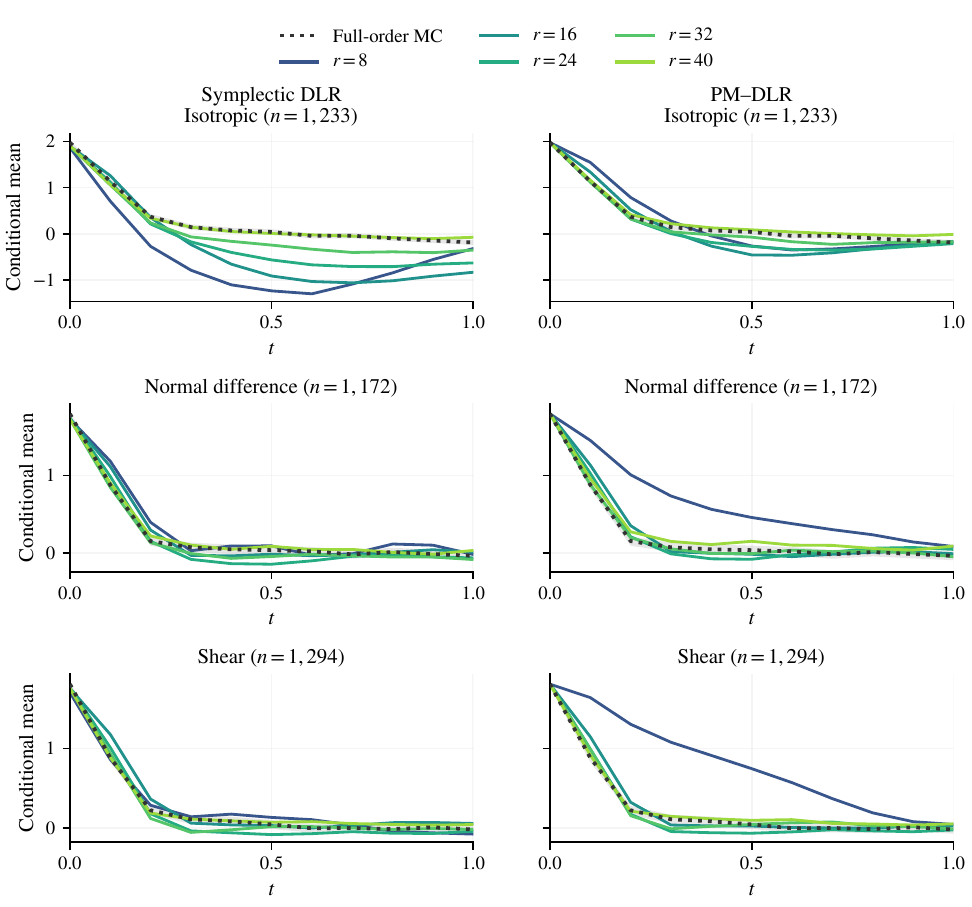}
    \caption{LJ internal stress. Conditional mean relaxation for cohorts selected by initial physical stress exceeding the calibration $90$th percentile, shown for all five full-state ranks. The same cohorts are selected from the $12\,000$ evaluation trajectories for both reduced methods and the reference. Dotted lines and shaded bands denote the reference mean and nominal pointwise $95\%$ standard-error bands. The number $n$ indicated in each panel denotes the number of trajectories satisfying the corresponding initial stress condition.}
    \label{fig:lj-stress-relaxation-extension}
\end{figure}

\begin{figure}[p]
    \centering
    \includegraphics[width=0.77\linewidth]{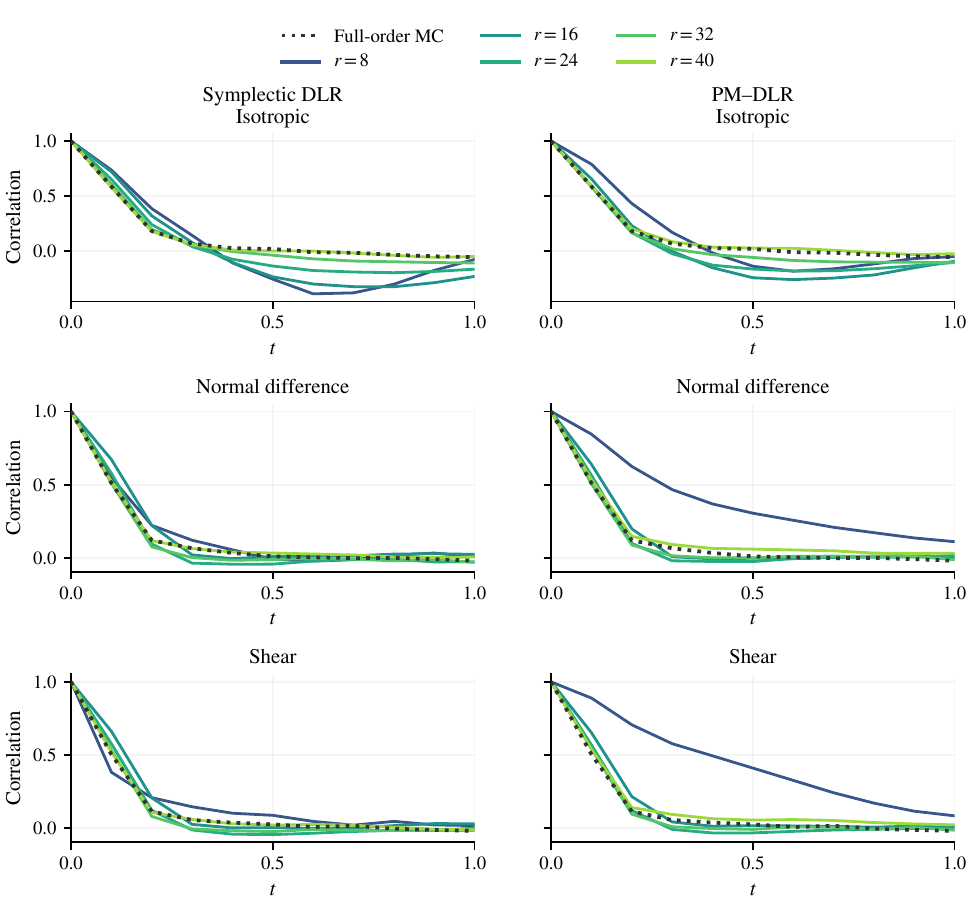}
    \caption{LJ internal stress. Autocorrelations of the three stress components for all five full-state ranks, normalized by each model's own initial variance. Each curve uses $12\,000$ evaluation trajectories.}
    \label{fig:lj-stress-autocorrelation}
\par\vspace{0.7em}

    \centering
    \includegraphics[width=0.77\linewidth]{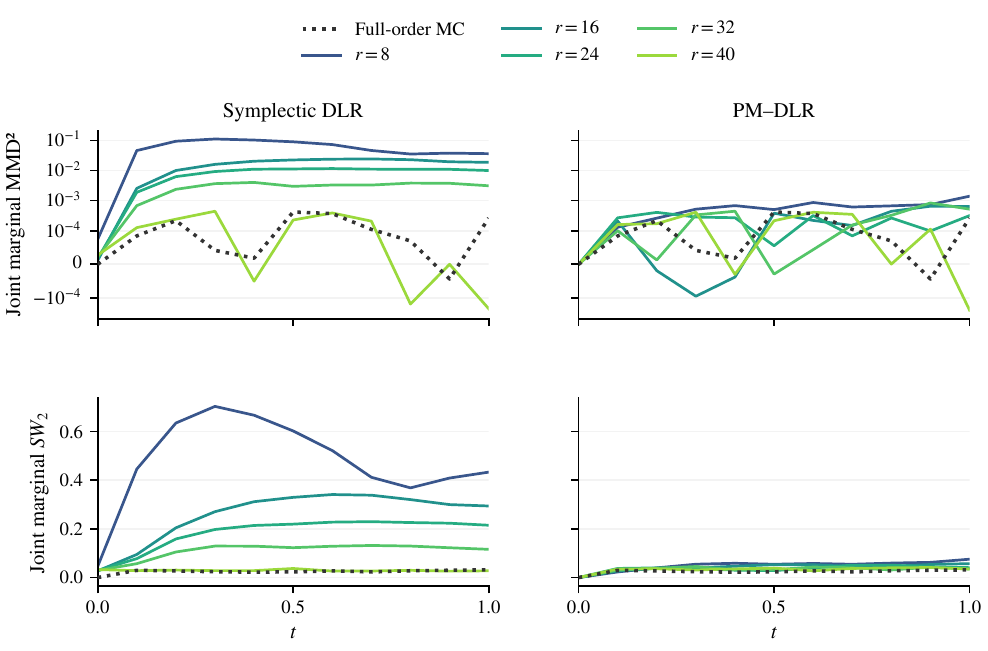}
    \caption{LJ internal stress. Time-dependent estimates of the joint marginal squared MMD and sliced $W_2$ discrepancy relative to the initial physical empirical stress law, for all five full-state ranks. Each evaluation ensemble contains $12\,000$ trajectories.}
    \label{fig:lj-stress-marginal-time}
\end{figure}

Let $S$ be the surrogate vector of three Cartesian stress components standardized by the calibration mean and standard deviation, and $\bar S_i=3\tanh(S_i/3)$. The stress derivative is computed analytically and regressed using $20$ scalar features: $1$, the three raw linear coordinates, and all monomials of total degree two and three in $\bar S$. The microscopic stress derivative is evaluated using the analytical derivatives of the corresponding radial potential branch, with the same distance floor as in the force evaluation. At $s=r_0$, the Lennard--Jones branch is used, while for $s\geq r_c$ the pair contribution and its derivative are set to zero. The same ridge grid and selection interval as above are used, with the first four features effectively unpenalized and the same small numerical ridge. There are $4000$ training, $16\,000$ calibration, $4000$ validation and $12\,000$ evaluation trajectories, $T=1$ and $\Delta t=0.005$. The latent evolution is prescribed by the archived full-state DLR manifold and is not driven by the surrogate stress. For the componentwise statistics the half-trace, half normal difference and shear are standardized individually using the physical calibration ensemble. Relaxation cohorts contain $1233$, $1172$ and $1294$ trajectories, respectively. They are selected using the initial physical component above its calibration $90$th percentile, and the same cohort indices are used for every model. For each stress component $S_i$, we estimate the normalized autocovariance \begin{align*}     C_i(t)=\frac{\operatorname{Cov}(S_i(t),S_i(0))}{\operatorname{Var}(S_i(0))}, \end{align*} using the ensemble associated with each model. Figures~\ref{fig:lj-stress-relaxation-extension}, \ref{fig:lj-stress-autocorrelation} and~\ref{fig:lj-stress-marginal-time} show the additional diagnostics.

\begin{figure}[htbp]
    \centering
    \includegraphics[width=\linewidth]{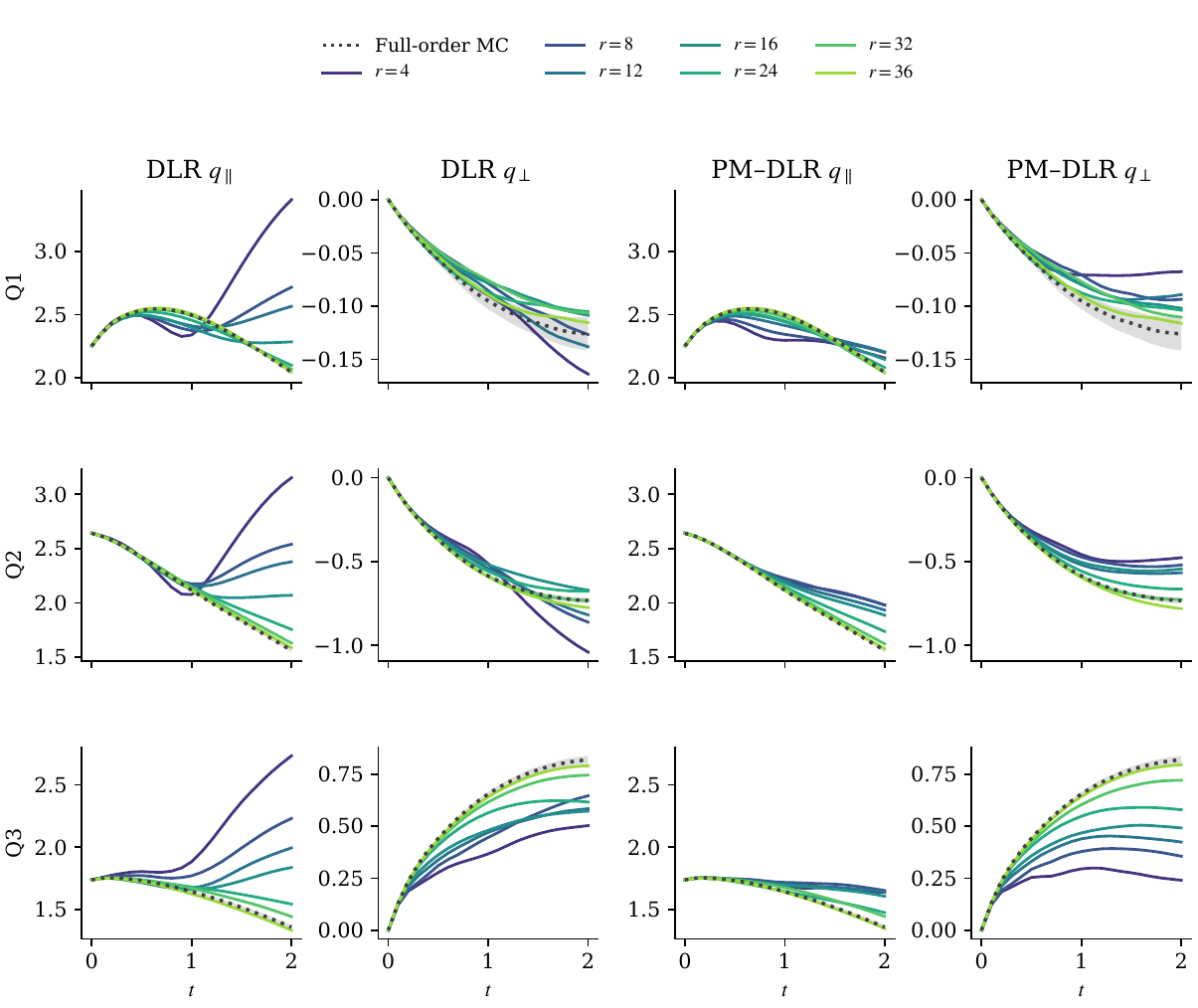}
    \caption{LJ tagged particle. Conditional mean position for the three prescribed initial states, in the initial radial--tangential frame. Columns, rank colors, sample sizes and nominal reference bands are as in Figure~\ref{fig:lj-conditional-means}.}
    \label{fig:lj-conditional-position}
\end{figure}

\end{document}